\documentclass[reqno]{amsart}

\usepackage[utf8]{inputenc}
\usepackage{amsmath}
\numberwithin{equation}{section}
\numberwithin{figure}{section}
\numberwithin{table}{section}
\usepackage{graphicx}
\usepackage{amssymb}
\usepackage{mathabx}
\usepackage{mathrsfs}
\usepackage{amsfonts}
\usepackage[colorlinks=true, allcolors=blue]{hyperref}
\usepackage{subfigure} 
\usepackage{color}
\usepackage{extarrows}
\usepackage{booktabs}
\usepackage{hyperref}
\usepackage{tikz}
\usepackage{extarrows}
\usepackage{booktabs}
\usepackage{amsthm}
\usepackage{enumerate}
\usepackage{enumitem} 
\usepackage{indentfirst}
\usepackage{embrac}
\usepackage{graphicx}
\usetikzlibrary{arrows.meta}
\usetikzlibrary{positioning,shapes}
\usepackage{mathabx}

\def\dd{\mathrm{d}}

\def\bZ{{\mathbb Z}}

\def\bR{{\mathbb R}}

\def\FF{{\mathscr F}}

\def\sF{{\mathscr F}}

\def\sL{\mathscr{L}}
\def\cD{\mathcal{D}}

\def\bN{\mathbb{N}}

\def\bP{\mathbb{P}}
\def\fp{\mathfrak{p}}

\def\bQ{\mathbb{Q}}

\def\ee{\mathrm{e}}
\def\ii{\mathrm{i}}

\def\ru{\mathrm{u}}
\def\fe{\mathfrak{e}}

\def\limsup{\mathop{\overline{\mathrm{lim}}}}
\def\liminf{\mathop{\underline{\mathrm{lim}}}}

\def\${|\!|\!|}
\def\l|{\left|\!\left|\!\left|}
\def\r|{\right|\!\right|\!\right|}

\def\bE{\mathbb{E}}

\newtheorem{theorem}{Theorem}[section]
\newtheorem{lemma}[theorem]{Lemma}
\newtheorem{proposition}[theorem]{Proposition}
\newtheorem{corollary}[theorem]{Corollary}
\theoremstyle{definition}
\newtheorem{definition}[theorem]{Definition}

\theoremstyle{remark}
\newtheorem{remark}[theorem]{Remark}
\numberwithin{equation}{section}

\author{ Liping Li}
\address{Fudan University, Shanghai, China.}
\email{liliping@fudan.edu.cn}
\thanks{The first named author is a member of LMNS,  Fudan University.  He is partially supported by NSFC (No. 12371144).}

\author{Zhangjie Wang}
\address{Fudan University, Shanghai, China.}
\email{zjwang25@m.fudan.edu,cn}

\begin{document}

\title[Discrete approximations of FBMs]{Discrete approximations of Feller's Brownian Motions}




\begin{abstract}
We establish discrete approximations of Feller's Brownian motions (FBMs) on the half-line with arbitrary admissible boundary parameters. Unlike previous approaches based on power-law scaling of boundary transition probabilities, our approximations are constructed by directly modifying the sample paths of the limiting processes. When the reflection parameter vanishes and the boundary jumping measure is finite, the construction proceeds by discretizing successive Brownian path segments, holding times, and restart locations. In the remaining cases, we use the pathwise representation of FBMs based on three successive operations: a generalized Skorokhod problem driven by Brownian motion and a subordinator, a time change accounting for boundary sojourn, and killing determined by boundary local time. The corresponding discrete approximations are obtained using simple random walks, compound Poisson random variables, and geometric holding times. Our results extend previous pathwise approximation theorems to general boundary jumping measures and, in particular, cover the purely jumping case left open by earlier approximation schemes.
\end{abstract}

\maketitle
\tableofcontents

\section{Introduction}\label{SEC1}
Diffusive scaling limits of random walks may depend sensitively on their behavior at the boundary of the state space. On the half-line $[0,\infty)$, this leads to Feller's Brownian motions (FBMs), whose possible boundary behaviors were characterized analytically by Feller \cite{F52} and later realized pathwise by Itô and McKean \cite{IM63}. An FBM behaves as standard Brownian motion away from the origin, while its behavior at $0$ is characterized by a quadruple $(p_1,p_2,p_3,p_4)$ through the Feller boundary condition
\[
p_1f(0)-p_2f'(0)+\frac{p_3}{2}f''(0)
+\int_{(0,\infty)}(f(0)-f(x))\,p_4(dx)=0,
\]
where $p_1,p_2,p_3$ are nonnegative constants and $p_4$ is a measure on $(0,\infty)$ satisfying $\int_{(0,\infty)}(1\wedge x)\,p_4(dx)<\infty$. The four parameters describe killing, reflection, sojourn, and jumping at the boundary, respectively. Despite this analytic characterization, the boundary behavior of a general FBM can be difficult to understand in terms of sample paths (see Sections~\ref{SEC71} and \ref{SEC4}). Discrete approximations by boundary random walks (BRWs), which perform simple symmetric random walks in the interior but may hold, jump, or be killed at the origin, can provide a more intuitive understanding of these complex boundary mechanisms.

Recent progress on this problem includes \cite{EFJ24,ABP25}, which established invariance principles for random walks with various continuous boundary behaviors. Building on these results, our previous paper \cite{LW26} obtained discrete approximations for a much broader class of FBMs, including those with general boundary jumping measures. The approach was based on an analysis of the boundary behavior of FBMs in distribution, leading to a power-law scaling scheme for the transition probabilities of BRWs. However, the scheme in neither \cite{EFJ24,ABP25} nor \cite{LW26} covers the extremely pathological case
\[
p_2=p_3=0,\qquad |p_4|=\infty,
\]
where neither reflection nor sojourn is present and the boundary jumping measure is infinite. This limitation motivates the development of a different approximation scheme, which is the subject of the present paper.

A different approach to the scaling limits of boundary-perturbed random walks has been developed in a series of works by Pilipenko et al. Prykhodko \cite{P19} studied random walks with random holding times at the origin and obtained sticky Brownian motion as a scaling limit. Pilipenko and Prykhodko \cite{PP14}, and Iksanov, Pilipenko and Povar \cite{IPP23}, investigated random walks with heavy-tailed boundary jumps, obtaining FBMs whose jump mechanisms are associated with drift-free $\alpha$-stable subordinators. These works show how pathwise constructions can be used to establish scaling limits for random walks with specific boundary mechanisms.

In the present paper, we develop this pathwise approach to approximate FBMs with general boundary behaviors. Unlike the distribution-based power-law scheme of \cite{LW26}, we start from a pathwise representation of the target FBM and construct its discrete approximations by modifying the underlying sample paths. This allows the approximation to be built directly from the structure of the limiting process, rather than from an analysis of its boundary behavior in distribution. Our results extend the preceding pathwise approximation results to the full class of FBMs, allowing arbitrary admissible combinations of killing, reflection, sojourn, and boundary jumps. In particular, the jumping measure $p_4$ need not be associated with a stable subordinator, and the purely jumping case $p_2=p_3=0$, $|p_4|=\infty$, which was left open in \cite{LW26}, is also covered.

The construction is carried out separately in two cases: $p_2=0$ with $|p_4|<\infty$, and $p_2>0$ or $|p_4|=\infty$. In the first case, treated in Section~\ref{SEC3}, the FBM admits a relatively simple pathwise representation, detailed in Section~\ref{SEC71}. Its paths are obtained by concatenating successive segments: starting from an interior point, the process follows a Brownian motion until hitting $0$, remains there for an exponential holding time, and then either restarts from a randomly chosen point or is killed. The discrete approximation reproduces these stages directly. Each stopped Brownian motion is replaced by a simple random walk, the holding times are rounded to the temporal mesh $n^{-2}$, yielding geometric random variables, and the restart locations are rounded to the spatial mesh $n^{-1}$. Theorem~\ref{THM75} establishes convergence of the resulting BRWs to the prescribed FBM.

In the second case, where $p_2>0$ or $|p_4|=\infty$, the approximation is no longer based on discretizing successive path segments. Instead, we use the three-stage pathwise representation of FBMs developed by Itô and McKean \cite{IM63}. In the first stage, an FBM $B$ with parameters $(0,p_2,0,p_4)$ is obtained from a Brownian motion $W$ and a subordinator $Z$ through a generalized Skorokhod problem. A time change then introduces the sojourn parameter $p_3$, yielding an FBM $\widecheck B$ with parameters $(0,p_2,p_3,p_4)$. Finally, a killing operation with parameter $p_1$ produces the general FBM $\widecheck B^\dagger$. We discretize this representation at each stage. First, the driving Brownian motion is approximated by scaled simple random walks, and the subordinator $Z$ by sums of a deterministic number of compound Poisson random variables. The second stage discretizes the time change using geometric random variables to model holding times at the boundary. In the final stage, killing is defined in terms of the local time at $0$ of the discretized process, in a form analogous to that of the continuous FBM. The parameters governing these approximations can be chosen flexibly, subject to suitable convergence conditions; see Remark~\ref{RM52} for details. The resulting convergence is established in Theorem~\ref{THM33}.

The different pathwise constructions lead to distinct convergence arguments. In the first case, convergence of the individual stopped random walks, holding times, and restart locations must be combined to establish convergence of the processes formed by concatenating these components. In the second case, the proof instead follows the three-stage representation of the FBM, with two main difficulties. The first is to deduce convergence of the processes defined by the generalized Skorokhod problem from that of their driving processes. This relies crucially on the continuity results of Pilipenko \cite{P12}, summarized in Appendix~\ref{APPB}. The second is to approximate the time change by geometric holding times and show that their cumulative effect converges to the prescribed boundary sojourn mechanism. Section~\ref{SEC52} provides a heuristic discussion of these difficulties and the ideas for overcoming them, before the rigorous proofs.

The paper is organized as follows. Section~\ref{SEC2} introduces FBMs and BRWs. Section~\ref{SEC3} establishes the discrete approximation in the first case. Sections~\ref{SEC4} and \ref{SEC5} present the pathwise representation and discrete approximation in the second case. The next three sections prove the main theorem for the second case by successively treating the Skorokhod representation, time change, and killing. Appendices~\ref{APPA} and \ref{APPB} collect relevant results on Skorokhod topology and deterministic Skorokhod problems.

\subsection*{Notations}

For ease of reference, we collect below some notation used throughout the paper, although it may also be introduced where it first appears.

Let $\bR$ and $\bQ$ denote the sets of real and rational numbers, respectively, and set $\bR_+:=[0,\infty)$ and $\bQ_+:=\bQ\cap\bR_+$. For a set $A$, let $\#A$ denote its cardinality. For $a\in\bR$, write $\lfloor a\rfloor$ and $\lceil a\rceil$ for its floor and ceiling, respectively.

Consider  a separable metric space $S$ with metric $r_S$ and Borel $\sigma$-algebra $\mathscr{B}(S)$. Denote by $D_S:=D_S([0,\infty))$ and $C_S:=C_S([0,\infty))$ the spaces of all c\`adl\`ag and continuous functions $f:[0,\infty)\to S$, respectively. We write $d_S$ for the Skorokhod metric on $D_S$ defined in \eqref{eq:A1}, and $d_{\mathrm{u},S}$ for the uniform metric defined in \eqref{eq:A7}. In particular, taking $S=\bR_+$, let $\mathscr C_\uparrow$ be the set of all nondecreasing continuous functions $f:\bR_+\to\bR_+$ such that $f(0)=0$ and $\lim_{t\to\infty}f(t)=\infty$, and set
\[
\mathscr C_{\uparrow\uparrow}
:=\{f\in\mathscr C_\uparrow:f\text{ is strictly increasing}\}.
\]
For $f\in\mathscr C_\uparrow$, define its generalized inverse by
\[
f^{(-1)}(t):=\inf\{s\geq 0:f(s)\geq t\},
\quad t\geq 0.
\]
Further details on these function spaces, the Skorokhod topology, and related continuity properties are given in Appendix~\ref{APPA}.

For c\`adl\`ag $S$-valued processes $X^{(n)}$ and $X$, regarded as random elements of $D_S$, we write $X^{(n)}\Rightarrow X$ for weak convergence in $D_S$, meaning that
\[
\lim_{n\rightarrow \infty}\mathbb E[F(X^{(n)})]=\mathbb E[F(X)]
\]
for every bounded continuous function $F:(D_S,d_S)\to\bR$. Here, $X^{(n)}$ and $X$ need not be defined on the same probability space, and the expectations are taken with respect to their respective probability measures; see also Section 4.1 of \cite{LW26}. When these processes are defined on a common probability space, we write $X^{(n)}\overset{\bP}{\longrightarrow}X$ for convergence in probability in $D_S$, meaning that
\[
\lim_{n\rightarrow \infty}\bP\bigl[d_S(X^{(n)},X)>\varepsilon\bigr]= 0,
\quad \forall\,\varepsilon>0.
\]
Weak convergence and convergence in probability for random elements of a general metric space are defined analogously; see, e.g., \cite{EK86}.

Throughout this paper, $E:=[0,\infty)$ denotes the state space of Feller's Brownian motion, distinguished notationally from $\bR_+$. Let $E_\Delta:=E\cup\{\Delta\}$ be the one-point compactification of $E$, where $\Delta$ also represents the cemetery point of the Feller's Brownian motion. The metrics on $E$ and $E_\Delta$ are specified in \eqref{eq:A6}.
Some additional notation used in the proof of the main result, Theorem~\ref{THM33}, is introduced at the end of Section~\ref{SEC52}.

\section{Feller's Brownian motions and boundary random walks}\label{SEC2}

Although the approximation strategy in this paper is entirely different from that of \cite{LW26}, the target processes and their discrete approximations are the same. We briefly review them in this section and refer to \cite[\S2]{LW26} for a detailed discussion.

\subsection{Feller's Brownian motion}

Let $E:=[0,\infty)$, and let $E_\Delta:=E\cup \{\Delta\}$ denote its one-point compactification, where $\Delta$ is identified with $\infty$ in the extended real number system endowed with the usual Euclidean topology. Moreover, let $C_0(E)$, equipped with the uniform norm $\|\cdot\|_u$, be the Banach space of continuous functions $f$ on $E$ satisfying $\lim_{x\rightarrow \infty}f(x)=0$. A Markov process on $E$ with $\Delta$ as the cemetery is called a $\emph{Feller process}$ if its transition semigroup $(P_t)_{t\geq 0}$ satisfies the following conditions: $P_0$ is the identity map on $C_0(E)$, $P_tC_0(E)\subset C_0(E)$ for all $t\geq 0$, and $P_tf\rightarrow f$ in $C_0(E)$ as $t\rightarrow 0$ for every $f\in C_0(E)$.

The definition of Feller's Brownian motion is provided below. 

\begin{definition}\label{DEF22}
Let $B=\left\{\Omega, \FF, \FF_t, B_t, \theta_t, (\bP^x)_{x\in E}\right\}$ be a Markov process on $E$ with lifetime $\zeta$. It is called a $\emph{Feller's Brownian motion}$ (FBM for short) if $B$ is a Feller process on $E$, and its killed process upon hitting $0$ has the same law as the killed Brownian motion on $(0,\infty)$.
\end{definition}

Let $B=(B_t)_{t\geq 0}$ be an FBM on $E$. Its transition semigroup $(P_t)_{t\geq 0}$ is fully determined by its $\emph{infinitesimal generator}$. Recall that a function $f\in C_0(E)$ belongs to the domain $\cD(\sL)$ of the infinitesimal generator if the limit
\[
\sL f:=\lim_{t\downarrow 0}\frac{P_t f-f}{t}
\]
exists in $C_0(E)$. The operator $\sL$ with domain $\cD(\sL)$ is called the infinitesimal generator of $(P_t)_{t\geq 0}$. The following characterization of $\sL$ for FBMs is due to Feller \cite{F52}; a detailed proof can also be found in \cite[Appendix~A]{L25}.

\begin{theorem}\label{THM23}
A Markov process $B=(B_t)_{t\geq 0}$ on $E$ is an FBM if and only if it is a Feller process on $E$ whose infinitesimal generator on $C_0(E)$ is $\sL f=\frac{1}{2}f''$ with domain
\[
\begin{aligned}
\cD(\sL)=&\bigg\{f\in C_0(E)\cap C^2((0,\infty)): f''\in C_0(E), \\
	&\quad p_1f(0)-p_2f'(0)+\frac{p_3}{2}f''(0)+\int_{(0,\infty)}\left(f(0)-f(x)\right)\,p_4(\dd x)=0\bigg\},
\end{aligned}
\]
where $p_1,p_2,p_3$ are non-negative numbers, and $p_4$ is a non-negative measure on $(0,\infty)$ such that
\begin{equation}\label{eq:330}
	\int_{(0,\infty)}(x\wedge 1)\,p_4(\dd x)<\infty
\end{equation}
and
\[
	|p_4|:=p_4\left((0,\infty) \right)=\infty \quad \text{if}\quad p_2=p_3=0.
\]
The parameters $p_1,p_2,p_3,p_4$ are uniquely determined up to a multiplicative constant for each FBM.
\end{theorem}

The parameters $(p_1,p_2,p_3,p_4)$ that uniquely determine the FBM in the theorem above have intuitive probabilistic interpretations in terms of its pathwise representation, established by It\^o and McKean in \cite{IM63}. This representation also provides the basis for our discrete approximation scheme. We will describe it in detail, together with the roles of the parameters, in Sections \ref{SEC71} and \ref{SEC4}.

\subsection{Boundary random walk}

We now introduce the discrete-time Markov chains used to approximate FBMs. The continuous-time approximating processes are obtained by suitably rescaling these chains in time and space.

Consider a discrete-time Markov chain
\[
X=(X_k)_{k\geq 0}
\]
defined on a probability space $(\Omega,\mathscr{F},\bP)$ with state space $\bN=\{0,1,2,\cdots\}$. Its transition matrix is given by
\begin{equation}\label{eq:22}
P=(p_{ij})_{i,j\in \bN}=\begin{pmatrix}
\mathfrak{p}_0 & \mathfrak{p}_1 & \mathfrak{p}_2 & \mathfrak{p}_3 & \cdots \\
\frac{1}{2} & 0 & \frac{1}{2} & 0 & \cdots \\
0 & \frac{1}{2} & 0 & \frac{1}{2} & \cdots \\
0 & 0 & \frac{1}{2} & 0 & \cdots \\
\cdots & \cdots & \cdots & \cdots & \cdots
\end{pmatrix},
\end{equation}
where $\mathfrak{p}_j$, $j\in \bN$, are non-negative constants such that
\begin{equation}\label{eq:21}
    \sum_{j\in \bN}\mathfrak{p}_j\leq 1.
\end{equation}
More precisely, for any $i\geq 1$, one has $p_{ij}=\frac{1}{2}$ if $j=i-1$ or $j=i+1$, and $p_{ij}=0$ otherwise. Additionally, $p_{0j}=\mathfrak{p}_j$ for all $j\in \bN$. Let $\bN_\Delta:=\bN\cup \{\Delta\}$ denote the one-point compactification of $\bN$ with respect to the relative topology induced by the extended real number system, where $\Delta$ is interpreted as the cemetery state of $X$. Note that \eqref{eq:21} implies
\[
\mathfrak{p}_\Delta:=1-\sum_{j\in \bN}\mathfrak{p}_j\geq 0.
\]
With this convention, from any state $i\ge 1$ the Markov chain $X$ moves to its two neighboring states with equal probability. Once it reaches the boundary state $0$, however, it may jump to any $j$ with probability $\mathfrak{p}_j$, or be killed with probability $\mathfrak{p}_\Delta$. 

We refer to a discrete-time Markov chain whose transition matrix is of the form \eqref{eq:22} as a $\emph{boundary random walk}$ (BRW for short). Observe that the transition matrix of a BRW is completely determined by the vector $(\mathfrak{p}_\Delta, \mathfrak{p}_0,\cdots)$, which may equivalently be viewed as a probability measure on $\bN_\Delta$. For convenience, this measure is called the $\emph{jumping measure}$ (at $0$) of $X$.

\subsection{State spaces under rescaling}

In our main results, the processes approximating the FBM are obtained by rescaling BRWs as in \eqref{eq:79}. Their state spaces $\frac{1}{n}\bN=\{0,\frac{1}{n},\frac{2}{n},\ldots\}$ are naturally embedded in the state space $E=[0,\infty)$ of the FBM. Adopting the convention $\frac{1}{n}\Delta:=\Delta$, we may also regard $\frac{1}{n}\bN_\Delta=\frac{1}{n}\bN\cup\{\Delta\}$ as a subset of $E_\Delta$. Thus, both the approximating processes in \eqref{eq:79} and the FBM can be viewed as $E_\Delta$-valued c\`adl\`ag processes, allowing us to formulate their weak convergence on a common path space.


Although convergence depends on the topology of the state space rather than the choice of metric, a suitable metric simplifies the discussion. Throughout the paper, unless otherwise stated, we equip $E_\Delta$ with the metric defined in \eqref{eq:A6} and its subsets $E$, $\bN$, $\frac{1}{n}\bN$, and $\frac{1}{n}\bN_\Delta$ with the induced metrics. The corresponding Skorokhod metrics $d_E$ and $d_{E_\Delta}$ on $D_E$ and $D_{E_\Delta}$ are given by \eqref{eq:A1}, while the uniform metrics $d_{\ru, E}$ and $d_{\ru, E_\Delta}$ are defined by \eqref{eq:A7}.

As is clear from the pathwise representations of the FBM and its discrete approximations given later, both can reach $\Delta$ in finite time if and only if $p_1>0$. Thus, when $p_1=0$, their sample paths can be viewed as elements of either $D_{E_\Delta}$, as in the general case, or $D_E$. In fact, weak convergence in these two Skorokhod spaces is equivalent in this case; see Remark~\ref{RMA7}. For simplicity, we therefore work on $D_E$ when $p_1=0$ throughout the subsequent discussion.

\section{Discrete approximation of FBMs with
  \texorpdfstring{$p_2=0$}{p2 = 0} and
  \texorpdfstring{$|p_4|<\infty$}{|p4| < infinity}}
\label{SEC3}

In this section, we study discrete approximations of FBMs with $p_2=0$ and $|p_4|<\infty$. By the characterization in Theorem~\ref{THM23}, these conditions necessarily imply $p_3>0$. We first consider the case $p_1+|p_4|>0$ in Section \ref{SEC21}, where we establish the main result, Theorem~\ref{THM75}. The special case $p_1+|p_4|=0$ is then treated in Section \ref{SEC22} by adapting the arguments of Section \ref{SEC21} with minor modifications.

Although the proof of Theorem~\ref{THM75} is still fairly lengthy, the approximation strategy in the present setting is much simpler and more intuitive than that for the cases $p_2>0$ or $|p_4|=\infty$, which form the main focus of this paper and are treated in subsequent sections. The proofs in these two settings follow essentially the same steps, despite substantial differences in their technical details. Thus, the present section also serves as a useful preparation for the more involved cases that follow.



\subsection{Nonabsorbing case}\label{SEC21}

Throughout this subsection, we further assume that $p_1+|p_4|>0$.

\subsubsection{Pathwise representation of FBM}\label{SEC71}


To prepare for the rigorous pathwise construction of FBM, we introduce the following random elements on a common probability space $(\Omega,\sF,\bP)$:
\begin{itemize}
    \item[(Da)] A sequence of independent standard Brownian motions ${}^kW=({}^kW_t)_{t\geq 0}$, $k\geq 1$.
    \item[(Db)] A sequence of independent exponential random variables $\mathfrak{e}_k$, $k\geq 1$, with parameter $(p_1+|p_4|)/p_3$.
    \item[(Dc)] A sequence of independent random variables $\jmath_k$, $k\geq 1$, taking values in $(0,\infty)\cup\{\Delta\}$, with common distribution given by
    \[
        \bP[\jmath_1=\Delta]=\frac{p_1}{p_1+|p_4|},\quad \bP[\jmath_1\in \dd x]=\frac{p_4(\dd x)}{p_1+|p_4|}.
    \]
\end{itemize}
All these random elements are assumed to be mutually independent. In particular,
\begin{equation}\label{eq:71}
    \sum_{k\geq 1}\mathfrak{e}_k=\infty,\quad \bP\text{-a.s.},
\end{equation}
and $\bP[\jmath_k\neq\Delta,\forall k]=0$ if $p_1>0$.

Using these random elements, we construct a stochastic process starting from a fixed point $x_0\geq 0$. For each $\omega\in\Omega$ satisfying \eqref{eq:71}, define
\begin{equation}\label{eq:72}
    B_t(\omega):=\left\lbrace 
    \begin{aligned}
    &x_0+{}^1W_t(\omega), &\quad &0\leq t<\tau_1(\omega), \\
    &0, & &\tau_1(\omega)\leq t<\zeta_1(\omega), \\
    &\jmath_1(\omega), & &t=\zeta_1(\omega),
    \end{aligned}
    \right.
\end{equation}
where $\tau_1(\omega):=\inf\{t>0:x_0+{}^1W_t(\omega)=0\}$ and $\zeta_1(\omega):=\tau_1(\omega)+\mathfrak{e}_1(\omega)$.
Once $B_t(\omega)$ has been defined for $0\leq t \leq  \zeta_1+\cdots+\zeta_k$ and $\jmath_k\neq \Delta$, we extend its definition repeatedly by
\begin{equation}\label{eq:73}
    B_t(\omega):=\left\lbrace 
    \begin{aligned}
    &\jmath_{k}(\omega)+{}^{k+1}W_{t-\sum_{i=1}^k\zeta_i(\omega)}(\omega), &\quad &\sum_{i=1}^k\zeta_i(\omega)\leq t<\sum_{i=1}^k\zeta_i(\omega)+\tau_{k+1}(\omega), \\
    &0, & &\sum_{i=1}^k\zeta_i(\omega)+\tau_{k+1}(\omega)\leq t<\sum_{i=1}^{k+1}\zeta_{i}(\omega), \\
    &\jmath_{k+1}(\omega), & &t=\sum_{i=1}^{k+1}\zeta_{i}(\omega),
    \end{aligned}
    \right.
\end{equation}
where $\tau_{k+1}(\omega):=\inf\{t>0:\jmath_k(\omega)+{}^{k+1}W_t(\omega)=0\}$ and $\zeta_{k+1}:=\tau_{k+1}(\omega)+\mathfrak{e}_{k+1}(\omega)$. If $\jmath_k(\omega)=\Delta$ for some $k$, then we define
\begin{equation}\label{eq:74}
    B_t(\omega):=\Delta, \quad  \forall t\geq \sum_{i=1}^k\zeta_i(\omega)=:\zeta(\omega). 
\end{equation}
Otherwise, if \(\jmath_k(\omega)\neq \Delta\) for all \(k\) (which can occur only when \(p_1=0\)), then, according to \eqref{eq:71}, we have
\[
\zeta(\omega):=\sum_{i\geq 1}\zeta_i(\omega)=\infty. 
\]
Consequently, the above construction defines \(B_t(\omega)\) for (almost) every \(\omega\) and all \(t\geq0\). 

The pathwise construction above was first established by It\^o and McKean in \cite[\S9]{IM63} (see also \cite[\S3.2.1]{L25} for a brief summary). Our presentation follows the classical Ikeda-Nagasawa-Watanabe piecing-out method (see \cite{INW66}; see also Appendix~A of \cite{L24} for a brief account). The resulting process is the FBM starting from $x_0$. We summarize this fact in the following lemma for later use.

\begin{lemma}[{\cite[\S9]{IM63}}]\label{LM71} 
Assume that $p_2=0$, $p_3>0$ and $0<p_1+|p_4|<\infty$. Let $x_0\geq 0$. Then the process $B=(B_t)_{t\geq 0}$ defined by \eqref{eq:72}, \eqref{eq:73} and \eqref{eq:74} has the same law as the FBM with parameters $(p_1,p_2,p_3,p_4)$ starting from $x_0$. 
\end{lemma}

\subsubsection{Discrete approximation strategy}

We now turn to the construction of a discrete approximation to FBM. The basic strategy is to find a BRW \(X^{(n)}\) with state space \(\bN_\Delta\) such that its rescaled process
converges to the prescribed FBM. The main result for the case corresponding to Lemma~\ref{LM71} is as follows. 

\begin{theorem}\label{THM75}
Assume that $p_2=0$, $p_3>0$ and $0<p_1+|p_4|<\infty$, and consider $x_0\geq 0$. Let $X^{(n)}$ be a BRW on $\bN_\Delta$ starting from $\lceil nx_0\rceil$ with jumping measure
\begin{equation}\label{eq:76}
\begin{aligned}
    &\fp^{(n)}_0=\exp\left\{-\frac{p_1+|p_4|}{n^2p_3} \right\}, \\
    &  \fp^{(n)}_j=\left(1-\fp^{(n)}_0 \right)\cdot \frac{p_4(((j-1)/n,j/n])}{p_1+|p_4|},\quad j\geq 1,\\
    &\fp^{(n)}_\Delta:=\left(1-\fp^{(n)}_0 \right)\cdot \frac{p_1}{p_1+|p_4|}. 
\end{aligned}
\end{equation}
Then the rescaled process 
\begin{equation}\label{eq:79}
B_t^{(n)}:=\frac{1}{n}X^{(n)}_{\lfloor n^2 t\rfloor},\quad t\geq 0
\end{equation}
converges weakly to the FBM with parameters $(p_1,p_2,p_3,p_4)$. 
\end{theorem}

Before proceeding to the rigorous proof, we briefly explain the intuition behind the discretization strategy. The following subsections make the construction precise and establish the required convergence.

Recall from Section~\ref{SEC71} that an FBM is constructed by piecing together successive path segments, each consisting of a Brownian motion ${}^kW$ stopped upon hitting $0$, a holding time $\mathfrak{e}_k$ at $0$, and a restart location determined by $\jmath_k$. Our discretization follows these three stages. First, each Brownian motion is approximated by a simple random walk, with the initial position $x_0$ replaced by $x_n:=\lceil nx_0\rceil/n$. Next, the holding time $\mathfrak{e}_k$ is approximated by $\mathfrak{e}^{(n)}_k:=\lceil n^2\mathfrak{e}_k\rceil/n^2$, which has the geometric distribution
\[
    \bP[\mathfrak e^{(n)}_k=j/n^2]=\left(1-\exp\left\{-\frac{p_1+|p_4|}{n^2p_3} \right\}\right)\cdot \left(\exp\left\{-\frac{p_1+|p_4|}{n^2p_3} \right\}\right)^{j-1}  ,\quad j\geq 1.
\]
Finally, the restart location $\jmath_k$ is approximated by $\jmath^{(n)}_k:=\lceil n\jmath_k\rceil/n$.

\subsubsection{Pathwise realization of BRW}\label{SEC73}


Let ${}^kS=({}^kS_m)_{m\geq 0}$, $k\geq 1$, be a sequence of independent simple random walks with state space $\bZ$. More precisely, ${}^kS$ can be expressed as the sum of an i.i.d. Bernoulli sequence $\{{}^k\xi_i:i\geq 1\}$ with $\bP[{}^k\xi_1=\pm 1]=1/2$, i.e., 
  \[
      {}^kS_0=0,\quad {}^kS_m=\sum_{i=1}^m{}^k\xi_i,\quad \forall m\geq 1. 
  \]
  This sequence of simple random walks is chosen to be independent of the random variables \(\mathfrak{e}_k\) and \(\jmath_k\), \(k\geq1\), introduced in (Db) and (Dc). Without loss of generality, we assume that all these random elements are defined on the same probability space $(\Omega,\sF,\bP)$. We extend the discrete-time process ${}^kS$ to continuous time by piecewise linear interpolation: for every integer $m\geq 1$ and $m-1<t<m$, define
 \[
    {}^kS_t:= (m-t)\cdot {}^kS_{m-1}+(t-m+1)\cdot  {}^kS_m.
 \]
 For any random variable $\upsilon$ taking values in $\bN$, we further define
  \[
      \sigma^k_{-\upsilon}:=\inf\{t> 0: \upsilon+{}^kS_t=0\}. 
  \]
  Note that $\sigma^k_{-\upsilon}\equiv 0$ whenever $\upsilon\equiv 0$. 

Fix an integer $n\geq 1$. Let $x_0\geq 0$ be as in the statement of Theorem~\ref{THM75}. We define a continuous-time stochastic process $Y^{(n)}=(Y^{(n)}_t)_{t\geq 0}$ on $(\Omega,\sF,\bP)$ starting from $\lceil nx_0\rceil$ as follows. Before hitting the boundary point $0$, its path is given by the first (continuous-time) simple random walk ${}^1S$. More precisely, define
  \begin{equation}\label{eq:77-2}
      Y^{(n)}_t=\lceil nx_0\rceil+{}^1S_t,\quad t< \sigma^1_{-\lceil nx_0\rceil}. 
  \end{equation}
  Then define
  \[
      Y^{(n)}_t:=0,\quad \sigma^1_{-\lceil nx_0\rceil}\leq t< \sigma^1_{-\lceil nx_0\rceil}+\lceil n^2\mathfrak{e}_1\rceil.
  \]
  (Note that we use the ceiling $\lceil n^2\mathfrak{e}_1\rceil$, rather than the floor $\lfloor n^2\mathfrak{e}_1\rfloor$, to ensure that the process stays at $0$ for at least one unit of time.)
If $\jmath_1=\Delta$, then $Y^{(n)}$ falls into the cemetery $\Delta$ and remains there thereafter, that is,
\[
    Y_t^{(n)}=\Delta,\quad t\geq \sigma^1_{-\lceil nx_0\rceil}+\lceil n^2\mathfrak{e}_1\rceil.
\]
If $\jmath_1\neq\Delta$, then the next path segment of $Y^{(n)}$ starts from $\lceil n\jmath_1\rceil$ ($\geq 1$). Until it reaches $0$ again, its path is given by the second simple random walk ${}^2S$, followed by a holding period of $\lceil n^2\mathfrak{e}_2\rceil$ time steps at $0$. Namely, for $\sigma^1_{-\lceil nx_0\rceil}+\lceil n^2\mathfrak{e}_1\rceil\leq t<\sigma^1_{-\lceil nx_0\rceil}+\sigma^2_{-\lceil n\jmath_1\rceil}+\lceil n^2\mathfrak{e}_1\rceil$,
\[
    Y^{(n)}_t:=\lceil n\jmath_1\rceil+ {}^2S_{t-(\sigma^1_{-\lceil nx_0\rceil}+\lceil n^2\mathfrak{e}_1\rceil)},
\]
and for $\sigma^1_{-\lceil nx_0\rceil}+\sigma^2_{-\lceil n\jmath_1\rceil}+\lceil n^2\mathfrak{e}_1\rceil\leq t< \sigma^1_{-\lceil nx_0\rceil}+\sigma^2_{-\lceil n\jmath_1\rceil}+\lceil n^2\mathfrak{e}_1\rceil+\lceil n^2\mathfrak{e}_2\rceil$,
\[
    Y^{(n)}_t:=0. 
\]
Similarly, if $\jmath_2=\Delta$, then $Y^{(n)}$ enters $\Delta$ at time $
\sigma^1_{-\lceil nx_0\rceil}+\sigma^2_{-\lceil n\jmath_1\rceil}+\lceil n^2\mathfrak{e}_1\rceil+\lceil n^2\mathfrak{e}_2\rceil
$ and remains there thereafter. If $\jmath_2\neq\Delta$, then $Y^{(n)}$ restarts from $\lceil n\jmath_2\rceil$, and the next segment of its path is defined in the same manner. Repeating this procedure recursively yields the entire path of $Y^{(n)}$.

We now prove a crucial fact: the skeleton of the continuous-time process $Y^{(n)}$ constructed above, on the discrete time set $\{0,1,2,\cdots\}$, is a realization of the BRW appearing in Theorem~\ref{THM75}.

\begin{proposition}\label{PRO76}
Let $n\geq 1$ be an integer and let $x_0\geq 0$ be as in Theorem~\ref{THM75}. Consider the continuous-time stochastic process $Y^{(n)}$ starting from $\lceil nx_0\rceil$ as above. Then its skeleton process $(Y^{(n)}_m)_{m=0,1,2,\cdots}$ is a BRW on $\bN_\Delta$ whose jumping measure coincides with \eqref{eq:76}.
\end{proposition}
\begin{proof}
(As $n$ is fixed, we suppress all superscripts ${}^{(n)}$ in this proof for simplicity of notation.)
Clearly, $Y$ takes values in $\bN_\Delta$. To conclude the proof, we need to show that for any integer $m\geq 0$, any bounded function $g$ on $\bN$ (with $g(\Delta):=0$) and any $\Gamma\in \sF_m:=\sigma(Y_i:0\leq i\leq m)$,
\begin{equation}\label{eq:77}
    \bE[g(Y_{m+1})\cdot \mathbf{1}_\Gamma]=\bE[Pg(Y_{m})\cdot \mathbf{1}_\Gamma],
\end{equation}
where $Pg(j):=(g(j-1)+g(j+1))/2$ for $j\geq 1$ and $Pg(0):=\sum_{j\geq 0}\fp_j g(j)$. It suffices to consider the event
\begin{equation}\label{eq:78}
    \Gamma=\{Y_1=y_1,\cdots, Y_m=y_m\}
\end{equation}
for some $y_1,\cdots,y_m\in \bN$ such that $\bP[\Gamma]>0$.
Let $k$ denote the number of blocks of consecutive zeros in the sequence $\lceil nx_0\rceil,y_1,y_2,\ldots,y_m$. (For example, the sequence $1,0,0,2,1,0,0$ contains two such blocks, so $k=2$.) If $k=0$, then $Y$ has not yet reached $0$ by time $m$. In particular, $\Gamma\in \sigma(\{{}^1\xi_i:1\leq i\leq m\})$ is independent of ${}^1\xi_{m+1}$, and the left-hand side of \eqref{eq:77} is equal to
\[
    \bE[g(y_m+{}^1\xi_{m+1})\cdot \mathbf{1}_\Gamma]=Pg(y_m)\bP[\Gamma]=\bE[Pg(Y_{m})\cdot \mathbf{1}_\Gamma]. 
\]
Thus, the desired equality \eqref{eq:77} holds. Henceforth, we assume that $k\geq 1$. 

Consider the first case, where $y_m\geq 1$. On the event \eqref{eq:78}, the values of the following random elements are deterministic:
\[
    \sigma^1_{\lceil nx_0\rceil},\; \lceil n^2\mathfrak{e}_1\rceil, \; \lceil n\jmath_1\rceil,\; \cdots, \sigma^k_{-\lceil n\jmath_{k-1}\rceil},\; \lceil n^2\mathfrak{e}_k\rceil, \; \lceil n\jmath_k\rceil. 
\]
Let $q$ denote the deterministic integer value of $\sigma^1_{\lceil nx_0\rceil}+n^2\mathfrak{e}_1+\cdots +\sigma^k_{-\lceil n\jmath_{k-1}\rceil}+\lceil n^2\mathfrak{e}_k\rceil$ on $\Gamma$. Then
\[
    \Gamma\in \sigma\left(\left\{{}^1S,\mathfrak{e}_1,\jmath_1,\cdots, {}^kS,\mathfrak{e}_k,\jmath_k, {}^{k+1}\xi_1,\cdots, {}^{k+1}\xi_{m-q}  \right\}\right),
\]
where the sequence ${}^{k+1}\xi$ is omitted from the collection of random elements generating the above $\sigma$-algebra if $m=q$. In particular, $\Gamma$ is independent of ${}^{k+1}\xi_{m+1-q}$. Thus, the left-hand side of \eqref{eq:77} is equal to
\[
\begin{aligned}
    \bE\left[g(y_m+{}^{k+1}\xi_{m+1-q})\cdot \mathbf{1}_\Gamma\right] & =\bE[g(y_m+{}^{k+1}\xi_{m+1-q})]\cdot \bP[\Gamma] \\
    &=Pg(y_m)\cdot \bP[\Gamma]=\bE[Pg(Y_{m})\cdot \mathbf{1}_\Gamma]. 
    \end{aligned}
\]
Therefore, \eqref{eq:77} also holds. 

Now we turn to the case where $y_m=0$. In this case, $m$ falls within the $k$th holding interval at $0$, whose length is $\lceil n^2\mathfrak{e}_k\rceil$. As in the previous case, the following random elements are deterministic on the event $\Gamma$:
\[
    \sigma^1_{\lceil nx_0\rceil},\; \lceil n^2\mathfrak{e}_1\rceil, \; \lceil n\jmath_1\rceil,\; \cdots, \lceil n^2\mathfrak{e}_{k-1}\rceil,\; \lceil n\jmath_{k-1}\rceil,\; \sigma^k_{-\lceil n\jmath_{k-1}\rceil}.
\]
Let $q$ denote the value of $\sigma^1_{\lceil nx_0\rceil}+n^2\mathfrak{e}_1+\cdots +\sigma^{k-1}_{-\lceil n\jmath_{k-2}\rceil}+\lceil n^2\mathfrak{e}_{k-1}\rceil+\sigma^k_{-\lceil n\jmath_{k-1}\rceil}$ on $\Gamma$. Then $y_q=\cdots=y_m=0$ is the $k$th block of consecutive zeros in the sequence $\lceil nx_0\rceil,y_1,y_2,\ldots,y_m$, and
\[
    \Gamma\in \sigma\left(\left\{{}^1S,\mathfrak{e}_1,\jmath_1,\cdots, {}^{k-1}S,\mathfrak{e}_{k-1},\jmath_{k-1}, {}^kS,\mathfrak{e}_k  \right\}\right).
\]
In particular, there exists an event $\Gamma_0\in \sigma\left(\left\{{}^1S,\mathfrak{e}_1,\jmath_1,\cdots, {}^{k-1}S,\mathfrak{e}_{k-1},\jmath_{k-1}, {}^kS \right\}\right)$ such that
\[
    \Gamma=\Gamma_0\cap \{\lceil n^2\mathfrak{e}_k\rceil \geq m-q+1\}.
\]
This implies that
\[
    \bP[\Gamma]=\bP[\Gamma_0]\cdot \bP\left[\lceil n^2\mathfrak{e}_k\rceil \geq m-q+1 \right]=\bP[\Gamma_0]\cdot \left(\exp\left\{-\frac{p_1+|p_4|}{n^2p_3} \right\}\right)^{m-q}.
\]
In addition,
\[
\begin{aligned}
    \bP[\{Y_{m+1}=0\}\cap \Gamma]&=\bP[\Gamma_0\cap \{\lceil n^2\mathfrak{e}_k\rceil \geq m-q+2\}] \\
    &=\bP[\Gamma_0]\cdot \bP\left[\lceil n^2\mathfrak{e}_k\rceil \geq m-q+2 \right] \\
    &=\bP[\Gamma_0]\cdot \left(\exp\left\{-\frac{p_1+|p_4|}{n^2p_3} \right\}\right)^{m-q+1}\\
    &=\bP[\Gamma]\cdot \exp\left\{-\frac{p_1+|p_4|}{n^2p_3} \right\},
\end{aligned}\]
and for each integer $j\geq 1$,
\[
\begin{aligned}
    \bP[\{Y_{m+1}=j\}\cap \Gamma]&=\bP\left[\Gamma_0\cap \{m-q+1\leq \lceil n^2\mathfrak{e}_k\rceil<m-q+2 \}\cap \{\lceil n\jmath_k\rceil=j\}\right] \\
    &=\bP\left[\Gamma_0\right]\cdot \bP\left[m-q+1\leq \lceil n^2\mathfrak{e}_k\rceil<m-q+2 \right]\cdot \bP\left[\lceil n\jmath_k\rceil=j\right]\\
    &=\bP[\Gamma]\left(1-\exp\left\{-\frac{p_1+|p_4|}{n^2p_3} \right\}\right)\cdot \frac{p_4(((j-1)/n,j/n]}{p_1+|p_4|}.
\end{aligned}\]
A straightforward computation then yields
\[
    \bE[g(Y_{m+1})\cdot \mathbf{1}_\Gamma]=\sum_{j\geq 0}g(j)\bP[ \{Y_{m+1}=j\}\cap \Gamma]= Pg(0)\cdot \bP[\Gamma]=\bE[Pg(Y_m)\cdot \mathbf{1}_\Gamma],
\]
which establishes \eqref{eq:76} for the final case. This completes the proof. 
\end{proof}

\subsubsection{Proof of Theorem~\ref{THM75}}

Having established Proposition~\ref{PRO76}, we define
\[
    \widehat{B}^{(n)}_t:=\frac{1}{n}Y^{(n)}_{\lfloor n^2t\rfloor},\quad t\geq 0. 
\]
Then $\widehat{B}$ has the same law as the rescaled process \eqref{eq:79}. Further, let
\begin{equation}\label{eq:710}
    \widetilde{B}^{(n)}_t:=\frac{1}{n}Y^{(n)}_{n^2t},\quad t\geq 0. 
\end{equation}
Clearly, both $\widehat{B}^{(n)}$ and $\widetilde{B}^{(n)}$ are c\`adl\`ag processes.
A key step in proving Theorem~\ref{THM75} is to establish the weak convergence of $\widetilde{B}^{(n)}$ to the target FBM. The proof is somewhat lengthy and will be given later.

\begin{proposition}\label{PRO77}
 The continuous-time c\`adl\`ag process $\widetilde{B}^{(n)}$ defined as \eqref{eq:710} converges weakly to the FBM $B$ in the statement of Theorem~\ref{THM75}, i.e., $\widetilde{B}^{(n)}\Rightarrow B$ on $(D_{E_\Delta},d_{E_\Delta})$. 
\end{proposition}

With Proposition~\ref{PRO77} established, the proof of Theorem~\ref{THM75} can now be completed in a few lines.

\begin{proof}[Proof of Theorem~\ref{THM75}]
    Note that $\widehat{B}^{(n)}_t=\widetilde{B}^{(n)}_{\phi_n(t)}$, where $\phi_n(t):=\lfloor n^2t\rfloor/n^2$, for all $t\geq 0$. Since $\widetilde{B}^{(n)}\Rightarrow B$ on $(D_{E_\Delta},d_{E_\Delta})$, the Skorokhod representation theorem allows us to construct, on a common probability space $(\Omega',\sF',\bP')$, random elements $\widetilde{B}'^{(n)}$ and $B'$ taking values in $D_{E_\Delta}$, such that
\begin{equation}\label{eq:711}
    \widetilde{B}'^{(n)}\overset{\dd}{=}\widetilde{B}^{(n)},\quad B'\overset{\dd}{=}B
\end{equation}
and
\begin{equation}\label{eq:712}
    \lim_{n\rightarrow \infty}d_{E_\Delta}(\widetilde{B}'^{(n)},B')=0,\quad \bP'\text{-a.s.}
\end{equation}
By the continuity of the operation \eqref{eq:A6-2} stated in Corollary~\ref{CORA5}, we can use \eqref{eq:712} to obtain
\[
    \lim_{n\rightarrow \infty}d_{E_\Delta}(\widetilde{B}'^{(n)}_{\phi_n(\cdot)},B')=0,\quad \bP'\text{-a.s.}
\]
Note that \eqref{eq:711} implies that $\widetilde{B}'^{(n)}_{\phi_n(\cdot)}\overset{\dd}{=}\widetilde{B}^{(n)}_{\phi_n(\cdot)}$. Therefore, $\widehat{B}^{(n)}=\widetilde{B}^{(n)}_{\phi_n(\cdot)}\Rightarrow B$. This completes the proof.
\end{proof}

It remains to prove Proposition~\ref{PRO77} in this subsection. We begin with a lemma. 

\begin{lemma}\label{LM78}
Let $W=(W_t)_{t\geq 0}$ be a one-dimensional standard Brownian motion and $W^{(n)}=(W^{(n)}_t)_{t\geq 0}$ be a sequence of continuous real-valued processes with $W^{(n)}_0\equiv 0$, such that
 \begin{equation}\label{eq:713}
     \lim_{n\rightarrow \infty}d_{\ru,\bR}(W^{(n)},W)=0,\quad \bP_1\text{-a.s.},
 \end{equation}
on the probability space $(\Omega_1,\sF_1,\bP_1)$. Let $\jmath$ and $\jmath^{(n)}$ be non-negative real-valued random variables such that
 \[
     \lim_{n\rightarrow \infty}\jmath^{(n)}=\jmath, \quad \bP_2\text{-a.s.},
 \] on another probability space $(\Omega_2,\sF_2,\bP_2)$. Consider the product probability space
 \[
     (\Omega,\sF,\bP):=(\Omega_1\times \Omega_2, \sF_1\times \sF_2, \bP_1\times \bP_2),
 \]
and define, for $\omega=(\omega_1,\omega_2)\in \Omega$,
 \[
 \begin{aligned}
     \tau(\omega)&:=\inf\{t>0: W_t(\omega_1)+\jmath(\omega_2)=0\}, \\
     \tau^{(n)}(\omega)&:=\inf\{t>0: W^{(n)}_t(\omega_1)+\jmath^{(n)}(\omega_2)=0\}.
 \end{aligned} \]
Then
 \begin{equation}\label{eq:717}
     \lim_{n\rightarrow \infty}\tau^{(n)}=\tau,\quad  \bP\text{-a.s.}
 \end{equation}
\end{lemma}
\begin{proof}
 Let us first consider the case where $\jmath^{(n)}$ and $\jmath$ are non-random constants. To emphasize this point, we write $\jmath$ as $a$ and $\jmath^{(n)}$ as $a_n$. In this case, $\tau$ and $\tau^{(n)}$ depend only on $\omega_1$, and we simply write them as $\tau(\omega_1)$ and $\tau^{(n)}(\omega_1)$. 
    Note that $\tau<\infty$, $\bP_1$-a.s., and, by Lemma~\ref{LMA2}~(1), \eqref{eq:713} implies that for $\bP_1$-a.s. $\omega_1\in \Omega_1$,
    \begin{equation}\label{eq:714}
        \sup_{0\leq t\leq T}|W^{(n)}_t(\omega_1)-W_t(\omega_1)|\rightarrow 0,\quad \forall T>0. 
    \end{equation}
    On the other hand, $W_{\tau+t}-W_\tau=W_{\tau+t}+a$, $t\geq 0$, is also a standard Brownian motion on $(\Omega_1,\sF_1,\bP_1)$ by the strong Markov property of $W$. This implies that for $\bP_1$-a.s. $\omega_1\in \Omega_1$,
    \begin{equation}\label{eq:715}
        \inf_{0\leq t\leq \delta}W_{\tau(\omega_1)+t}(\omega_1)<-a,\quad \forall \delta>0. 
    \end{equation}
    We assert that for any $\omega_1\in \Omega_1$ satisfying both \eqref{eq:714} and \eqref{eq:715}, it holds that
    \begin{equation}\label{eq:716}
        \lim_{n\rightarrow \infty}\tau^{(n)}(\omega_1)=\tau(\omega_1).
    \end{equation}
    To this end, we fix such $\omega_1\in \Omega_1$ and take an arbitrary $\delta>0$. By considering \[
        T:=\tau(\omega_1)+\delta,\quad \varepsilon:=\left|a+ \inf_{0\leq t\leq \delta}W_{\tau(\omega_1)+t}(\omega_1)\right|>0,
    \]
  we obtain from \eqref{eq:714} that there exists an integer $N$ such that, for any $n>N$,
    \[
    |a_n-a|<\varepsilon/3,\quad     \sup_{0\leq t\leq T}|W^{(n)}_t(\omega_1)-W_t(\omega_1)|<\varepsilon/3.
    \]
    This, together with \eqref{eq:714}, yields
    \[
        \inf_{0\leq t\leq T}W^{(n)}_t(\omega_1)<-a_n,\quad \forall n>N. 
    \]
    Therefore, $\tau^{(n)}(\omega_1)\leq \tau(\omega_1)+\delta$, $\forall n>N$. Letting $\delta\downarrow 0$ yields
    \[
        \limsup_{n\rightarrow \infty} \tau^{(n)}(\omega_1)\leq \tau(\omega_1).
    \]
To establish the converse, it suffices to examine the case $\tau(\omega_1)>0$, where we have $a>0$. Without loss of generality, we assume that $a_n>0$ for all $n$. For any $\delta>0$ with $\delta<\tau(\omega_1)$, we have
 \[
     \inf_{0\leq t\leq \tau(\omega_1)-\delta}W_t(\omega_1)+a>0. 
 \]
 By \eqref{eq:714} with $T:=\tau(\omega_1)-\delta$ and $\varepsilon:=\inf_{0\leq t\leq \tau(\omega_1)-\delta}W_t(\omega_1)+a$, there exists an integer $N$ such that, for any $n>N$,
 \[
     |a_n-a|<\varepsilon/3, \quad \sup_{0\leq t\leq T}|W^{(n)}_t(\omega_1)-W_t(\omega_1)|<\varepsilon/3. 
 \]
 We then obtain $\tau^{(n)}(\omega_1)\geq \tau(\omega_1)-\delta$, $\forall n>N$. Letting $\delta\downarrow 0$ yields \[
     \liminf_{n\rightarrow \infty} \tau^{(n)}(\omega_1)\geq \tau(\omega_1).
 \]
Thus, \eqref{eq:716} holds for $\bP_1$-a.s. $\omega_1\in \Omega_1$. 

 Now we turn to the general case. It suffices to show that
 \begin{equation}\label{eq:718}
     \{\omega\in \Omega:\lim_{n\rightarrow \infty}\tau^{(n)}(\omega)=\tau(\omega)\} \in \bar{\sF},
 \end{equation}
 where $\bar{\sF}$ denotes the completion of $\sF$ with respect to $\bP$.
(This measurability, together with the result obtained in the previous step and Fubini's theorem, yields \eqref{eq:717}.) Indeed, it is evident that
 \[
     (t,\omega)\mapsto W_t(\omega_1)+\jmath(\omega_2)
 \]
 is $\mathscr B([0,\infty))\times \sF$-measurable. Thus, by the debut theorem (see, e.g., \cite[(A5.2)]{S88}), $\tau$ is $\bar{\sF}$-measurable. Similarly, $\tau^{(n)}$ is $\bar \sF$-measurable. Therefore, \eqref{eq:718} follows. This completes the proof. 
\end{proof}

Before proving Proposition~\ref{PRO77}, we describe the sample paths of $\widetilde{B}^{(n)}$ using the pathwise representation of $Y^{(n)}$ given at the beginning of Section~\ref{SEC73} and the definition \eqref{eq:710}. For convenience, set
\begin{equation}\label{eq:719-2}
    {}^kW^{(n)}_t:=\frac{{}^kS_{n^2t}}{n},\quad t\geq 0,\ k\geq 1.
\end{equation}
For each fixed $\omega$, the path $t\mapsto\widetilde{B}^{(n)}_t(\omega)$ starts from $x_n:=\lceil nx_0\rceil/n$ and hits $0$ for the first time at
\[
    \tau^{(n)}_1:=\frac{\sigma^1_{-x_n}}{n^2}=\inf\{t>0:x_n+{}^1W^{(n)}_t=0\}.
\]
Before this time,
\[
    \widetilde{B}^{(n)}_t=x_n+{}^1W^{(n)}_t,\quad t<\tau^{(n)}_1.
\]
Immediately afterward, it stays at $0$ for a duration
\[
\mathfrak{e}^{(n)}_1:=\frac{\lceil n^2\mathfrak{e}_1\rceil}{n^2},
\]
and, at the end of this holding period, jumps to $\jmath^{(n)}_1:=\lceil n\mathfrak{\jmath}_1\rceil/n$, that is,
\[
\widetilde{B}^{(n)}_{\zeta^{(n)}_1}:=\widetilde{B}^{(n)}_{\tau^{(n)}_1+\mathfrak{e}^{(n)}_1}=\jmath^{(n)}_1,
\]
where, if $\jmath_1=\Delta$, we adopt the convention that $\jmath^{(n)}_1:=\Delta$, and $B^{(n)}$ remains at $\Delta$ thereafter. If $\jmath_1\neq\Delta$, then $\widetilde{B}$ starts its second path segment. It reaches $0$ for the second time after a time interval of length
\[
\tau^{(n)}_2:=\frac{\sigma^2_{-\lceil n\jmath_1\rceil}}{n^2}=\inf\{t>0: \jmath_1^{(n)}+{}^2W^{(n)}_t=0\},
\]
and, before this time, namely, for $\zeta^{(n)}_1\leq t<\zeta^{(n)}_1+\tau^{(n)}_2$,
\[
\widetilde{B}^{(n)}_t=\jmath^{(n)}_1+{}^2W^{(n)}_{t-\zeta^{(n)}_1}. 
\]
Immediately afterward, it again stays at $0$ for a duration $\mathfrak{e}^{(n)}_2:=\lceil n^2\mathfrak{e}_2\rceil/n^2$ and, at the end of this holding period, jumps to $\jmath^{(n)}_2:=\lceil n\jmath_2\rceil/n$. More precisely, letting $\zeta^{(n)}_2:=\tau^{(n)}_2+\mathfrak{e}^{(n)}_2$, we have $$\widetilde{B}^{(n)}_{\zeta^{(n)}_1+\zeta^{(n)}_2}=\jmath^{(n)}_2.$$
The subsequent path segments of $\widetilde{B}$ are constructed in exactly the same manner, provided that it has not entered $\Delta$. We use the same convention to define the corresponding quantities $\tau^{(n)}_k$, $\mathfrak{e}^{(n)}_k$, $\zeta^{(n)}_k$, and $\jmath^{(n)}_k$. 

The following facts are immediate consequences of the above descriptions.

\begin{lemma}\label{LM79}
The following hold as $n\rightarrow \infty$:
\begin{itemize}
    \item[(1)] For each $k\geq 1$, ${}^kW^{(n)}$ converges weakly to the standard Brownian motion ${}^kW$ on $(C_\bR,d_{\ru,\bR})$.
    \item[(2)] For each $k\geq 1$, $\fe^{(n)}_k\rightarrow \fe_k$ and $\jmath^{(n)}_k\rightarrow \jmath_k$, $\bP$-a.s.
\end{itemize}\end{lemma}
\begin{proof}
 The first statement follows from Donsker's invariance principle. Indeed, the classical invariance principle yields
\[
{}^k\widehat{W}^{(n)}_t:=\frac{{}^kS_{\lfloor n^2t\rfloor}}{n}
\Rightarrow {}^kW
\]
on $(D_\bR,d_\bR)$.
On the other hand, it is evident that
\[
\sup_{t\geq0}\left|{}^k\widehat{W}^{(n)}_t-{}^kW^{(n)}_t\right|
\leq \frac1n,
\qquad \bP\text{-a.s.}
\]
Hence ${}^kW^{(n)}\Rightarrow {}^kW$ on $(D_\bR,d_\bR)$ follows immediately, for instance, from \cite[Chapter~3, Corollary~3.3]{EK86}. The second statement is trivial.
\end{proof}
We are now in a position to complete the proof of Proposition~\ref{PRO77}.

 \begin{proof}[Proof of Proposition~\ref{PRO77}]
By Lemma~\ref{LM79} and the Skorokhod representation theorem (see \cite[Chapter 3, Theorem~1.8]{EK86}), we may assume without loss of generality that ${}^kW^{(n)}, {}^kW$ are defined on a probability space $(\Omega_1,\sF_1,\bP_1)$ and satisfy
$$\lim_{n\rightarrow \infty} d_{\ru,\bR}({}^kW^{(n)}, {}^kW)= 0, \quad \bP_1\text{-a.s.}$$
Moreover, $\fe_k,\jmath_k$ (and hence $\fe^{(n)}_k,\jmath^{(n)}_k$) are defined on another probability space $(\Omega_2,\sF_2,\bP_2)$, and $(\Omega,\sF,\bP)$ is their product probability space, that is, $$(\Omega,\sF,\bP)=(\Omega_1,\sF_1,\bP_1)\times (\Omega_2,\sF_2,\bP_2).$$ (Independence across different values of $k$ is preserved.) We need to prove that
$$\lim_{n\rightarrow \infty}d_{E_\Delta}(\widetilde B^{(n)},  B)=0,\quad \bP\text{-a.s.}$$

To do this, we first note that, by Lemma~\ref{LM78},
\[
    \lim_{n\rightarrow \infty} \tau^{(n)}_k=\tau_k,\quad \bP\text{-a.s.}
\]
for each $k\geq 1$. (When $\jmath_{k-1}=\Delta$, we adopt the convention that $\jmath^{(n)}_{k-1}=\Delta$ and interpret $\tau^{(n)}_k$ and $\tau_k$ as the first hitting times of $0$ for the corresponding processes starting from $\Delta$. Both hitting times are $\infty$, so the above limit may still be regarded as valid.)
Thus, outside a set of probability zero, every $\omega=(\omega_1,\omega_2)\in \Omega$ satisfies
\begin{equation}\label{eq:721}
 \lim_n d_{\ru,\bR}({}^kW^{(n)}(\omega_1), {}^kW(\omega_1))= 0,\quad \sum_{k\geq 1}\fe_k(\omega_2)=\infty,
 \end{equation}
and
\[
  \fe_k(\omega_2)>0,\quad  \lim_n \tau^{(n)}_k(\omega)=\tau_k(\omega)
\]
for any $k\geq 1$. Fixing such $\omega$, we write
\[
    w^{(n)}(t):=\widetilde{B}^{(n)}_t(\omega),\quad w(t):=B_t(\omega),\quad t\geq 0.
\]
It suffices to show that
\begin{equation}\label{eq:720}
    d_{E_\Delta}(w^{(n)},w)\rightarrow 0. 
\end{equation}

Let $k^\dagger:=\inf\{k\geq 1: \jmath_k(\omega_2)=\Delta\}$, which is equal to $\infty$ whenever $p_1=0$. For $1\leq k\leq k^\dagger$, set
\[
\begin{aligned}
&t^{(n)}_k:=\tau^{(n)}_k(\omega),\quad t_k:=\tau_k(\omega),\\
    &e^{(n)}_k:=\fe^{(n)}_k(\omega_2),\quad e_k:=\fe_k(\omega_2),\\ &j_k^{(n)}:=\jmath^{(n)}_k(\omega_2),\quad  j_k:=\jmath_k(\omega_2)
\end{aligned}\]
and
\[
    z^{(n)}_k:=\zeta^{(n)}_k(\omega),\quad z_k:=\zeta_k(\omega)
\]
for convenience. Note that $e^{(n)}_k, t^{(n)}_k, e_k,t_k>0$ and $z^{(n)}_k=t^{(n)}_k+e^{(n)}_k, z_k=t_k+e_k$ for $1\leq k\leq k^\dagger$. In particular, if $k^\dagger=\infty$, then
\[
     \sum_{k\geq 1}z^{(n)}_k\geq \sum_{k\geq 1}e^{(n)}_k\geq \sum_{k\geq 1}e_k=\infty. 
 \]
 Define the time-change mapping $\gamma_n:[0,\infty)\to[0,\infty)$ as follows. Set $\gamma_n(0):=0$, and, for $1\leq k\leq k^\dagger$, define
\[
\gamma_n(z_1+\cdots+z_{k-1}+t_k)
:=
z^{(n)}_1+\cdots+z^{(n)}_{k-1}+t^{(n)}_k,
\]
and
\[
\gamma_n(z_1+\cdots+z_k)
:=
z^{(n)}_1+\cdots+z^{(n)}_k,
\]
where an empty sum is understood to be zero. Thus, at the successive time points
\[
0,\ t_1,\ z_1,\ z_1+t_2,\ z_1+z_2,\ \ldots,\ z_1+\cdots+z_{k^\dagger},
\]
the values of $\gamma_n$ are, respectively,
\[
0,\ t^{(n)}_1,\ z^{(n)}_1,\ z^{(n)}_1+t^{(n)}_2,\ z^{(n)}_1+z^{(n)}_2,\ \ldots,\ z^{(n)}_1+\cdots+z^{(n)}_{k^\dagger}.
\]
Between each pair of consecutive time points, $\gamma_n$ is defined by linear interpolation. If $k^\dagger<\infty$, then, for $t>z_1+\cdots+z_{k^\dagger}$, we further define
\[
\gamma_n(t)
:=
t-(z_1+\cdots+z_{k^\dagger})
+\bigl(z^{(n)}_1+\cdots+z^{(n)}_{k^\dagger}\bigr).
\]
By using Lemma~\ref{LMA2}, we can easily obtain that $\gamma_n \in \mathscr{C}_{\uparrow \uparrow}$ converges to $\gamma(t):=t$ with respect to the uniform metric $d_{\ru,\bR_+}$. 

Define an auxiliary c\`adl\`ag function by the time change $\widetilde{w}^{(n)}(t):=w^{(n)}(\gamma_n(t))$ for $t\geq 0$.
We assert that
\begin{equation}\label{eq:719}
    \lim_{n\rightarrow \infty} d_{\ru, E_\Delta}(\widetilde{w}^{(n)}, w)=0. 
\end{equation}
Indeed, the time change $\gamma_n$ aligns all the jump times of $\widetilde{w}^{(n)}$ with those of $w$, as well as all the holding intervals at $0$. If $k^\dagger<\infty$, it also aligns the times at which the two paths enter $\Delta$. By Lemma~\ref{LMA2}~(1), \eqref{eq:719} is equivalent to locally uniform convergence. Therefore, it suffices to show that, on each interval
\[
[z_1+\cdots+z_{k-1},\, z_1+\cdots+z_{k-1}+t_k],
\]
the corresponding segment of $\widetilde{w}^{(n)}$ converges uniformly to that of $w$. These two path segments start from $j^{(n)}_{k-1}$ and $j_{k-1}$, respectively, where $j^{(n)}_0:=x_n$ and $j_0:=x_0$, and are obtained by truncating ${}^kW^{(n)}(\omega_1)$ and ${}^kW(\omega_1)$, respectively, with the former additionally subject to the time change $\beta_n$. Since $j^{(n)}_{k-1}\to j_{k-1}$ and \eqref{eq:721} hold, the continuity of the composition operation in \eqref{eq:A3} yields the uniform convergence of these path segments. This establishes \eqref{eq:719}.

Finally, by Lemma~\ref{LMA2}~(2), \eqref{eq:719} implies $d_{E_\Delta}(\widetilde{w}^{(n)},w)\rightarrow 0$. Recall that $d_{\ru,\bR_+}(\gamma_n,\gamma)\rightarrow 0$. The continuity of the operation \eqref{eq:A2} then yields $d_{E_\Delta}(w^{(n)},w)\rightarrow 0$, which establishes \eqref{eq:720}. This completes the proof. 
 \end{proof}

 \subsection{Absorbing case}\label{SEC22}

 We next examine a special type of FBM not covered by Lemma~\ref{LM71}, for which \(p_1+|p_4|=0\) but \(p_3>0\). In this case, the random variable \(\mathfrak{e}_k\) in (Db) should be understood as taking the value \(\infty\). Consequently,
\[
\zeta_1=\tau_1+\mathfrak{e}_1=\infty,\quad \bP\text{-a.s.}
\]
In fact, the FBM in this case is absorbing Brownian motion: once it hits \(0\), it remains at \(0\) thereafter.

\begin{lemma}[{\cite[\S9]{IM63}}]\label{LM72} 
Assume that $p_2=0,p_3>0$ and $p_1+|p_4|=0$. Let $x_0\geq 0$. Then the process $B=(B_t)_{t\geq 0}$ defined by
\[
    B_t:=\left\lbrace 
    \begin{aligned}
    &x_0+{}^1W_t, &\quad &0\leq t<\tau_1, \\
    &0, & &t\geq \tau_1,
    \end{aligned}
    \right.
\]
where $\tau_1:=\inf\{t>0:x_0+{}^1W_t=0\}$, has the same law as the FBM with parameters $(p_1,p_2,p_3,p_4)$ starting from $x_0$. 
\end{lemma}
\begin{remark}\label{REM38}
It is worth noting that if $x_0=0$, then $\tau_1=0$, $\bP$-a.s. Therefore, $B_t\equiv 0$, $\forall t\geq 0$, $\bP$-a.s. 
\end{remark}

The discrete approximation of this class of FBMs is particularly straightforward. Once the random walk approximating the first Brownian segment reaches $0$, we let it remain there.

\begin{theorem}
Assume that $p_1=p_2=|p_4|=0$ and $p_3>0$, and consider $x_0\geq 0$. Let $X^{(n)}$ be a BRW on $\bN$ starting from $\lceil nx_0\rceil$ with jumping measure such that $\fp^{(n)}_0=1$ (so that $\fp^{(n))}_\Delta=0$ and $\fp^{(n)}_j=0$ for all $j\geq 1)$).
Then the rescaled process
\[
B_t^{(n)}:=\frac{1}{n}X^{(n)}_{\lfloor n^2 t\rfloor},\quad t\geq 0
\]
converges weakly to the FBM with parameters $(p_1,p_2,p_3,p_4)$ on $(D_E,d_E)$. 
\end{theorem}
\begin{proof}
For $t< \sigma^{1}_{\lceil nx_0\rceil}$, we define $Y^{(n)}_t$ as in \eqref{eq:77-2} and set
\[
Y^{(n)}_t:=0,\qquad t\geq  \sigma^{1}_{\lceil nx_0\rceil}.
\]
Clearly, the skeleton process of $Y^{(n)}$ on the time set $\{0,1,2,\cdots\}$ has the same law as $X^{(n)}$. (There is no need to repeat the lengthy proof of Proposition~\ref{PRO76}.) Since ${}^1W$, defined in \eqref{eq:719-2}, converges weakly to standard Brownian motion $W^{(1)}$ on $(D_\bR,d_\bR)$, it follows directly that $\widetilde{B}^{(n)}$, defined as \eqref{eq:710}, converges weakly to $B$ on $(D_E,d_E)$. Finally, repeating the proof of Theorem~\ref{THM75} given after Proposition~\ref{PRO77} yields the desired conclusion.
\end{proof}

\section{Pathwise representation of FBMs with 
  \texorpdfstring{$p_2>0$}{p2 > 0} or
  \texorpdfstring{$|p_4|=\infty$}{|p4| = infinity}}\label{SEC4}

The remaining sections are devoted to the discrete approximation of FBMs with $p_2>0$ and $|p_4|=\infty$. Since our discretization strategy again relies on the pathwise representation of the FBM, we begin this section with a brief review of this representation, which goes back to It\^o and McKean \cite{IM63}. A more recent account can be found in \cite[\S3.2]{L25}. 

The pathwise construction of the FBM in the present setting consists of three steps. First, the FBM with parameters $(0,p_2,0,p_4)$ is obtained by solving the deterministic Skorokhod problem in Lemma~\ref{lem:gen_skorokhod}, driven by the paths of a given Brownian motion $W$ and a subordinator $Z$. A time change then yields the FBM with parameters $(0,p_2,p_3,p_4)$. Finally, killing gives the general FBM with parameters $(p_1,p_2,p_3,p_4)$.

To keep the notation systematic, we use unadorned symbols for the objects in the first step: for example, $B$ denotes the FBM with parameters $(0,p_2,0,p_4)$. Objects obtained by the time change in the second step are marked with widecheck notation; in particular, $\widecheck{B}$ denotes the FBM with parameters $(0,p_2,p_3,p_4)$. Objects obtained after killing are distinguished by a superscript $\dagger$. Thus, the general FBM will be denoted by $\widecheck{B}^\dagger$ rather than $B$, as in Section \ref{SEC3}.  

\subsection{Case $p_1=p_3=0$}

Let $x_0\in E=[0,\infty)$ be a given starting point. On a common probability space $(\Omega,\sF,\bP)$, let $W=(W_t)_{t\geq 0}$ be a one-dimensional Brownian motion starting from $x_0$, and let $Z=(Z(t,\cdot))_{t\geq 0}$ be a \emph{subordinator} independent of $W$, i.e., an increasing L\'evy process on $\bR$ with $Z(0)=0$ such that
\begin{equation}\label{eq:415}
    \bE\left[\ee^{\ii xZ(t)} \right]=\exp\left\{t\left(\ii p_2 x+\int_{(0,\infty)}(\ee^{\ii xy}-1)\, p_4(\dd y) \right) \right\}.
\end{equation}
(Unlike in Section \ref{SEC21}, the pathwise representation of the FBM here requires only a single Brownian motion. To simplify notation, we write $W$, rather than $x_0+W$, for Brownian motion starting from $x_0$.)
Define
\[
    \ell_t:=-\min_{s\in [0,t]}(W_s\wedge 0),\quad t\geq 0. 
\]
Then
\begin{equation}\label{eq:414}
    B_t=W_t+Z\left( Z^{(-1)}(\ell_t)\right),\quad t\geq 0
\end{equation}
is a Feller's Brownian motion starting from $x_0$ with parameters $(0,p_2,0,p_4)$, where $$Z^{(-1)}(x,\cdot):=\inf\{y\geq 0: Z(y,\cdot)\geq x\}$$ denotes the generalized inverse of $y\mapsto Z(y,\cdot)$. The sample symbol $\omega$ is suppressed in the above expression, and all compositions are taken with respect to the time variable. In full notation, the expression reads $Z\left( Z^{(-1)}(\ell_t)\right)=Z\left(Z^{(-1)}(\ell_t(\omega),\omega), \omega \right)$.

\begin{remark}\label{RM44}
Under the assumption $p_2>0$ or $|p_4|=\infty$, the mapping $t\mapsto Z(t,\cdot)$ is a.s. strictly increasing; see, e.g., \cite[Theorem~5.4~(i)]{Ky14}. Moreover,
\[
    Z(\cdot):=\lim_{t\uparrow\infty}Z(t,\cdot)=\infty,\quad \bP-\text{a.s.}
\]
Indeed, by the Laplace transform of $Z$, for every $c>0$,
\[
    \bE[\ee^{-cZ}]=\lim_{t\uparrow\infty}\bE[\ee^{-cZ_t}]=\lim_{t\uparrow\infty}\exp\left\{-t\left(p_2c+\int_{(0,\infty)}(1-\ee^{-cy})\,p_4(\dd y)\right)\right\}=0.
\]
Now fix $\omega\in\Omega$ for which both properties hold, and set $w(t):=W_t(\omega)$ and $f(t):=Z(t,\omega)$. In light of  Lemma~\ref{lem:gen_skorokhod}, $(B_t(\omega),Z^{(-1)}(\ell_t(\omega),\omega))$ solves the deterministic Skorokhod problem associated with $(w,f)$.
\end{remark}

\subsection{Case $p_1=0$}

An FBM with parameters $(0, p_2,p_3,p_4)$ can be obtained from $B$ in \eqref{eq:414} by a time change. More precisely, define
\[
\mathfrak{f}(t):=t+p_3L_t,\qquad t\geq 0,
\]
where $L_t=Z^{(-1)}(\ell_t)$, $t\geq 0$, is called the local time of \eqref{eq:414} at $0$. Let $\mathfrak{f}^{(-1)}$ denote the generalized inverse of $\mathfrak{f}$.
Then
\begin{equation}\label{eq:55-3}
\widecheck{B}_t:=B_{
\mathfrak{f}^{(-1)}(t)},\quad t\geq 0,
\end{equation}
is an FBM with parameters $(0, p_2,p_3,p_4)$; see, e.g., \cite[\S14]{IM63} (as well as \cite[\S3.2.3]{L25}). 

\subsection{General case}

The local time at $0$ of the FBM $\widecheck{B}$, defined as \eqref{eq:55-3}, is
\[
\widecheck{L}:=L_{\mathfrak{f}^{(-1)}};
\]
see \cite[\S14]{IM63}. Let $\mathfrak{e}$ be an exponentially distributed random variable with parameter $1$, independent of $\widecheck{B}$. Then the killed process
\begin{equation}\label{eq:65-2}
    \widecheck{B}^{\dagger}_t:=\left\lbrace
    \begin{aligned}
    &\widecheck{B}_t,\quad t<\zeta:=\inf\left\{s\geq 0: p_1\widecheck{L}_s\geq \mathfrak{e}\right\}, \\
    &\Delta,\quad \; t\geq \zeta,
    \end{aligned}
    \right.
\end{equation}
is an FBM with parameters $(p_1,p_2,p_3,p_4)$; see \cite[\S15]{IM63} (as well as \cite[\S3.2.3]{L25}). Note that
\begin{equation}\label{eq:611}
    t\mapsto \widecheck{B}_t \text{ is continuous at }\zeta\text{ whenever }\zeta<\infty, \quad \bP\text{-a.s.},
\end{equation}
due to the quasi-left continuity of $\widecheck{B}$. 

\section{Discrete approximation of FBMs with \texorpdfstring{$p_2>0$}{p2 > 0} or
  \texorpdfstring{$|p_4|=\infty$}{|p4| = infinity}}\label{SEC5}

In this section, we present a discrete approximation scheme for the FBM described in the previous section and outline the main steps and ideas of the proof. The detailed proofs are deferred to subsequent sections.

\subsection{Main result}

Let $\widecheck{B}^{\dagger}$ be an FBM with parameters $(p_1,p_2,p_3,p_4)$ such that $p_2>0$ or $|p_4|=\infty$, as in \eqref{eq:65-2}. Note that $\int_{(0,\infty)}(1\wedge x) \, p_4(\dd x)<\infty$, which implies that $p_4([\varepsilon,\infty))<\infty$ for any $\varepsilon>0$.

For any integer $n\geq 1$, define a distribution $\lambda_n$ on $\bN_+:=\{1,2,\cdots\}$ in terms of $p_4$ as follows:
\[
    \lambda_n(\{j\}):=\frac{p_4\left([j/n,(j+1)/n) \right)}{p_4\left([1/n,\infty)\right)},\quad j\geq 1. 
\]
Write $\wp_n:=p_4([1/n,\infty))$, and
\begin{equation}\label{eq:31}
       \alpha_n:=\lceil \wp_n+np_2 \rceil \vee 1,\quad \beta_n:=\frac{2\alpha_n}{2\alpha_n+n^2p_3}.
    \end{equation}
Let $\mu_n$ denote the compound Poisson distribution on $\bR$ with intensity $\wp_n/\alpha_n$ and jump distribution $\lambda_n$. Equivalently, its characteristic function is given by
\begin{equation}\label{eq:32-2}
\widehat{\mu}_n(y)
:=\int_{\bR}\ee^{\ii xy}\mu_n(\dd x)
=\exp\left\{\frac{\wp_n}{\alpha_n}\bigl(\widehat{\lambda}_n(y)-1\bigr)\right\},\quad y\in \bR,
\end{equation}
where $\widehat{\lambda}_n$ is the characteristic function of $\lambda_n$; see, e.g., \cite[Chapter 1, \S4]{S13}. Since $\lambda_n$ is supported on $\bN_+$, the corresponding compound Poisson distribution is supported on $\bN$; in particular,
any random variable with distribution $\mu_n$ is a.s. $\bN$-valued. 

With this notation, we can now state the main result of the subsequent sections.

\begin{theorem}\label{THM33}
    Let $\widecheck{B}^\dagger$ be an FBM with parameters $(p_1,p_2,p_3,p_4)$, where $p_2>0$ or $|p_4|=\infty$. For any $x_0\in E$ and $n\geq 1$, consider the BRW $X^{(n)}$ starting from $\lceil nx_0\rceil$, whose jumping measure is given by 
    \begin{equation}\label{eq:31a}
    \begin{aligned}
    \fp_{j}^{(n)}&=\exp\left\{-\frac{p_1 \beta_n}{2\alpha_n}\right\}\cdot \left[(1-\beta_n)\cdot \delta_{0,j}+\beta_n\cdot \left(\frac{1}{2}\delta_{1,j}+\frac{1}{2}\mu_n(\{j\})\right)\right],\quad j\in \bN, \\
    \fp_\Delta^{(n)}&=1-\exp\left\{-\frac{p_1\beta_n}{2\alpha_n}\right\},
\end{aligned}
\end{equation}
where $\delta_{i,j}$ denotes the Kronecker delta, $\alpha_n, \beta_n$ are constants in \eqref{eq:31}, and $\mu_n$ is the compound Poisson distribution given by \eqref{eq:32-2}.  
Let 
\begin{equation}\label{eq:43}
    B^{(n)}_t:=\frac{1}{n}X^{(n)}_{\lfloor n^2t\rfloor},\quad t\geq 0
\end{equation}
be the rescaled process of $X^{(n)}$. Then, as $n\rightarrow \infty$, $B^{(n)}$ converges weakly to the FBM $B$ starting from $x_0$, i.e., $B^{(n)}\Rightarrow \widecheck B^\dagger$ on $(D_{E_\Delta},d_{E_\Delta})$. 
\end{theorem}
\begin{remark}\label{RM52}
We explain the choices of $\alpha_n$, $\beta_n$, and $\mu_n$ in the theorem above. To approximate the FBM with parameters $(0,p_2,0,p_4)$, the main task is to approximate the subordinator $Z$ defined in \eqref{eq:415}. A standard method is to use compound Poisson processes. Here, we adopt a slight variation in \eqref{eq:32-3}: rather than summing a Poisson number of jumps, we use a deterministic number of summands, each consisting of a compound Poisson jump. The parameter $\alpha_n$ and the distribution $\mu_n$ determine the intensity and jump distribution in this approximation. In particular, $\alpha_n$ can be chosen arbitrarily as long as
\begin{equation}\label{eq:34-2}
   \lim_{n\rightarrow \infty}\alpha_n=\infty, \quad  \lim_{n\rightarrow \infty} \frac{\alpha_n}{n}=p_2.
\end{equation}
For the choice made in the theorem, the second limit follows from $\lim_{n\rightarrow \infty}\wp_n/n=0$; see \cite[Remark~4.5]{LW26}. These conditions ensure the required convergence of \eqref{eq:413a} in the proof of Lemma~\ref{LM47}.

The parameter $\beta_n$ governs the geometric random variables used to discretize the time change in \eqref{eq:55-3}. As in the approximation of exponential holding times by geometric random variables in Lemma~\ref{LM79}~(2), these variables, namely the $\vartheta$-sequence in (Fc) of Section~\ref{SEC72}, model the time spent at the boundary $0$. The choice of $\beta_n$ is again not unique. It suffices that $\beta_n=1$ when $p_3=0$, so that the geometric variables are identically $1$ and introduce no additional holding time at $0$, and that the key estimate \eqref{eq:513-2} tends to $0$ as $n\rightarrow\infty$.

Finally, the killing operation in the discrete approximation is inherited directly from the pathwise killing of the FBM in \eqref{eq:65-2}, with the same parameter $p_1$; see \eqref{eq:63-2}.
\end{remark}

\subsection{Outline of the proof and notation}\label{SEC52}

The proof of Theorem~\ref{THM33} is lengthy, so we first outline its main steps and introduce the notation used throughout. The discrete approximation scheme mirrors the three-stage pathwise construction of the FBM, yielding approximations of $B$, $\widecheck{B}$, and $\widecheck{B}^\dagger$ in turn. These stages require the random elements specified in (Fa)--(Fd). The first stage, corresponding to $p_1=p_3=0$, uses (Fa) and (Fb). The second incorporates the time change using the additional random elements in (Fc), while the final stage introduces killing using those in (Fd). At each stage, the approximating sequence is obtained by modifying the one from the preceding stage.

Although the present setting requires different random elements and more involved arguments than the case $p_2=0$ and $|p_4|<\infty$ in Section \ref{SEC3}, the overall proof strategy is essentially the same. First, we construct continuous-time approximating processes by modifying the sample paths of the corresponding FBM. These processes need not be Markov, but their skeletons sampled at times $0,1/n^2,2/n^2,\ldots$ are Markov chains. We then show that the continuous-time approximations are sufficiently close to the target FBM. Finally, under the scaling \eqref{eq:43}, the difference between the full paths and their skeletons becomes negligible, yielding the desired weak convergence of the rescaled Markov chains.

The main challenge is to preserve the Markov property of the skeletons, even though the full continuous-time approximations need not be Markov. A similar idea was used in \cite{P12} for the special case where $p_4$ is the L\'evy measure of a stable process. In our construction, the first stage achieves this by approximating the subordinator $Z$ using the modified compound Poisson construction in \eqref{eq:32-3}. At the second stage, geometric random variables are used to model holding times at the boundary $0$. Their memoryless property allows the skeletons to remain Markov after the time change. At the final stage, the killing time is defined using local time and an independent exponential random variable, as in \eqref{eq:81}, again preserving the Markov property. The resulting Markov chains are identified in Propositions~\ref{PRO41}, \ref{PRO51}, and \ref{PRO61}, respectively.

We now fix the notation for the proof. Throughout the remaining sections, let $(p_1,p_2,p_3,p_4)$ and $x_0\in E$ be as in Theorem~\ref{THM33}, and set 
\[
x_n:=\frac{\lceil nx_0\rceil}{n},\quad n\geq 1,
\]
which denote the starting points of the approximating processes.
Unless otherwise stated, $s,t,u,\ldots$ denote continuous-time parameters in $[0,\infty)$, while $k,q,m,\ldots$ denote discrete-time indices in $\{0,1,2,\ldots\}$.

Following the convention of Section~\ref{SEC4}, we use unadorned symbols for objects associated with the approximation of $B$, widechecks for those associated with $\widecheck{B}$, and the superscript ${}^\dagger$ for objects obtained after killing. The superscript $^{(n)}$ indicates the $n$th member of an approximating sequence. For example, the BRW at the first stage has jumping measure
\begin{equation}\label{eq:33-2}
    \fp_{j}^{(n)}=\frac{1}{2}\delta_{1,j}+\frac{1}{2}\mu_n(\{j\}),\quad j\in \bN.
\end{equation}
This corresponds to taking $p_1=0$ and $\beta_n=1$ in \eqref{eq:31a}. Its transition matrix is denoted by $P^{(n)}=(p_{ij}^{(n)})_{i,j\in \bN}$ in Proposition~\ref{PRO41}. The corresponding matrices at the second and final stages are denoted by $\widecheck{P}^{(n)}$ in Proposition~\ref{PRO51} and $\widecheck{P}^{(n),\dagger}$ in Proposition~\ref{PRO61}, respectively.

\section{Proof of Theorem~\ref{THM33} for \texorpdfstring{$p_1=p_3=0$}{p1 =p3 =0}}\label{SEC6}



 In this section, we prove Theorem~\ref{THM33} in the case $p_1=p_3=0$, the first stage of our approximation scheme. 

\subsection{Realization of BRW by Skorokhod map}

We prepare a family of random variables on a common probability space $(\Omega,\sF,\bP)$: 
\begin{itemize}
    \item[(Fa)] an i.i.d. Bernoulli sequence $\xi_k$, $k\geq 1$, with $\bP[\xi_k=\pm 1]=1/2$;
    \item[(Fb)] an i.i.d. sequence of random variables $\eta_k$, $k\geq 1$, with compound Poisson distribution $\mu_n$. 
\end{itemize}
All these random variables are assumed to be mutually independent. (Strictly speaking, both the probability space $(\Omega,\sF,\bP)$ and the random variables introduced above depend on $n$ and should therefore carry the superscript ${}^{(n)}$. For simplicity, we suppress this superscript throughout, as it causes no ambiguity.)

For $\omega\in \Omega$, define
\[ 
S^{(n)}_k(\omega):=\lceil nx_0\rceil+\sum_{q=1}^k\xi_q(\omega),\quad k= 0,1,2,\cdots,
\]
where the sum is understood to be $0$ if $k=0$,
and for any integer $k\geq 0$,
\[
S^{(n)}_t(\omega):=S^{(n)}_k(\omega) + (t - k)(S^{(n)}_{k+1}(\omega) - S^{(n)}_k(\omega)),\quad t\in (k,k+1). 
\]
Clearly, $(S^{(n)}_t)_{t\geq 0}$ forms a continuous stochastic process on $(\Omega,\sF,\bP)$. In addition, let
\begin{equation}\label{eq:32-3}
    U^{(n)}(t,\omega):= \alpha_n t+\sum_{k=1}^{\lfloor \alpha_n t\rfloor}\eta_k(\omega),\quad t\geq 0, \omega\in\Omega,
\end{equation}
where $\alpha_n$ is given in \eqref{eq:31}.
Then $U^{(n)}=(U^{(n)}(t,\cdot))_{t\geq 0}$ is a strictly increasing, c\`adl\`ag process on $(\Omega,\sF,\bP)$ such that $\lim_{t\uparrow \infty}U^{(n)}(t,\cdot)=\infty$, $\bP$-a.s. 

Fix $\omega\in\Omega$ such that $U^{(n)}(\cdot,\omega)$ is strictly increasing and tends to infinity as $t\uparrow \infty$. Setting $w(t):=S^{(n)}_t(\omega)$ and $f(t):=U^{(n)}(t,\omega)$, Lemma~\ref{lem:gen_skorokhod} yields a unique solution $(Y^{(n)}_t(\omega),\Lambda^{(n)}(t,\omega))$ to the associated Skorokhod problem.
 Namely, $\Lambda^{(n)}(0,\omega)=0$, $\Lambda^{(n)}(\cdot,\omega)$ is nondecreasing and increases only at times $t$ when $Y^{(n)}_t(\omega)=0$, and $t\mapsto Y^{(n)}_t(\omega)\in [0,\infty)$ is c\`adl\`ag and satisfies
\begin{equation}\label{eq:32}
Y^{(n)}_t(\omega)=S^{(n)}_t(\omega)+U^{(n)}(\Lambda^{(n)}(t,\omega),\omega),\quad t\geq 0.
\end{equation}
In particular, $Y^{(n)}=(Y^{(n)}_t)_{t\geq 0}$ forms a c\`adl\`ag process on $(\Omega,\sF,\bP)$ with $Y^{(n)}_0\equiv \lceil nx_0 \rceil$. 

The following fact is crucial: the restriction of the continuous-time process $Y^{(n)}$ to the discrete-time set $\{0,1,\cdots\}$ is a Markov chain. In particular, $(Y^{(n)}_k)_{k\geq 0}$ has the same law as the BRW $X^{(n)}$ in Theorem~\ref{THM33} for the case $p_1=p_3=0$. 

\begin{proposition}\label{PRO41}
Let $Y^{(n)}=(Y^{(n)}_t)_{t\geq 0}$ be the continuous-time process given by \eqref{eq:32}. Then its skeleton process $(Y^{(n)}_k)_{k=0,1,2,\cdots}$ is a discrete-time Markov chain with state space $\bN$ and transition matrix $P^{(n)}=(p^{(n)}_{ij})_{i,j\in \bN}$ given by
\begin{equation}\label{eq:36}
    p^{(n)}_{ij}=\frac{1}{2}\delta_{i-1,j}+\frac{1}{2}\delta_{i+1,j},\quad i\geq 1, j\in \bN,
\end{equation}
and
\begin{equation}\label{eq:35}
    p^{(n)}_{0j}=\frac{1}{2}\delta_{1,j}+\frac{1}{2}\mu_n(\{j\}),\quad j\in \bN.
\end{equation}
\end{proposition}
\begin{proof}
For notational simplicity, we suppress all superscripts ${}^{(n)}$ throughout the proof. When no confusion can arise and $\omega\in\Omega$ is fixed, we suppress the dependence on $\omega$ in $S_t(\omega)$, $U(t,\omega)$, and $\Lambda(t,\omega)$; for instance, we write $U(t)$ and $\Lambda(t)$ in place of $U(t,\omega)$ and $\Lambda(t,\omega)$, respectively.

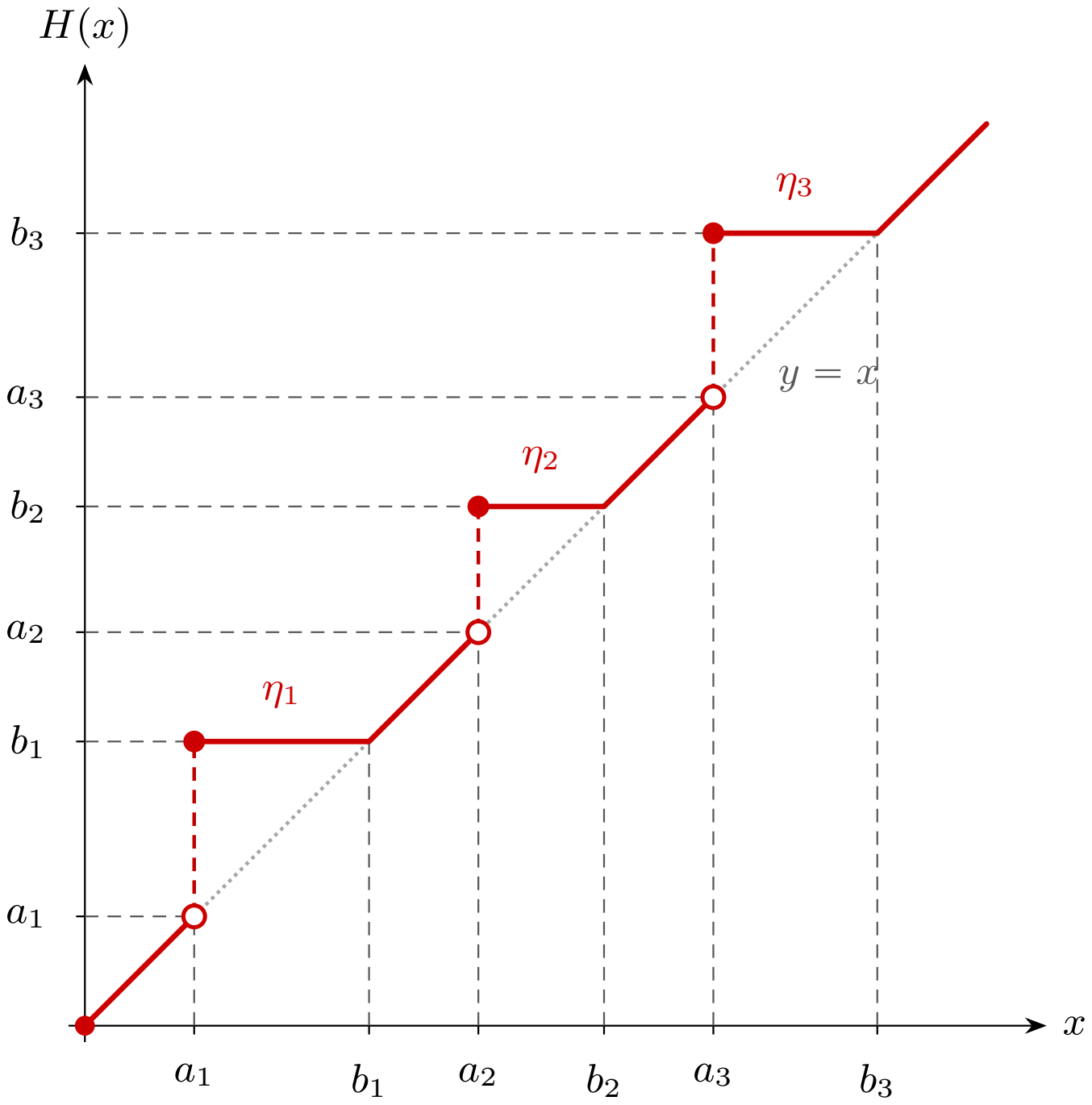
\begin{figure}[htbp]
    \centering
    \resizebox{0.72\textwidth}{!}{%
    \begin{tikzpicture}[
         x=0.85cm,
        y=0.85cm,
        >=Stealth,
        hgraph/.style={
            red!80!black,
            very thick,
            line cap=round,
            line join=round
        },
        jump/.style={
            red!75!black,
            densely dashed,
            thick
        },
        guide/.style={
            black!65,
            densely dashed,
            thin
        },
        every node/.style={font=\small}
    ]
        \pgfmathsetmacro{\etaone}{1.60}
        \pgfmathsetmacro{\etatwo}{1.15}
        \pgfmathsetmacro{\etathree}{1.50}

        \pgfmathsetmacro{\aone}{1}
        \pgfmathsetmacro{\bone}{\aone+\etaone}

        \pgfmathsetmacro{\atwo}{\bone+1}
        \pgfmathsetmacro{\btwo}{\atwo+\etatwo}

        \pgfmathsetmacro{\athree}{\btwo+1}
        \pgfmathsetmacro{\bthree}{\athree+\etathree}

        \pgfmathsetmacro{\xend}{\bthree+1}
        \pgfmathsetmacro{\axismax}{\xend+0.55}

        \draw[->]
            (-0.15,0)
            --
            (\axismax,0)
            node[right] {$x$};

        \draw[->]
            (0,-0.15)
            --
            (0,\axismax)
            node[above] {$H(x)$};

        \draw[
            gray!70,
            densely dotted,
            thick
        ]
            (0,0)
            --
            (\xend,\xend)
            node[
                near end,
                below right,
                text=gray!70!black
            ]
            {$y=x$};


        \draw[guide]
            (0,\aone)
            --
            (\aone,\aone);

        \draw[guide]
            (\aone,0)
            --
            (\aone,\aone);

        \draw
            (0,\aone)
            --
            (-0.08,\aone)
            node[left=3pt]
            {$a_1$};

        \draw
            (\aone,0)
            --
            (\aone,-0.08)
            node[below=3pt]
            {$a_1$};

        \draw[guide]
            (0,\bone)
            --
            (\aone,\bone);

        \draw[guide]
            (\bone,0)
            --
            (\bone,\bone);

        \draw
            (0,\bone)
            --
            (-0.08,\bone)
            node[left=3pt]
            {$b_1$};

        \draw
            (\bone,0)
            --
            (\bone,-0.08)
            node[below=3pt]
            {$b_1$};


        \draw[guide]
            (0,\atwo)
            --
            (\atwo,\atwo);

        \draw[guide]
            (\atwo,0)
            --
            (\atwo,\atwo);

        \draw
            (0,\atwo)
            --
            (-0.08,\atwo)
            node[left=3pt]
            {$a_2$};

        \draw
            (\atwo,0)
            --
            (\atwo,-0.08)
            node[below=3pt]
            {$a_2$};

        \draw[guide]
            (0,\btwo)
            --
            (\atwo,\btwo);

        \draw[guide]
            (\btwo,0)
            --
            (\btwo,\btwo);

        \draw
            (0,\btwo)
            --
            (-0.08,\btwo)
            node[left=3pt]
            {$b_2$};

        \draw
            (\btwo,0)
            --
            (\btwo,-0.08)
            node[below=3pt]
            {$b_2$};


        \draw[guide]
            (0,\athree)
            --
            (\athree,\athree);

        \draw[guide]
            (\athree,0)
            --
            (\athree,\athree);

        \draw
            (0,\athree)
            --
            (-0.08,\athree)
            node[left=3pt]
            {$a_3$};

        \draw
            (\athree,0)
            --
            (\athree,-0.08)
            node[below=3pt]
            {$a_3$};

        \draw[guide]
            (0,\bthree)
            --
            (\athree,\bthree);

        \draw[guide]
            (\bthree,0)
            --
            (\bthree,\bthree);

        \draw
            (0,\bthree)
            --
            (-0.08,\bthree)
            node[left=3pt]
            {$b_3$};

        \draw
            (\bthree,0)
            --
            (\bthree,-0.08)
            node[below=3pt]
            {$b_3$};


        \draw[hgraph]
            (0,0)
            --
            (\aone,\aone);

        \fill[red!80!black]
            (0,0)
            circle (2.2pt);

        \draw[jump]
            (\aone,\aone)
            --
            (\aone,\bone);

        \draw[
            red!80!black,
            fill=white,
            line width=0.9pt
        ]
            (\aone,\aone)
            circle (2.4pt);

        \fill[red!80!black]
            (\aone,\bone)
            circle (2.4pt);

        \draw[hgraph]
            (\aone,\bone)
            --
            (\bone,\bone)
            --
            (\atwo,\atwo);

        \node[
            red!80!black,
            above=4pt
        ]
            at ({(\aone+\bone)/2},\bone)
            {$\eta_1$};

        \draw[jump]
            (\atwo,\atwo)
            --
            (\atwo,\btwo);

        \draw[
            red!80!black,
            fill=white,
            line width=0.9pt
        ]
            (\atwo,\atwo)
            circle (2.4pt);

        \fill[red!80!black]
            (\atwo,\btwo)
            circle (2.4pt);

        \draw[hgraph]
            (\atwo,\btwo)
            --
            (\btwo,\btwo)
            --
            (\athree,\athree);

        \node[
            red!80!black,
            above=4pt
        ]
            at ({(\atwo+\btwo)/2},\btwo)
            {$\eta_2$};

        \draw[jump]
            (\athree,\athree)
            --
            (\athree,\bthree);

        \draw[
            red!80!black,
            fill=white,
            line width=0.9pt
        ]
            (\athree,\athree)
            circle (2.4pt);

        \fill[red!80!black]
            (\athree,\bthree)
            circle (2.4pt);

        \draw[hgraph]
            (\athree,\bthree)
            --
            (\bthree,\bthree)
            --
            (\xend,\xend);

        \node[
            red!80!black,
            above=4pt
        ]
            at ({(\athree+\bthree)/2},\bthree)
            {$\eta_3$};

        \node[
            red!80!black,
            rotate=35
        ]
            at ({(\bone+\atwo)/2},{(\bone+\atwo)/2+0.22})
            {};

        \node[
            red!80!black,
            rotate=35
        ]
            at ({(\btwo+\athree)/2},{(\btwo+\athree)/2+0.22})
            {};

    \end{tikzpicture}%
    }

    \caption{
        A schematic graph of $H(x)=U(U^{(-1)}(x))$, where
       $a_k
            =
            k+\eta_1+\cdots+\eta_{k-1},
            b_k
            =
            k+\eta_1+\cdots+\eta_k.$
        The horizontal segment $[a_k,b_k]$ has length $\eta_k$,
        while the linear segment $[b_k,a_{k+1}]$ has slope one
        and horizontal length one. The dashed vertical segments
        indicate the jumps of $h$.
    }
    \label{fig:graph-of-h}
\end{figure}

Fix $\omega \in \Omega$. Let $U^{(-1)}$ denote the generalized inverse of $U$ and define
\[
H(x):=U\bigl(U^{(-1)}(x)\bigr),\qquad x\geq 0.
\]
The graph of $H$ can be described explicitly as follows, as can be verified directly from the representation of $U$ in \eqref{eq:32-3}. First, $H(x)=x$ for $0\leq x<1$. For each $k\in\bN$, $k\geq1$, one has
\[
H(x)=k+\eta_1+\cdots+\eta_k,
\qquad \text{for }
k+\eta_1+\cdots+\eta_{k-1}
\leq x<
k+\eta_1+\cdots+\eta_k,
\]
so that $H$ is constant on this interval, whose length is $\eta_k$. This is followed by a linear segment of slope one:
\[
H(x)=x,
\qquad \text{for }
k+\eta_1+\cdots+\eta_k
\leq x<
k+1+\eta_1+\cdots+\eta_k.
\]
Thus, the graph of $H$ consists alternately of horizontal segments of lengths $\eta_1,\eta_2,\ldots$ and linear segments of slope one and horizontal length one, as illustrated in Figure~\ref{fig:graph-of-h}. Note that each $\eta_k$ takes values in $\bN$.
On the other hand, according to Lemma~\ref{lem:gen_skorokhod}, 
\[
    \Lambda(t)=U^{(-1)}\left(-\min_{u\in [0,t]}(S_u\wedge 0)\right),\quad t\geq 0.
\]
Write $M(t):=-\min_{u\in [0,t]}(S_u\wedge 0)$. Then 
\begin{equation}\label{eq:45}
    Y_t=S_t+H(M(t)). 
\end{equation}
By examining the graphs of $H(x)$ and $S_t$, it is straightforward to verify that $Y_k\in \bN$ for all $k=0,1,2,\cdots$. Namely, the state space of $(Y_k)_{k\geq 0}$ is $\bN$.  
 In addition, $H(M(k+1))\neq H(M(k))$ if and only if $Y_k=0$ and $\xi_{k+1}=S_{k+1}-S_k=-1$. This implies,
 if $Y_k\geq 1$ or $Y_k=0$ with $\xi_{k+1}=1$, then 
 \[
     Y_{k+1}=Y_k+\xi_{k+1}.
 \]
 When $Y_k=0$ and $\xi_{k+1}=-1$, $Y_{k+1}$ takes the value of one of the horizontal segments labeled $\eta_i$ in Figure~\ref{fig:graph-of-h}.
 Let
\begin{equation}\label{eq:39}
A_k:=\sum_{q=0}^{k-1}\mathbf{1}_{\{Y_q=0,\ \xi_{q+1}=-1\}}
\end{equation}
denote the number of such $\eta$-jumps that have occurred before time $k$. Then, on the event $\{Y_k=0,\xi_{k+1}=-1\}$,
\[
Y_{k+1}=\eta_{A_k+1}.
\]
Consequently, the process $(Y_k)_{k\geq 0}$ admits the following (pathwise) recursive representation:
\begin{equation}\label{eq:34}
    Y_{k+1}=\left\lbrace 
    \begin{aligned}
    &Y_k+\xi_{k+1}, &\quad &\text{if }Y_k\geq 1\text{ or }Y_k=0,\xi_{k+1}=1,\\
    &\eta_{A_k+1}, & &\text{if }Y_k=0,\xi_{k+1}=-1. 
    \end{aligned}
    \right.
\end{equation}

We aim to establish the Markov property of $(Y_k)_{k\geq 0}$ and derive its transition matrix by using \eqref{eq:34}. To accomplish this, let $\sF_k:=\sigma(Y_q:0\leq q\leq k)$, $k\geq 0$, denote the natural filtration of $(Y_k)_{k\geq 0}$. Since $A_k\leq k$, we can obtain from \eqref{eq:34} that
\begin{equation}\label{eq:37}
    \sF_k\subset \sigma(\xi_q,\eta_q: 1\leq q\leq k),\quad k\geq 1. 
\end{equation}
It suffices to verify that for each $k\geq 0$ and any bounded function $g$ on $\bN$,
\begin{equation}\label{eq:38}
    \bE\left[g(Y_{k+1})\cdot \mathbf{1}_\Gamma \right]=\bE \left[Pg(Y_k)\cdot \mathbf{1}_\Gamma \right],\quad \forall \Gamma\in \sF_k,
\end{equation}
where $Pg(i):=\sum_{j\in \bN}p_{ij}g(j)$ for $i\in \bN$ and $(p_{ij})_{i,j\in \bN}$ is defined as \eqref{eq:36} and \eqref{eq:35}. Without loss of generality, we consider only
\[
\Gamma
:=
\{Y_0=\lceil nx_0 \rceil,\; Y_1=y_1,\cdots,Y_k=y_k,\;
\xi_1=e_1,\cdots,\xi_k=e_k\},
\]
where $y_1,\ldots,y_k\in\bN$ and $e_1,\ldots,e_k\in\{-1,1\}$. (Indeed, summing over all possible choices of $(e_1,\ldots,e_k)\in \{-1,1\}^k$ yields \eqref{eq:38} for the event $\{Y_0=\lceil nx_0 \rceil, Y_1=y_1,\cdots,Y_k=y_k\}$.) Then the right-hand side of \eqref{eq:38} is equal to
\[
    \bE[Pg(Y_k)\cdot \mathbf{1}_\Gamma]=Pg(y_k)\cdot \bP[\Gamma]. 
\]
On the other hand, if $y_k\geq 1$, then the left-hand side of \eqref{eq:38} is
\[
    \bE\left[g(Y_{k+1})\cdot \mathbf{1}_\Gamma \right]=\bE\left[g(y_k+\xi_{k+1})\cdot  \mathbf{1}_\Gamma \right].
\]
Note that $\xi_{k+1}$ is independent of $\sF_k$ by \eqref{eq:37}. It follows that
\[
     \bE\left[g(Y_{k+1})\cdot \mathbf{1}_\Gamma \right]=\bE\left[g(y_k+\xi_{k+1})\right]\cdot \bP[\Gamma] =Pg(y_k)\cdot \bP[\Gamma]. 
\]
Thus, \eqref{eq:38} is established for the case $y_k\geq 1$. Next, consider the case $y_k=0$. By \eqref{eq:34} and the independence of $\xi_{k+1}$ and $\Gamma$, we have
\[
\begin{aligned}
    \bE\left[g(Y_{k+1})\cdot \mathbf{1}_\Gamma \right]& =\bE\left[g(Y_{k+1})\cdot \mathbf{1}_\Gamma;\xi_{k+1}=1 \right]+\bE\left[g(Y_{k+1})\cdot \mathbf{1}_\Gamma;\xi_{k+1}=-1 \right]\\
    &=g(1)\cdot \bP[\Gamma]\cdot \frac{1}{2}+\bE\left[g(\eta_{A_k+1})\cdot \mathbf{1}_\Gamma; \xi_{k+1}=-1\right]. 
\end{aligned}
\]
By \eqref{eq:39}, $A_k$ takes the same value at every $\omega\in\Gamma$; we denote this common value by $r_k$, i.e., $r_k=\#\{0\leq q\leq k-1: y_q=0,e_{q+1}=-1\}$ with convention $y_0:=\lceil nx_0 \rceil$. Moreover, it follows readily from the recursive relation \eqref{eq:34} that
\[
\Gamma\in \sigma\bigl(\{\eta_q:1\leq q\leq r_k\}\cup\{\xi_q:1\leq q\leq k\}\bigr).
\]
In particular, $\eta_{r_k+1}$, $\xi_{k+1}$, and the event $\Gamma$ are mutually independent. Hence,
\[
\begin{aligned}
\bE\left[g(\eta_{A_k+1})\cdot \mathbf{1}_\Gamma; \xi_{k+1}=-1\right]&=\bE\left[g(\eta_{r_k+1})\cdot \mathbf{1}_\Gamma; \xi_{k+1}=-1\right]\\
&=\bE[g(\eta_{r_k+1})]\cdot \bP[\Gamma]\cdot \frac{1}{2}. 
\end{aligned}
\]
Note that
\[
    \bE[g(\eta_{r_k+1})]=\sum_{j\in \bN} g(j)\mu(\{j\}).
\]
Therefore,
\[
    \bE\left[g(Y_{k+1})\cdot \mathbf{1}_\Gamma \right]=\frac{1}{2}\left(g(1)+ \sum_{j\in \bN}g(j)\mu(\{j\})\right)\bP[\Gamma]=Pg(0)\cdot \bP[\Gamma],
\]
which establishes \eqref{eq:38} for the case $y_k=0$. This completes the proof.
\end{proof}

From the pathwise representation of $Y^{(n)}_t$ in \eqref{eq:45}, we immediately obtain the following elementary observation.

\begin{corollary}\label{COR42}
It holds that
\[
    \sup_{t\geq 0}\left|Y^{(n)}_t-Y^{(n)}_{\lfloor t\rfloor}\right|\leq 1,\quad \bP\text{-a.s.}
\]
\end{corollary}

\subsection{Proof strategy of Theorem~\ref{THM33} for $p_1=p_3=0$}

Let 
\[
    \widehat{B}^{(n)}_t:=\frac{1}{n}Y^{(n)}_{\lfloor n^2t\rfloor},\quad t\geq 0. 
\]
By Proposition~\ref{PRO41}, $\widehat{B}^{(n)}$ has the same law as $B^{(n)}$ defined in \eqref{eq:43}. Therefore, to prove Theorem~\ref{THM33} for $p_1=p_3=0$, it remains only to show that
\begin{equation}\label{eq:49}
\widehat{B}^{(n)}\Rightarrow B
\end{equation}
on $(D_E,d_E)$. 

A key step in the proof of \eqref{eq:49} is to establish the following convergence result. Since its proof is somewhat lengthy, we defer it to the next subsection.

\begin{proposition}\label{PRO43}
Let $Y^{(n)}$ be as in Proposition~\ref{PRO41} and define
\begin{equation}\label{eq:410-2}
\widetilde{B}^{(n)}_t:=\frac{1}{n}Y^{(n)}_{n^2t},
\qquad t\geq 0.
\end{equation}
Then
\begin{equation}\label{eq:410}
\widetilde{B}^{(n)}\Rightarrow B
\end{equation}
on $(D_E,d_E)$. 
\end{proposition}

With Proposition~\ref{PRO43} at hand, we can now complete the proof of Theorem~\ref{THM33} for the case $p_1=p_3=0$.

\begin{proof}[Proof of Theorem~\ref{THM33} for $p_1=p_3=0$]
    It follows from Corollary~\ref{COR42} that
    \[
        \sup_{t\geq 0}\left|\widetilde{B}^{(n)}_t-\widehat{B}^{(n)}_t \right|\leq \frac{1}{n},\quad \bP\text{-a.s.}
    \]
    In particular,
    \[
        \lim_{n\rightarrow \infty}\sup_{t\geq 0}\left|\widetilde{B}^{(n)}_t-\widehat{B}^{(n)}_t \right|=0,\quad \bP\text{-a.s.}
    \]
    This, together with \eqref{eq:410}, yields \eqref{eq:49} by, for example, \cite[Chapter 3, Corollary~3.3]{EK86}.
\end{proof}

\subsection{Proof of Proposition~\ref{PRO43}}\label{SEC43} 

To prove \eqref{eq:410}, we use \eqref{eq:32} to derive a Skorokhod representation for the rescaled process $\widetilde{B}^{(n)}$. For later reference, we formulate this representation as a lemma.

\begin{lemma}
Let $S^{(n)},U^{(n)}$ be as in \eqref{eq:32} and define
\[
    W^{(n)}_t:=\frac{1}{n}S^{(n)}_{n^2t},\quad Z^{(n)}(t):=\frac{1}{n}U^{(n)}(t),\quad t\geq 0.
\]
Then the rescaled process $\widetilde{B}$ given by \eqref{eq:410-2} admits the following representation:
\begin{equation}\label{eq:413}
    \widetilde{B}^{(n)}_t=W^{(n)}_t+Z^{(n)}\left(Z^{(n),(-1)}(\ell^{(n)}_t) \right),\quad t\geq 0,
\end{equation}
where $Z^{(n),(-1)}(x):=\inf\{y\geq 0:Z^{(n)}(y)\geq  x\}$ is the generalized inverse of $Z^{(n)}$ and 
\[
    \ell^{(n)}_t:=-\min_{0\leq s\leq t} (W^{(n)}_s\wedge 0).
\]
\end{lemma}
\begin{proof}
    The proof follows from a straightforward computation, and we omit the details. 
\end{proof}
\begin{remark}
For $\bP$-a.s. fixed $\omega\in \Omega$, consider $w(t):=W^{(n)}_t(\omega)$ and $f(t):=Z^{(n)}(t,\omega)$. Then \eqref{eq:413} gives the solution to the deterministic Skorokhod problem associated with this $(w,f)$. 
\end{remark}

Comparing the representations of $B$ and $\widetilde{B}^{(n)}$ in \eqref{eq:414} and \eqref{eq:413}, respectively, we see that one of the main tasks is to establish convergence results for $W^{(n)}$ and $Z^{(n)}$. We collect the required properties in the following lemma.

\begin{lemma}\label{LM47}
The following weak convergences hold on $(D_\bR,d_\bR)$:
\[
    W^{(n)}\Rightarrow W,\quad Z^{(n)}\Rightarrow Z. 
\]
\end{lemma}
\begin{proof}
The first convergence $W^{(n)}\Rightarrow W$ follows readily from Donsker's invariance principle; see the proof of Lemma~\ref{LM79}.
To prove that $Z^{(n)}$ converges to $Z$, we use a criterion based on characteristic functions for processes with independent increments; see \cite[VII, Corollary 4.43]{JS03}. (It is straightforward to verify that \(Z^{(n)}=U^{(n)}/n\) has independent increments, although it is not a L\'evy process. In addition, the L\'evy process $Z$ has no fixed discontinuities: $\bP(\Delta Z(t)\neq 0)=0$ for all $t>0$, where $\Delta Z(t):=Z(t)-Z(t-)$. Thus, \cite[VII, Corollary 4.43]{JS03} applies in our case.)

To this end, let
\[
    g(x)_t:= \bE\left[\ee^{\ii xZ(t)} \right]=\exp\left\{t\left(\ii p_2 x+\int_{(0,\infty)}(\ee^{\ii xy}-1)\, p_4(\dd y) \right) \right\},\quad x\in \bR
\]
denote the characteristic function of $Z(t)$ for all $t\geq 0$. Write $h_x(y):= \ee^{\ii xy}-1$ for convenience. Using \eqref{eq:32-3} and the independence of $\eta_k$, $k\geq 1$, a straightforward computation shows that the characteristic function of $Z^{(n)}_t$ is
\begin{equation}\label{eq:413a}
\begin{aligned}
    g^{(n)}(x)_t&:=\bE\left[\ee^{\ii xZ^{(n)}(t)} \right] \\
    &=\exp\left\{\frac{\alpha_n}{n}\ii tx+\frac{\lfloor \alpha_n t\rfloor}{\alpha_n} \cdot \sum_{j=1}^\infty \left(\ee^{\ii x\cdot \frac{j}{n}}-1\right)\cdot p_4([j/n,(j+1)/n)) \right\}\\
    &=\exp\left\{\frac{\alpha_n}{n}\ii tx+\frac{\lfloor \alpha_n t\rfloor}{\alpha_n} \cdot \int_{(0,\infty)}h^{(n)}_x(y)\,p_4(\dd y) \right\} \quad x\in\bR,
\end{aligned}\end{equation}
where $h^{(n)}_x(y):=\sum_{j=1}^\infty h_x(j/n)\mathbf{1}_{[j/n,(j+1)/n)}$.

Fix two constants $T, M>0$. We aim to show that
\begin{equation}\label{eq:419}
   \lim_{n\rightarrow \infty} \sup_{0\leq t\leq T,|x|\leq M}\left|g^{(n)}(x)_t-g(x)_t \right|=0. 
\end{equation}
Using the inequality
\begin{equation}\label{eq:416}
    |\ee^{\ii z}-1|\leq 2(1\wedge |z|),\quad \forall z\in \bR,
\end{equation}
we obtain
\begin{equation}\label{eq:417}
     \sup_{0\leq t \leq T, |x|\leq M} \left| g(x)_t\right|\leq \exp\left\{2(M+1)\int_{(0,\infty)}(1\wedge y)\, p_4(\dd y)\right\}<\infty.  
\end{equation}
In addition, set
\[
         H^{(n)}(y):=\sup_{|x|\leq M}\left|h^{(n)}_x(y)-h_x(y)\right|. 
     \]
By the mean value theorem, $|h^{(n)}_x(y)-h_x(y)|\leq |x|/n$ for any $y>0$.
It follows that
\[
         \lim_{n\rightarrow \infty} H^{(n)}(y)=0,\quad \forall y>0. 
     \]
Using \eqref{eq:416} again, we obtain
\[
         |H^{(n)}(y)|\leq 4(1+M)\cdot (1\wedge y),\quad \forall n\geq 1, y>0.
     \]
The dominated convergence theorem then gives
\[
     \begin{aligned}
         &\limsup_{n\rightarrow \infty}\sup_{|x|\leq M}\left|\int_{(0,\infty)}h^{(n)}_x(y)\,p_4(\dd y)-\int_{(0,\infty)}h_x(y)\,p_4(\dd y) \right| \\
        \leq &\lim_{n\rightarrow \infty}\int_{(0,\infty)}H^{(n)}(y)\, p_4(\dd y)=0.
     \end{aligned}\]
Therefore,
\begin{equation}\label{eq:418}
\lim_{n\rightarrow \infty}\sup_{|x|\leq M}\left|\int_{(0,\infty)}h^{(n)}_x(y)\,p_4(\dd y)-\int_{(0,\infty)}h_x(y)\,p_4(\dd y) \right| =0.
    \end{equation}
Combining \eqref{eq:34-2}, \eqref{eq:417} and \eqref{eq:418} with the elementary estimate, valid for any complex-valued function $z=z(t,x)$,
\[
\sup_{t,x}|\ee^{z(t,x)}-1|=\sup_{t,x}\left|\sum_{k=1}^\infty \frac{z(t,x)^k}{k!}\right|\leq \sum_{k=1}^\infty \frac{\sup_{t,x}|z(t,x)|^k}{k!}=\exp\left\{\sup_{t,x}|z(t,x)|\right\}-1,
 \]
we obtain \eqref{eq:419}. 

    Finally, applying \cite[VII, Corollary 4.43]{JS03} gives $Z^{(n)}\Rightarrow Z$. This completes the proof. 
\end{proof}

The following lemma will be used to verify the third condition in Lemma~\ref{lem:skorokhod_continuity}.

\begin{lemma}\label{LM48}
Let $W'=(W'_t)_{t\geq 0}$ be a Brownian motion starting from $x_0\geq 0$ and defined on a
probability space $(\Omega_{W'},\sF_{W'},\mathbb{P}_{W'})$, and let
$Z'=(Z'(t))_{t\geq 0}$ be a c\`adl\`ag, strictly increasing real-valued process with $Z'_0=0$ defined on
another probability space
$(\Omega_{Z'},\sF_{Z'},\mathbb{P}_{Z'})$. Consider the product probability
space
\[
(\Omega',\sF',\mathbb{P}')
:=
\bigl(
\Omega_{W'}\times\Omega_{Z'},\,
\sF_{W'}\times\sF_{Z'},\,
\mathbb{P}_{W'}\times\mathbb{P}_{Z'}
\bigr),
\]
on which $W'$ and $Z'$ are realized in the canonical way and are therefore
independent. Define
\[
\ell'_t
:=
-\min_{0\leq s\leq t}\bigl(W'_s\wedge 0\bigr),
\qquad t\geq 0.
\]
Then, $\mathbb{P}'$-a.s., for every discontinuity point
$t^*\in(0,\infty)$ of the path $s\mapsto Z'(s)$, the equation
\[
\ell'_t=Z'(t^*-)
\]
has at most one solution $t\geq 0$.
\end{lemma}

\begin{proof}
(To simplify the notation, we suppress all primes throughout the proof.)
We first prove that for any fixed (deterministic) level $a>0$,
\begin{equation}\label{eq:423}
    \bP_W\left[\#\{t\geq 0:\ell_t=a\}>1\right]=0. 
\end{equation}
Indeed, define
\[
\tau_{-a}
:=
\inf\{t\geq 0:W_t=-a\}.
\]
It is clear that
\begin{equation}\label{eq:420}
    0<\tau_{-a}<\infty,\quad \ell_{\tau_{-a}}=a,\quad \bP_W\text{-a.s.}
\end{equation}
Moreover, since $\min_{0\leq s\leq t}W_s>-a$ for $t<\tau_{-a}$, it follows that
\begin{equation}\label{eq:421}
  \ell_t<a,\quad \text{for } t<\tau_{-a},\;\bP_W\text{-a.s.} 
\end{equation}
On the other hand, by the strong Markov property of $W$, the process
\[
   \breve{W}_t:= W_{t+\tau_{-a}}-W_{\tau_{-a}},\quad t\geq 0
\]
on $(\Omega_W,\sF_W,\bP_W)$ is a standard Brownian motion. Thus,
\[
    \min_{0\leq s\leq \delta}\breve{W}_s<0,\quad \forall \delta>0, \; \bP_W\text{-a.s.}
\]
This implies that $\min_{0\leq s\leq \tau_{-a}+\delta}W_s<-a$ for any $\delta>0$, $\bP_W$-a.s. Therefore,
\begin{equation}\label{eq:422}
    \ell_t>a,\quad \text{for }t>\tau_{-a},\; \bP_W\text{-a.s.}
\end{equation}
Combining \eqref{eq:420}, \eqref{eq:421} and \eqref{eq:422}, we obtain
\[
    \#\{t\geq 0:\ell_t=a\}=\#\{\tau_{-a}\}=1,\quad \bP_W\text{-a.s.},
\]
which establishes \eqref{eq:423}. 

We now apply this deterministic fixed-level result to the left limits of $Z$ at its
discontinuity points. Fix $m\in\mathbb{N}$ and consider
\[
\mathcal{T}_{m}
:=
\left\{
s\in(0,m]:
\Delta Z(s)>\frac{1}{m}
\right\},
\]
where $\Delta Z(s):=Z(s)-Z(s-)$ (with the convention $\Delta Z(0):=0$).
Clearly, $\mathcal{T}_{m}$ is a finite set. Let
\[
T_{m,1}<T_{m,2}<\cdots
\]
be the points of $\mathcal{T}_{m}$ arranged in increasing order, with the
convention that $T_{m,k}=\infty$ if $\mathcal{T}_{m}$ contains fewer than
$k$ points, and define
\[
A_{m,k}:=
Z(T_{m,k}-)\cdot \mathbf{1}_{\{T_{m,k}<\infty\}}.
\]
Note that both $T_{m,k}$ and $A_{m,k}$ are $\sF_Z$-measurable. (We assume throughout that the probability space $(\Omega_Z,\sF_Z,\bP_Z)$ is complete. The required measurability is elementary, though somewhat tedious to verify, so we only sketch the argument. Since $(\Delta Z(t))_{t\geq0}$ is an optional process, the debut theorem (see, e.g., \cite[Theorem~A5.2]{S88}) implies that the debut of the optional set
\[
\{(t,\omega_Z):\Delta Z(t,\omega_Z)>1/m\},
\]
namely,
\[
\inf\{t\geq0:\Delta Z(t,\omega_Z)>1/m\},
\]
is $\sF_Z$-measurable. In particular, $T_{m,1}$ is $\sF_Z$-measurable. Applying the same argument successively to the corresponding optional sets after $T_{m,k-1}$ yields the measurability of $T_{m,k}$ for every $k\geq1$. Finally, the measurability of $A_{m,k}$ follows directly from that of $T_{m,k}$ together with the left continuity of $(Z(t-))_{t>0}$.)

For each pair $(m, k)$, consider the subset of $\Omega=\Omega_W\times \Omega_Z$
\[
\Gamma_{m,k}
:=
\left\{(\omega_W,\omega_Z)\in \Omega:
T_{m,k}(\omega_Z)<\infty
\text{ and }
\#\{t\geq 0:\ell_t(\omega_W)=A_{m,k}(\omega_Z)\}>1
\right\}.
\]
This is an event in $\sF$. Indeed, since $t\mapsto \ell_t$ is continuous and
nondecreasing, the set $\{t\geq 0:\ell_t=A_{m,k}\}$ contains more than one
point if and only if there exist $r,s\in\mathbb{Q}_+$ with $r<s$ such
that
\[
\ell_r=\ell_s=A_{m,k}.
\]
Therefore,
\[
\Gamma_{m,k}
=
\bigcup_{\substack{r,s\in\mathbb{Q}_+\\ r<s}}
\left\{
T_{m,k}<\infty,\,
\ell_r=A_{m,k},\,
\ell_s=A_{m,k}
\right\}\in \sF.
\]
Now fix $\omega_Z\in\Omega_Z$ with
$T_{m,k}(\omega_Z)<\infty$.
By \eqref{eq:423},
the $\Omega_W$-section of $\Gamma_{m,k}$ satisfies
\[
\mathbb{P}_W
\left[
(\Gamma_{m,k})_{\omega_Z}
\right]
=
\mathbb{P}_W
\left[
\#\{t\geq 0:\ell_t=a\}>1
\right]
=0,
\]
where $a:=A_{m,k}(\omega_Z)>0$.
Fubini's theorem therefore yields
\begin{equation}\label{eq:424}
\begin{aligned}
\bP[\Gamma_{m,k}]=(\mathbb{P}_W\times\mathbb{P}_Z)[\Gamma_{m,k}]
&=
\int_{\{T_{m,k}<\infty\}}
\mathbb{P}_W
\left[
(\Gamma_{m,k})_{\omega_Z}
\right]
\,\mathbb{P}_Z(\dd\omega_Z)
=0.
\end{aligned}
\end{equation}

Finally, we can obtain from \eqref{eq:424} that
 \[
     \bP\left[\bigcup_{m,k\geq 1}\Gamma_{m,k} \right]=0. 
 \]
 It remains to note that the set of discontinuity points of $Z$ is
 \[
\bigcup_{m\geq 1}\mathcal{T}_m=\bigcup_{m,k\geq 1}
\left\{
T_{m,k}:T_{m,k}<\infty
\right\}.
\]
This completes the proof. 
\end{proof}

We are now in a position to complete the proof of Proposition~\ref{PRO43}.

\begin{proof}[Proof of Proposition~\ref{PRO43}]
    By the convergence results established in Lemma~\ref{LM47} and the Skorokhod representation theorem (see, e.g., \cite[Chapter~1, Theorem~1.8]{EK86}), we may construct, on a common probability space $(\Omega',\sF',\bP')$, c\`adl\`ag processes $W'^{(n)}$, $Z'^{(n)}$, $W'$, and $Z'$ such that:

\[
W'^{(n)}\overset{\mathrm{d}}=W^{(n)},\qquad
Z'^{(n)}\overset{\mathrm{d}}=Z^{(n)},\qquad
W'\overset{\dd}=W,\qquad
Z'\overset{\dd}=Z;
\]
for each $n$, $W'^{(n)}$ and $Z'^{(n)}$ are independent, and $W'$ and $Z'$ are independent; and
\begin{equation}\label{eq:425}
d_\bR\bigl(W'^{(n)},W'\bigr)\to 0,
\qquad
d_{\bR}\bigl(Z'^{(n)},Z'\bigr)\to 0,
\qquad \bP'\text{-a.s.}
\end{equation}
We further assume that the families $(W'^{(n)},W')$ and $(Z'^{(n)},Z')$ are constructed on two separate probability spaces, and that the common probability space $(\Omega',\sF',\bP')$ is their product space.

Since both $W'^{(n)}$ and $W'$ are a.s. continuous, it follows from Lemma~\ref{LMA2} that
 \begin{equation}\label{eq:426}
    d_{\ru, \bR}(W'^{(n)},W')\rightarrow 0,\quad \bP'\text{-a.s.}
 \end{equation}
By \eqref{eq:425} and Lemma~\ref{LMA1}~(3), we have
 \[
   d_{\bR_+}(Z'^{(n)}, Z')\rightarrow 0,\quad \bP'\text{-a.s.}
 \]
Let $Z'^{(n),(-1)}$ and $Z'^{(-1)}$ denote the generalized inverses of $Z'^{(n)}$ and $Z'$, respectively. In addition, set
 \[
     \ell'^{(n)}_t:=-\min_{0\leq s\leq t} (W'^{(n)}_s\wedge 0),\quad \ell'_t:=-\min_{0\leq s\leq t} (W'_s\wedge 0).
 \]
Then
\[
\widetilde{B}'^{(n)}_t:=W'^{(n)}_t+Z'^{(n)}\left(Z'^{(n),(-1)}(\ell'^{(n)}_t) \right),\quad t\geq 0
\]
has the same law as $\widetilde{B}^{(n)}$, and
\[
    B'_t=W'_t+Z'\left( Z'^{(-1)}(\ell'_t)\right),\quad t\geq 0
\]
has the same law as Feller's Brownian motion $B$. 

Combining \eqref{eq:425} and \eqref{eq:426} and applying Lemma~\ref{LM48} to $W'$ and $Z'$, we obtain that for $\bP'$-a.s. $\omega\in \Omega'$,
\[
    w_n(t):=W'^{(n)}_t(\omega), \quad  w_0(t):=W'_t(\omega)
\]
and
\[
    f_n(t):=Z'^{(n)}(t,\omega),\quad f_0(t):=Z'(t,\omega)
\]
satisfy all the conditions of Lemma~\ref{lem:skorokhod_continuity}. It follows that $d_E(\widetilde B'^{(n)}, B')\rightarrow 0$, $\bP'$-a.s. Since $\widetilde{B}'^{(n)}\overset{\dd}{=}\widetilde{B}^{(n)}$ and $B'\overset{\dd}{=}B$, we obtain \eqref{eq:410}. This completes the proof. 
\end{proof}

\begin{corollary}\label{COR49}
Let $L_t:=Z^{(-1)}(\ell_t)$ and $L^{(n)}_t:=Z^{(n),(-1)}(\ell^{(n)}_t)$ for $t\geq 0$ be given in \eqref{eq:414} and \eqref{eq:413}. Regard $(B,L)$ and $(\widetilde{B}^{(n)},L^{(n)})$ as random elements taking values in the product metric space
\begin{equation}\label{eq:427}
(D_E,d_E)\times (C_{\bR_+},d_{\ru, \bR_+}).
\end{equation}
Then $(\widetilde{B}^{(n)},L^{(n)})$ converges weakly to $(B,L)$ as $n\rightarrow \infty$. 
\end{corollary}
\begin{proof}
    Consider the primed realization used in the proof of Proposition~\ref{PRO43}, and define
\[
L'^{(n)}_t
:=
Z'^{(n),(-1)}\bigl(\ell'^{(n)}_t\bigr),
\qquad
L'_t
:=
Z'^{(-1)}\bigl(\ell'_t\bigr).
\]
Similarly, we regard $(\widetilde{B}'^{(n)},L'^{(n)})$ and $(B',L')$ as random elements taking values in the product space in \eqref{eq:427}. By construction,
\begin{equation}\label{eq:428}
(\widetilde{B}^{(n)},L^{(n)})
\overset{\mathrm{d}}{=}
(\widetilde{B}'^{(n)},L'^{(n)}),
\qquad
(B,L)
\overset{\mathrm{d}}{=}
(B',L').
\end{equation}
In addition to
\[
d_E(\widetilde{B}'^{(n)}, B')\rightarrow 0,
\quad \bP'\text{-a.s.},
\]
Lemma~\ref{lem:skorokhod_continuity} also yields
\[
d_{\ru,\bR_+}(L'^{(n)}, L')\rightarrow 0,
\quad \bP'\text{-a.s.}
\]
These, together with \eqref{eq:428}, lead to the desired conclusion.
\end{proof}


\section{Proof of Theorem~\ref{THM33} for \texorpdfstring{$p_1=0$}{p1 =0}}

We now extend the approximation to the case $p_1=0$ by incorporating a time change. This completes the second stage of the proof of Theorem~\ref{THM33}.

\subsection{Realization of BRW by time change}\label{SEC72}

In Proposition~\ref{PRO41}, we used the Skorokhod map, with an independent Bernoulli sequence $(\xi_k)_{k\geq 1}$ and a compound Poisson sequence $(\eta_k)_{k\geq 1}$, to construct a realization $(Y^{(n)}_k)_{k\geq0}$ of the BRW with jumping measure given by \eqref{eq:33-2}. Building on this construction, we now construct a BRW with jumping measure given by \eqref{eq:31a}, with $p_1=0$.
For this purpose, we introduce another i.i.d. sequence of geometric random variables, independent of both $(\xi_k)_{k\geq1}$ and $(\eta_k)_{k\geq1}$:
\begin{itemize}
\item[(Fc)] $(\vartheta_k)_{k\geq 1}$ is an i.i.d. sequence of random variables with
\[
    \bP[\vartheta_1=q]=(1-\beta_n)^{q-1}\beta_n,\quad q\geq 1,
\]
where $\beta_n$ is the constant given in \eqref{eq:31}.
\end{itemize}
Assume throughout that all these random variables are defined on a common probability space $(\Omega,\sF,\bP)$.

Let
\begin{equation}\label{eq:51-2}
V^{(n)}_0=0,\quad V_k^{(n)}
:=
\sum_{q=0}^{k-1}\mathbf{1}_{\{Y^{(n)}_q=0\}},
\qquad k\geq1,
\end{equation}
denote the number of visits of $(Y^{(n)}_k)_{k\geq0}$ to $0$ before time $k$. We then modify the time scale by introducing, at each such visit, an additional holding time at $0$ governed by the corresponding $\vartheta$-variable. More precisely, define
\begin{equation}\label{eq:75}
   \varsigma_q:=\left\lbrace
       \begin{aligned}
 &1,\qquad\qquad  \text{if }Y^{(n)}_q\neq 0,\\
&\vartheta_{V^{(n)}_q+1},\quad\, \text{if }Y^{(n)}_q=0,
 \end{aligned}
    \right.\quad q\geq 0,
\end{equation}
and
\[
    \tau(0)=0,\quad \tau(k):=\sum_{q=0}^{k-1}\varsigma_q,\quad k\geq 1. 
\]
We extend $(\tau(k))_{k\geq0}$ to a continuous, piecewise linear function $(\tau(t))_{t\geq0}$ by linear interpolation between consecutive integer times; that is, for $k< t< k+1$,
\[
\tau(t):=\tau(k)+(t-k)\bigl(\tau(k+1)-\tau(k)\bigr).
\]
Note that $\tau(0)=0$, $t\mapsto \tau(t)$ is strictly increasing and $\lim_{t\uparrow \infty}\tau(t)=\infty$. In particular, its generalized inverse $\tau^{(-1)}$ is also strictly increasing and satisfies that $\tau^{(-1)}(0)=0$ and $\lim_{t\uparrow \infty}\tau^{(-1)}(t)=\infty$.

The following result gives a realization of the BRW with jumping measure given by \eqref{eq:31a} (with $p_1=0$). 

\begin{proposition}\label{PRO51}
The discrete-time stochastic process
\begin{equation}\label{eq:52}
\widecheck{Y}^{(n)}_k:=Y^{(n)}_{\lfloor \tau^{(-1)}(k)\rfloor}, \quad k\geq 0
\end{equation}
on $(\Omega,\sF,\bP)$ is a BRW on $\bN$ with jumping measure
  \begin{equation}\label{eq:35-2}
    \fp_{j}^{(n)}=(1-\beta_n)\cdot \delta_{0,j}+\beta_n\cdot \left(\frac{1}{2}\delta_{1,j}+\frac{1}{2}\mu_n(\{j\})\right),\quad j\in \bN.
\end{equation}
\end{proposition}
\begin{proof}
 (For notational simplicity, we suppress the superscript ${}^{(n)}$ throughout the proof.) 
 Since $(Y_k)_{k\geq 0}$ takes values in $\bN$, it follows that $(\widecheck{Y}_k)_{k\geq 0}$ also takes values in $\bN$. 
To obtain the conclusion, we need to show that for any $k\geq 0$, $\Gamma\in \sigma(\widecheck{Y}_q:0\leq q\leq k)$ and any bounded function $g$ on $\bN$,
 \begin{equation}\label{eq:53}
     \bE\left[g(\widecheck{Y}_{k+1})\cdot \mathbf{1}_\Gamma  \right]=\bE \left[\widecheck Pg(\widecheck{Y}_k)\cdot \mathbf{1}_\Gamma \right],
 \end{equation}
 where $\widecheck Pg(i)=\sum_{j\in \bN}\widecheck p_{ij}g(j)$ and $(\widecheck p_{ij})_{i,j\in \bN}$ is the transition matrix of the BRW with jumping measure given by \eqref{eq:35-2}. 

Fix $k\geq 0$ and $g$ as in \eqref{eq:53}.
Suppose $\lfloor \tau^{(-1)}(k)\rfloor=m\geq 0$.
This means that, over the time interval $[0,k]\cap \bN$, the process $\widecheck{Y}$ traverses the path segment $(Y_q)_{0\leq q\leq m}$, with additional holding periods at $0$ inserted whenever $Y$ visits $0$. For any $\mathbf{y}:=(y_1,\cdots,y_m)\in \bN^m$, on the event
\[
    \{Y_1=y_1,\cdots,Y_m=y_m\}, 
\]
the set $I_{\mathbf{y}}$ of successive times (possibly empty)
\[
0\leq i_1<i_2<\cdots<i_j\leq m
\]
at which $Y$ visits $0$ is completely determined by $y_1,\cdots,y_m$. At the $q$-th such visit, corresponding to time $i_q$, the process $\widecheck{Y}$ remains at $0$ for an additional holding time $\vartheta_q$, for each $1\leq q\leq j$. Let
\[
     J_{\mathbf{y}}:=\left\{\mathbf{q}:=(q_0,q_1,\cdots,q_{m-1})\in \bN^{m}:q_i\geq 1 \text{ and }q_i=1\text{ whenever }i\notin I_{\mathbf{y}}\right\}. 
 \]
Then
\[
\begin{aligned}
\Omega
={}&
\bigcup_{m\geq0}
\bigcup_{\mathbf{y}\in\bN^m}
\bigcup_{\mathbf{q}\in J_{\mathbf{y}}}
\Gamma_{m,\mathbf{y},\mathbf{q}},
\end{aligned}
\]
where $\Gamma_{m,\mathbf{y},\mathbf{q}}=\{Y_1=y_1,\ldots,Y_m=y_m,\varsigma_0=q_{0},\ldots,\varsigma_{m-1}=q_{m-1}, q_0+\cdots+q_{m-1}
    \leq k
    < q_0+\cdots+q_{m-1}+\varsigma_m\}$.
On the event $\Gamma_{m,\mathbf{y},\mathbf{q}}$, the values
\[
     \widecheck{Y}_0, \widecheck{Y}_1, \cdots, \widecheck{Y}_k
 \]
are deterministic.
Thus, for any $\Gamma=\{\widecheck{Y}_1=\widecheck{y}_1,\cdots,\widecheck{Y}_k=\widecheck{y}_k\}\in \sigma(\widecheck{Y}_q: 0\leq q\leq k\}$, $\Gamma_{m,\mathbf{y},\mathbf{q}}\subset \Gamma$ or $\Gamma_{m,\mathbf{y},\mathbf{q}}\cap \Gamma=\emptyset$. Therefore, it suffices to prove \eqref{eq:53} for each $\Gamma_{m,\mathbf{y},\mathbf{q}}$. 

Now consider $\Gamma=\Gamma_{m,\mathbf{y},\mathbf{q}}$ in \eqref{eq:53} for non-empty $\Gamma_{m,\mathbf{y},\mathbf{q}}$. In particular, $k\geq q_0+\cdots+q_{m-1}$. When $y_m\neq 0$, we have $\varsigma_m=1$ and $\widecheck{Y}_{k+1}=Y_{m+1}$. By the Markov property of $Y$ and the independence between $Y$ and the $\vartheta$-sequence, the left-hand side of \eqref{eq:53} is equal to
\[
\begin{aligned}
  &  \bE\left[g(Y_{m+1});Y_1=y_1,\ldots, Y_m=y_m \right]\cdot \bP\left[\vartheta_1=q_{i_1},\ldots,\vartheta_j=q_{i_j} \right]\\
  =&\frac{1}{2}\left(g(y_m+1)+g(y_m-1)\right)\bP\left[Y_1=y_1,\ldots, Y_m=y_m  \right]\cdot \bP\left[\vartheta_1=q_{i_1},\ldots,\vartheta_j=q_{i_j} \right]\\
  =&\widecheck Pg(y_m)\bP[\Gamma]. 
\end{aligned}\]
Since $\widecheck{Y}_k=Y_m=y_m$ on $\Gamma$, the right-hand side of \eqref{eq:53} is also equal to $\widecheck Pg(y_m)\bP[\Gamma]$, which establishes \eqref{eq:53} in the case $y_m\neq 0$. Finally, we consider the case $y_m=0$. Note that $m=i_j\in I_\mathbf{y}$ and $\varsigma_m=\vartheta_j$ is a geometric random variable independent of $\{Y_1,\cdots,Y_m,\varsigma_0,\cdots,\varsigma_{m-1}\}$. On the event
\[
    \Gamma^+:=\Gamma\cap \{\vartheta_j> k+1-(q_0+\cdots+q_{m-1})\}=\Gamma_0\cap \{\vartheta_j> k+1-(q_0+\cdots+q_{m-1})\},
\]
where $\Gamma_0:=\{Y_1=y_1,\ldots,Y_m=y_m,\varsigma_0=q_{0},\ldots,\varsigma_{m-1}=q_{m-1}\}$ is independent of $\vartheta_j$, we have $\widecheck{Y}_{k+1}=\widecheck{Y}_k=Y_m=0$. On the event
\[
     \Gamma^-:=\Gamma_0\cap \{\vartheta_j=k+1-(q_0+\cdots+q_{m-1})\},
\]
we have $\widecheck{Y}_k=Y_m=0$ while $\widecheck{Y}_{k+1}=Y_{m+1}$. Therefore, the left-hand side of \eqref{eq:53} is equal to
\[
\begin{aligned}
    &\bE\left[g(0) ;\Gamma^+\right]+\bE\left[g(Y_{m+1});\Gamma^- \right] \\
    =&g(0)\bP[\Gamma_0]\bP[\vartheta_j>\tilde k]+\bE\left[g(Y_{m+1});\Gamma_0 \right]\cdot \bP[\vartheta_j=\tilde k] \\
    =&g(0)\bP[\Gamma_0](1-\beta_n)^{\tilde k}+\frac{1}{2}\left(g(1)+\sum_{j\in \bN}g(j)\mu(\{j\}) \right)\bP[\Gamma_0]\cdot \beta_n(1-\beta_n)^{\tilde k-1}, 
\end{aligned}\]
where $\tilde k:=k+1-(q_0+\cdots+q_{m-1})$. Note that 
\[
    \bP[\Gamma]=\bP[\Gamma_0]\bP[\vartheta_j\geq \tilde k]=(1-\beta_n)^{\tilde k-1}\bP[\Gamma_0].
\]
A straightforward computation then shows that the left-hand side of \eqref{eq:53} equals
\[
    \left[(1-\beta_n)\cdot g(0)+\frac{\beta_n}{2}\left(g(1)+\sum_{j\in \bN}g(j)\mu(\{j\}) \right) \right]\cdot \bP[\Gamma]=\widecheck Pg(0)\cdot \bP[\Gamma]. 
\]
The right-hand side of \eqref{eq:53} is also equal to $\widecheck Pg(0)\bP[\Gamma]$. This establishes \eqref{eq:53} in the case $y_m=0$ and completes the proof. 
\end{proof}

\subsection{Proof of Theorem~\ref{THM33} for $p_1=0$}

By Proposition~\ref{PRO51}, to establish Theorem~\ref{THM33} in the case $p_1=0$, it remains to show that
\[
\frac{1}{n}Y^{(n)}_{\lfloor\tau^{(-1)}(\lfloor n^2t\rfloor)\rfloor},\quad t\geq 0,
\]
converges weakly to $\widecheck{B}$. The construction of $\tau(t)$ shows that $\lfloor\tau^{(-1)}(\lfloor n^2t\rfloor)\rfloor=\lfloor\tau^{(-1)}(n^2t)\rfloor$ for any $t\geq 0$. It follows that
\[
     \frac{1}{n}Y^{(n)}_{\lfloor\tau^{(-1)}(\lfloor n^2t\rfloor)\rfloor}=\frac{1}{n}Y^{(n)}_{\lfloor\tau^{(-1)}(n^2t)\rfloor}, \quad t\geq 0.
\]
In view of Corollary~\ref{COR42}, Theorem~\ref{THM33} for $p_1=0$ follows from the following result.

\begin{proposition}\label{PRO52}
Define
\begin{equation}\label{eq:51}
\widecheck{B}^{(n)}_t:=\frac{1}{n}Y^{(n)}_{\tau^{(-1)}(n^2t)},\quad \forall t\geq 0,
\end{equation}
where the continuous-time process $(Y^{(n)}_t)_{t\geq 0}$ is defined by \eqref{eq:32}.
Then $\widecheck{B}^{(n)}$ converges weakly to $\widecheck{B}$ on $(D_E,d_E)$. 
\end{proposition}

Before proving Proposition~\ref{PRO52}, we collect some facts and auxiliary lemmas. 
Note that \(\widecheck{B}^{(n)}\) can be represented as a time-changed version of the rescaled process \(\widetilde B^{(n)}_t=\frac{1}{n}Y^{(n)}_{n^2t}\), \(t\geq0\). Indeed, define
\[
    \mathfrak{f}_n(t):=\frac{1}{n^2}\tau(n^2t),\quad t\geq 0.
\]
A straightforward calculation shows that
\begin{equation}\label{eq:55-4}
\widecheck{B}^{(n)}_t=\widetilde B^{(n)}_{\mathfrak{f}_n^{(-1)}(t)},\quad t\geq 0,
\end{equation}
where \(\mathfrak{f}_n^{(-1)}\) denotes the generalized inverse of \(\mathfrak{f}_n\).

\begin{lemma}\label{LM53}
Let $\tilde{\mathfrak{f}}_n(t):=\frac{1}{n^2}\tau(\lfloor n^2t\rfloor)$ for $t\geq 0$.
Then, for any $T>0$ and $\varepsilon>0$,
\begin{equation}\label{eq:55-2}
  \lim_{n\rightarrow \infty}  \bP\left[\sup_{0\leq t\leq T}\left|\tilde{\mathfrak{f}}_n(t)-(t+p_3L^{(n)}_t) \right|>\varepsilon \right]=0,
\end{equation}
where $L^{(n)}$ is defined as in Corollary~\ref{COR49}. 
\end{lemma}
\begin{proof}
We first note that
\[
    \tilde{\mathfrak{f}}_n(t)=\frac{\lfloor n^2t\rfloor}{n^2}+\frac{p_3}{2\alpha_n} V^{(n)}_{\lfloor n^2t\rfloor}+R_n(t),
\]
where $V^{(n)}$ is defined as \eqref{eq:51-2} and
\begin{equation}\label{eq:58-3}
    R_n(t):=\frac{1}{n^2}\sum_{q=1}^{V^{(n)}_{\lfloor n^2t\rfloor}} (\vartheta_q-\bE \vartheta_q)=\frac{1}{n^2}\sum_{q=1}^{V^{(n)}_{\lfloor n^2t\rfloor}} (\vartheta_q-1/\beta_n).  
\end{equation}
In addition, write $\mathfrak{c}^{(n)}_t:=t+p_3L^{(n)}_t$ and $\tilde{\mathfrak{c}}^{(n)}_t:=\frac{\lfloor n^2t\rfloor}{n^2}+p_3L^{(n)}_{\frac{\lfloor n^2t\rfloor}{n^2}}$ for $t\geq 0$.
A straightforward computation yields
\begin{equation}\label{eq:55}
        L^{(n)}_{k/n^2}=U^{(n),(-1)}\left(-\min_{0\leq u\leq k}(S^{(n)}_u\wedge 0)\right)=\frac{A_{k}}{\alpha_n},\quad \forall k\in \bN,
    \end{equation}
and
\[
        \sup_{t\geq 0}\left|L^{(n)}_{t/n^2}-L^{(n)}_{\lfloor t \rfloor/n^2} \right|\leq \frac{1}{\alpha_n},\quad \bP\text{-a.s.},
    \]
where $A$ is given by \eqref{eq:39}, namely,
\[
        A_k=\sum_{q=0}^{k-1}\mathbf{1}_{\{Y^{(n)}_q=0,\ \xi_{q+1}=-1\}}.
    \]
(We retain only the superscript ${}^{(n)}$ of $Y^{(n)}$.) It follows that
\begin{equation}\label{eq:59-2}
        \tilde{\mathfrak{c}}^{(n)}_t=\frac{\lfloor n^2t\rfloor}{n^2}+\frac{p_3}{\alpha_n}A_{\lfloor n^2t\rfloor}
    \end{equation}
and
\begin{equation}\label{eq:57-2}
        \sup_{t\geq 0} \left|\mathfrak{c}^{(n)}_t-\tilde{\mathfrak{c}}^{(n)}_t \right|\leq \frac{1}{n^2}+\frac{p_3}{\alpha_n},\quad \bP\text{-a.s.}
    \end{equation}

    Next, we claim that for any $T>0$ and $\varepsilon>0$,
    \begin{equation}\label{eq:57}
    \lim_{n\rightarrow \infty}  \bP\left[\sup_{0\leq t\leq T}\left|\frac{V^{(n)}_{\lfloor n^2t\rfloor}}{2\alpha_n} -\frac{A_{\lfloor n^2t\rfloor}}{\alpha_n} \right|>\varepsilon\right]=0,
    \end{equation}
    To this end, define
    \begin{equation}\label{eq:58}
        M_k:=\frac{1}{2}V^{(n)}_k-A_k,\quad 0\leq k\leq N,
    \end{equation}
    where $N:=\lfloor n^2T\rfloor$ for convenience.
    It is straightforward to verify that $M=(M_k)_{0\leq k\leq N}$ is a bounded discrete-time martingale with quadratic variation process $\left(\frac{1}{4}V^{(n)}_k\right)_{0\leq k\leq N}$. In particular, $M^2-\frac{1}{4}V^{(n)}$ is also a martingale. For any $K>0$, define
\[
    \sigma_K:=\inf\{0\leq k\leq N:V_k\geq K\alpha_n\}. 
\]
By Doob's $L^p$-inequality (with $p=2$), we have
\begin{equation}\label{eq:56}
    \bP\left[\sup_{k\leq \sigma_K\wedge N}|M_k|>\alpha_n\varepsilon\right]\leq \frac{1}{\alpha_n^2\varepsilon^2}\bE [V^{(n)}_{\sigma_K\wedge N}]\leq \frac{K}{\alpha_n\varepsilon^2}.
\end{equation}
On the event $\{\sigma_K\leq N\}$,
\[
    K\alpha_n\leq V^{(n)}_{\sigma_K}=2(M_{\sigma_K}+A_{\sigma_K})\leq 2(|M_{\sigma_K}|+A_{\sigma_K}).
\]
It follows from Doob's $L^p$-inequality again that
\begin{equation}\label{eq:58-2}
\begin{aligned}
    \bP\left[\sigma_K\leq N\right]&\leq \bP\left[\left|M_{\sigma_K}\right|\geq K\alpha_n/4; \sigma_K\leq N\right]+\bP\left[A_{\sigma_K}\geq K\alpha_n/4; \sigma_K\leq N \right]\\
    &\leq \bP\left[\sup_{k\leq \sigma_K\wedge  N}\left|M_{\sigma_K}\right|\geq K\alpha_n/4\right]+\bP[A_N\geq K\alpha_n/4] \\
    &\leq \frac{4}{K\alpha_n}+\bP\left[L^{(n)}_T\geq K/4\right]. 
\end{aligned}\end{equation}
This, together with \eqref{eq:56}, yields
 \[
 \begin{aligned}
      \bP\left[\sup_{0\leq t\leq T}\left|\frac{V^{(n)}_{\lfloor n^2t\rfloor}}{2\alpha_n} -\frac{A_{\lfloor n^2t\rfloor}}{\alpha_n} \right|>\varepsilon\right]&\leq \bP\left[\sup_{0\leq k\leq N}|M_k|>\alpha_n\varepsilon;\sigma_K>N\right]+\bP[\sigma_K\leq N] \\
      &\leq \frac{K}{\alpha_n\varepsilon^2}+\frac{4}{K\alpha_n}+\bP[L^{(n)}_T\geq K/4].
 \end{aligned}\]
Since $L^{(n)}\Rightarrow L$ on $(C_{\bR_+},d_{\ru,\bR_+})$, as established in Corollary~\ref{COR49}, we may assume without loss of generality that \(L^{(n)}_T\) converges weakly to \(L_T\) as a sequence of real-valued random variables.  Therefore,
 \[
     \limsup_{n\rightarrow \infty} \bP\left[\sup_{0\leq t\leq T}\left|\frac{V^{(n)}_{\lfloor n^2t\rfloor}}{2\alpha_n} -\frac{A_{\lfloor n^2t\rfloor}}{\alpha_n} \right|>\varepsilon\right]\leq \bP[L_T\geq K/4]
 \]
for all $K>0$. Letting $K\uparrow \infty$ then leads to \eqref{eq:57}. 

 Third, we prove that for any $T>0$ and $\varepsilon>0$,
 \begin{equation}\label{eq:59}
   \lim_{n\rightarrow \infty}  \bP\left[\sup_{0\leq t\leq T}\left|R_n(t)\right|>\varepsilon\right]=0. 
 \end{equation}
 Using the same notation as in Step 2, including \(N=\lfloor n^2T\rfloor\) and \(\sigma_K\), we have
 \begin{equation}\label{eq:513-2}
 \begin{aligned}
    \bE\left[ \sup_{0\leq t\leq T}|R_n(t)|^2; V_N\leq K\alpha_n\right]&\leq \frac{1}{n^4} \bE\left[\sup_{1\leq k\leq K\alpha_n}\left|\sum_{q=1}^k (\vartheta_q-1/\beta_n) \right|^2 \right] \\
    &\leq \frac{4}{n^4}
\bE \left[\left|\sum_{q=1}^{\lfloor K\alpha_n\rfloor} (\vartheta_q-1/\beta_n) \right|^2 \right]  \\
&=\frac{4\lfloor K\alpha_n\rfloor}{n^4}\cdot \frac{1-\beta_n}{\beta_n^2},
\end{aligned}\end{equation}
where the second inequality follows from Doob's \(L^p\)-inequality.
Note that
\[
    \frac{1-\beta_n}{\beta_n^2}=\frac{2n^2\alpha_np_3+n^4p_3^2}{4\alpha_n^2}. 
\]
Therefore, the expression above converges to \(0\) as \(n\to\infty\). On the other hand,
\[
\begin{aligned}
    \bP\left[\sup_{0\leq t\leq T}\left|R_n(t)\right|>\varepsilon\right]&\leq \bP\left[\sup_{0\leq t\leq T}\left|R_n(t)\right|>\varepsilon; V_N\leq K\alpha_n\right]+\bP[V_N\geq K\alpha_n]\\
    &\leq \frac{1}{\varepsilon^2}\bE\left[ \sup_{0\leq t\leq T}|R_n(t)|^2; V_N\leq K\alpha_n\right]+\bP[\sigma_K\leq N].
\end{aligned}\]
It then follows from \eqref{eq:58-2} that
\[
    \limsup_{n\rightarrow \infty}  \bP\left[\sup_{0\leq t\leq T}\left|R_n(t)\right|>\varepsilon\right]\leq \bP[L_T\geq K/4]
\]
for all $K>0$. Letting $K\uparrow \infty$, we obtain \eqref{eq:59}. 

Finally, combining \eqref{eq:57-2}, \eqref{eq:57}, and \eqref{eq:59}, we obtain \eqref{eq:55-2}. This completes the proof.
   \end{proof}

The following lemma is a standard fact in the theory of convergence of stochastic processes and will be used repeatedly in the proof of Proposition~\ref{PRO52}.

\begin{lemma}\label{LM54}
Let $\mathcal{X}^{(n)}=(\mathcal{X}^{(n)}_t)_{t\geq 0}$ and $\mathcal{Y}^{(n)}=(\mathcal{Y}^{(n)}_t)_{t\geq 0}$ be two sequences of $\bR_+$-valued c\`adl\`ag processes on $(\Omega,\sF,\bP)$. If, for any $T>0$, $\sup_{0\leq t\leq T}|\mathcal{X}^{(n)}_t-\mathcal{Y}^{(n)}_t|$ converges in probability to $0$ as $n\rightarrow \infty$, then
\[
d_{\bR_+}(\mathcal{X}^{(n)},\mathcal{Y}^{(n)})
\]
also converges in probability to $0$ as $n\rightarrow \infty$. 
\end{lemma}
\begin{proof}
Note that for $f(\cdot),g(\cdot)\in D_{\bR_+}$ and any $T>0$,
 \[
 \begin{aligned}
     d_{\bR_+}(f,g)&\leq \int_0^\infty \ee^{-s} \left(\sup_{0\leq t\leq s}|f(t)-g(t)|\wedge 1\right) \dd s \\
     &\leq \left(1-\ee^{-T}\right)\sup_{0\leq t\leq T}|f(t)-g(t)|+\ee^{-T};
 \end{aligned}\]
see \eqref{eq:A5}.
For any $\varepsilon>0$, take $T_\varepsilon>0$ such that $\ee^{-T_\varepsilon}=\varepsilon/2$. It then follows that
 \[
\bP\left[d_{\bR_+}(\mathcal{X}^{(n)},\mathcal{Y}^{(n)})>\varepsilon \right]\leq \bP\left[\sup_{0\leq t\leq T_\varepsilon}|\mathcal{X}^{(n)}_t-\mathcal{Y}^{(n)}_t|>\varepsilon/(2-\varepsilon) \right]\rightarrow 0
 \]
as $n\rightarrow \infty$. This completes the proof. 
\end{proof}

Now we are in a position to complete the proof of Proposition~\ref{PRO52}. 

\begin{proof}[Proof of Proposition~\ref{PRO52}]
    We first assert that $(\widetilde{B}^{(n)}, \mathfrak{f}_n)$ converges weakly to $(B,\mathfrak{f})$, where both $(\widetilde{B}^{(n)},\mathfrak{f}_n)$ and $(B,\mathfrak{f})$ are regarded as random elements of the product metric space
    \[
       S:= (D_E, d_E)\times (D_{\bR_+}, d_{\bR_+}).
    \]
    (Note that $\mathfrak{f}_n,\mathfrak{f}\in \mathscr C_{\uparrow \uparrow}$, but $t\mapsto \tilde{\mathfrak{f}}_n(t)$ is only c\`adl\`ag.)
    
 Indeed, set $\mathfrak{c}^{(n)}_t:=t+p_3L^{(n)}_t$ as in the proof of Lemma~\ref{LM53}. It follows from Corollary~\ref{COR49} that $(\tilde{B}^{(n)},\mathfrak{c}^{(n)})$ converges weakly to $(B,\mathfrak{f})$ on $S$.
    By Lemmas~\ref{LM53} and \ref{LM54}, $d_{\bR_+}(\mathfrak{c}^{(n)},\tilde{\mathfrak{f}}_n)$ converges in probability to $0$. Applying \cite[Chapter 3, Corollary~3.3]{EK86}, we obtain that $(\widetilde{B}^{(n)},\tilde{\mathfrak{f}}_n)$ converges weakly to $(B,\mathfrak{f})$ on $S$. In particular, $\tilde{\mathfrak{f}}_n$ converges weakly to $\mathfrak{f}$ on $(D_{\bR_+}, d_{\bR_+})$. Using \cite[Chapter 3, Proposition 10.4]{EK86} (see its proof), we obtain that $d_{\bR_+}(\mathfrak{f}_n,\tilde{\mathfrak{f}}_n)$ converges in probability to $0$. Combining this with the established fact that $(\widetilde{B}^{(n)},\tilde{\mathfrak{f}}_n)$ converges weakly to $(B,\mathfrak{f})$ on $S$ and applying \cite[Chapter 3, Corollary~3.3]{EK86} again, we conclude that $(\widetilde{B}^{(n)}, \mathfrak{f}_n)$ converges weakly to $(B,\mathfrak{f})$ on $S$. 

  Since $\mathfrak{f}_n,\mathfrak{f}\in \mathscr C_{\uparrow \uparrow}$ holds $\bP$-a.s. and the Skorokhod metric $d_{\bR_+}$ is equivalent to the uniform metric $d_{\ru, \bR_+}$ on $\mathscr C_{\uparrow \uparrow}$ (see Lemma~\ref{LMA2}), the Skorokhod representation theorem yields that $(\widetilde{B}^{(n)},\mathfrak{f}_n)$ converges weakly to $(B,\mathfrak{f})$ on
    \[
        (D_E, d_E)\times (\mathscr C_{\uparrow \uparrow}, d_{\bR_+})=(D_E, d_E)\times (\mathscr C_{\uparrow \uparrow}, d_{\ru,\bR_+}).
    \]
    Let $\Phi$ denote the operation from $(D_E, d_E)\times (\mathscr C_{\uparrow \uparrow}, d_{\ru,\bR_+})$ to $(D_E,d_E)$ given by \eqref{eq:A4}. Note that $\widecheck{B}=\Phi\big((B,\mathfrak{f})\big)$ and $\widecheck{B}^{(n)}=\Phi\big((\widetilde{B}^{(n)},\mathfrak{f}_n)\big)$; see \eqref{eq:55-3} and \eqref{eq:55-4}. Since $\Phi$ is continuous, the continuous mapping theorem yields that $\widecheck{B}^{(n)}$ converges weakly to $\widecheck{B}$ on $(D_E,d_E)$. This completes the proof.
\end{proof}

We establish a stronger convergence result than that asserted in Proposition~\ref{PRO52}, which will be used in the final stage of the proof of Theorem~\ref{THM33}.

\begin{corollary}\label{COR55}
As $n\rightarrow \infty$,
\begin{equation}\label{eq:515}
    (\widecheck{B}^{(n)}, L^{(n)}_{\mathfrak{f}^{(n),(-1)}})\Rightarrow (\widecheck{B}, L_{\mathfrak{f}^{(-1)}})
\end{equation}
on $(D_E,d_E)\times (C_{\bR_+}, d_{\ru,\bR_+})$.
\end{corollary}
\begin{proof}
As in the proof of Proposition~\ref{PRO52}, Corollary~\ref{COR49} yields
\[
(\widetilde{B}^{(n)},L^{(n)},\mathfrak{c}^{(n)})\Rightarrow (B,L,\mathfrak{f})
\]
as random elements in $(\overline{S},d_{\overline{S}})$, where
\[
\overline{S}:=D_E\times C_{\bR_+}\times\mathscr C_{\uparrow\uparrow}
\]
is equipped with the product metric $d_{\overline{S}}$ induced by $d_E$, $d_{\bR_+}$, and $d_{\bR_+}$ on the respective factors. Equivalently, $\overline{S}$ carries the product topology induced by $d_E$, $d_{\ru,\bR_+}$, and $d_{\ru,\bR_+}$.

As in the second paragraph of the proof of Proposition~\ref{PRO52}, a similar argument yields
\[
(\widetilde{B}^{(n)},L^{(n)},\mathfrak{f}^{(n)})\Rightarrow (B,L,\mathfrak{f})
\]
on $(\overline{S},d_{\overline{S}})$. By Corollary~\ref{CORA5}, the mapping
\[
\overline{\Phi}:(\overline{S},d_{\overline{S}})\rightarrow (D_E,d_E)\times(C_{\bR_+},d_{\ru,\bR_+}),\quad (x,y,z)\mapsto (x\circ z^{(-1)},y\circ z^{(-1)}),
\]
is continuous. The desired convergence then follows, completing the proof.
\end{proof}


\section{Proof of Theorem~\ref{THM33} for general case}

We now complete the proof of Theorem~\ref{THM33} by applying the killing operation to the approximations constructed in the previous section. To simplify the exposition, we assume throughout this section that $p_1>0$.

\subsection{Realization of BRW} 

To construct the killed process in our discrete approximation, we introduce the following random variable:
\begin{itemize}
    \item[(Fd)] An exponential random variable $\mathfrak{e}^{(n)}$ with parameter $1$, independent of the sequences $\xi$, $\eta$, and $\vartheta$ in (Fa), (Fb), and (Fc).
\end{itemize}
Without loss of generality, we assume that $\mathfrak{e}^{(n)}$ and these sequences are defined on the same probability space $(\Omega,\sF,\bP)$. (The superscript $^{(n)}$ is suppressed for $\xi, \eta$ and $\vartheta$ but retained for $\mathfrak{e}^{(n)}$ to distinguish it from $\mathfrak{e}$ in \eqref{eq:65-2}.)

Recall that the time-changed process $\widecheck{Y}^{(n)}=(\widecheck{Y}^{(n)}_k)_{k\geq 0}$ is defined in \eqref{eq:52}. Define its ``local time" at $0$ by
\[
  \widecheck{L}^{(n)}_0:=0,\quad   \widecheck{L}^{(n)}_k:=\sum_{q=0}^{k-1}\mathbf{1}_{\{\widecheck{Y}^{(n)}_q=0\}},\quad k\geq 1,
\]
and extend it to continuous time by linear interpolation:
\[
    \widecheck{L}^{(n)}_t:=(k-t)\widecheck{L}^{(n)}_{k-1}+(t-k+1)\widecheck{L}^{(n)}_k,\quad t\in(k-1,k),\ k\geq 1.
\]
The killing time is then defined by
\begin{equation}\label{eq:81}
    \mathfrak{t}^{(n)}:=\inf\left\{k\geq 0: \frac{\beta_n p_1}{2\alpha_n}\widecheck{L}^{(n)}_k\geq \mathfrak{e}^{(n)}\right\},
\end{equation}
and we define the killed process $\widecheck{Y}^{(n),\dagger}$ as
\begin{equation}\label{eq:62}
    \widecheck{Y}^{(n), \dagger}_k:=\left\lbrace
    \begin{aligned}
    &\widecheck{Y}^{(n)}_k,&\quad &k<\mathfrak{t}^{(n)}, \\
    &\Delta, & & k\geq \mathfrak{t}^{(n)}.
    \end{aligned}
    \right.
\end{equation}
The following result holds.

\begin{proposition}\label{PRO61}
    The process $\widecheck{Y}^{(n),\dagger}=(\widecheck{Y}^{(n),\dagger}_k)_{k\geq 0}$ obtained by killing $\widecheck{Y}^{(n)}$ at time $\mathfrak{t}^{(n)}$ has the same law as $X^{(n)}$ in Theorem~\ref{THM33}.
\end{proposition}
\begin{proof}
(For simplicity, we suppress all superscripts ${}^{(n)}$ throughout. In particular, we write $\widecheck{Y}^{\dagger}$ for the killed process $\widecheck{Y}^{(n),\dagger}$.) 
    It suffices to show that, for any $m\geq 0$, any bounded function $g$ on $\bN$ (with $g(\Delta):=0$), and any sequence $y_1,\cdots, y_m\in \bN_\Delta$,
    \begin{equation}\label{eq:61}
        \bE \left[g(\widecheck{Y}^{\dagger}_{m+1}) \cdot \mathbf{1}_\Gamma \right]=\bE\left[\widecheck{P}^\dagger g(\widecheck{Y}^{\dagger}_m)\cdot \mathbf{1}_{\Gamma} \right],
    \end{equation}
    where $\widecheck{P}^\dagger$ is the transition matrix of $X$ in Theorem~\ref{THM33} and
    \[
        \Gamma:=\{\widecheck{Y}^\dagger_1=y_1,\cdots, \widecheck{Y}^\dagger_m=y_m\}.
    \]

    We always restrict the discussion to events $\Gamma$ of positive probability. If $y_q=\Delta$ for some $1\leq q\leq m$, then $\widecheck{Y}^\dagger_k=0$ on $\Gamma$ for all $k\geq q$.
In this case, both sides of \eqref{eq:61} are zero, so the desired equality holds trivially.

Henceforth, we assume that $\{y_1,\cdots, y_m\}\subset \bN$. In particular, 
\[
    \Gamma= \{\widecheck Y_1=y_1,\cdots, \widecheck Y_m=y_m,\mathfrak{t}>m\}=\left\{\widecheck Y_1=y_1,\cdots, \widecheck Y_m=y_m,\frac{\beta_n p_1}{2\alpha_n}\widecheck{L}_m< \mathfrak{e} \right\}.
\]
Since $\widecheck{Y}_0=Y_0=\lceil nx_0\rceil$, we have
\[
\widecheck{L}_m\equiv \sum_{q=1}^{m-1}\delta_{0,y_q}+\delta_{0,\lceil nx_0 \rceil}=:\upsilon_m
\]
on $\Gamma_0:=\{\widecheck Y_1=y_1,\cdots, \widecheck Y_{m-1}=y_{m-1}, \widecheck{Y}_m=y_m\}$. 

If $y_m\neq 0$, then $\widecheck{L}_{m+1}=\widecheck L_{m}\equiv \upsilon_m$ on $\Gamma$. This implies that $\mathfrak{t}>m+1$ on $\Gamma$ and, in particular, that $\widecheck{Y}^\dagger_{m+1}=\widecheck{Y}_{m+1}$ on $\Gamma$. By the independence of $\mathfrak{e}$ and $\widecheck{Y}$ and the Markov property of $\widecheck{Y}$ established in Proposition~\ref{PRO51}, the left-hand side of \eqref{eq:61} is equal to
\[
\begin{aligned}
&\bE\left[g(\widecheck{Y}_{m+1})\cdot \mathbf{1}_{\Gamma_0} \right]\cdot \bP[\mathfrak{e}> \beta_n p_1 \upsilon_m/(2\alpha_n)] \\
=&\bE\left[\widecheck Pg(\widecheck{Y}_{m})\cdot \mathbf{1}_{\Gamma_0} \right]\cdot \bP[\mathfrak{e}> \beta_n p_1 \upsilon_m/(2\alpha_n)] \\
=&\frac{1}{2}(g(y_m-1)+g(y_m+1))\bP[\Gamma],
\end{aligned}\]
where $\widecheck P$ is the transition matrix of $\widecheck{Y}$. Since $\widecheck P^\dagger g(y_m)=\frac{1}{2}(g(y_m-1)+g(y_m+1))$, the right-hand side of \eqref{eq:61} is also equal to $\frac{1}{2}(g(y_m-1)+g(y_m+1))\bP[\Gamma]$. The desired equality follows. 

Finally, we consider the case $y_m=0$. In this case, $\widecheck{L}_{m+1}=\upsilon_m+1$ on $\Gamma$. Hence, 
\[
    \widecheck{Y}^\dagger_{m+1}=\widecheck{Y}_{m+1},\quad \text{on }\quad \Gamma_0\cap \left\{\mathfrak{e}> \frac{\beta_n p_1}{2\alpha_n}(\upsilon_m+1)\right\}=:\Gamma_+,
\]
while 
\[
\widecheck{Y}^\dagger_{m+1}=\Delta\quad \text{on} \quad \Gamma_0\cap \left\{\frac{\beta_n p_1}{2\alpha_n}\cdot \upsilon_m< \mathfrak{e}\leq \frac{\beta_n p_1}{2\alpha_n}\cdot (\upsilon_m+1)\right\}=:\Gamma_-.
\]
Note that $\Gamma=\Gamma_+\cup \Gamma_-$.
Then the left-hand side of \eqref{eq:61} is equal to 
 \[
 \begin{aligned}
     &\bE \left[g(\widecheck{Y}_{m+1})\cdot \mathbf{1}_{\Gamma_0} \right]\bP\left[ \mathfrak{e}> \frac{\beta_n p_1}{2\alpha_n}(\upsilon_m+1)\right] \\
     =&\bE\left[\widecheck Pg(\widecheck{Y}_{m})\cdot \mathbf{1}_{\Gamma_0} \right]\bP\left[ \mathfrak{e}> \frac{\beta_n p_1}{2\alpha_n}\cdot \upsilon_m\right]\cdot \ee^{-\beta_n p_1/(2\alpha_n)} \\
     =& \ee^{-\beta_n p_1/(2\alpha_n)}  \widecheck{P}g(y_m)\cdot \bP[\Gamma]=\widecheck{P}^\dagger g(y_m)\cdot \bP[\Gamma]. 
 \end{aligned}\]
The right-hand side of \eqref{eq:61} is also equal to $\widecheck{P}^\dagger g(y_m)\cdot \bP[\Gamma]$. Therefore, \eqref{eq:61} holds in this remaining case. This completes the proof. 
\end{proof}

\subsection{Proof outline of Theorem~\ref{THM33}}

According to Proposition~\ref{PRO61}, we need to show that the rescaled process
\[
    \frac{1}{n}\widecheck Y^{(n),\dagger}_{\lfloor n^2t\rfloor},\quad t\geq 0
\]
of \eqref{eq:62} converges weakly to $\widecheck{B}^\dagger$ on $(D_{E_\Delta},d_{E_\Delta})$. Define
\begin{equation}\label{eq:63-2}
    \widecheck{B}^{(n),\dagger}_t:=\left\lbrace
    \begin{aligned}
    &\widecheck{B}^{(n)}_t,\quad t<\zeta^{(n)}:=\inf\left\{s\geq 0: \frac{\beta_n p_1}{2\alpha_n}\widecheck{L}^{(n)}_{n^2s}\geq \mathfrak{e}^{(n)}\right\}, \\
    &\Delta,\qquad\, t\geq \zeta^{(n)},
    \end{aligned}
    \right.
\end{equation}
where $\widecheck{B}^{(n)}$ is given by \eqref{eq:51}. A straightforward computation yields
\begin{equation}\label{eq:63}
     \frac{1}{n}\widecheck Y^{(n),\dagger}_{\lfloor n^2t\rfloor}=\widecheck{B}^{(n),\dagger}_{\frac{\lfloor n^2t\rfloor}{n^2}},\quad \forall t\geq 0. 
 \end{equation}

 Our proof strategy for Theorem~\ref{THM33} is as follows. We first establish the weak convergence of \(\widecheck{B}^{(n),\dagger}\) to the target FBM. For clarity, we summarize this result in the following proposition, whose proof will be completed in the next subsection.
 
\begin{proposition}\label{PRO66}
    Let $\widecheck{B}^{(n),\dagger}$ be the killed process given by \eqref{eq:63-2}, and let $\widecheck{B}^\dagger$ be given by \eqref{eq:65-2}. Then $\widecheck{B}^{(n),\dagger}$ converges weakly to $\widecheck{B}^\dagger$ on $(D_{E_\Delta},d_{E_\Delta})$ as $n\rightarrow \infty$. 
\end{proposition}

With the convergence $\widecheck{B}^{(n),\dagger}\Rightarrow \widecheck{B}^{\dagger}$ at hand, we can complete the proof of Theorem~\ref{THM33} as follows. 
 

 \begin{proof}[Proof of Theorem~\ref{THM33}]
The proof is identical to that of the first stage of Theorem~\ref{THM75}, given after Proposition~\ref{PRO77}. For the reader's convenience, we include some necessary details.
 
For each $n\geq 1$, define
\[
    \phi_n(t):=\frac{\lfloor n^2t\rfloor}{n^2},\quad t\geq 0. 
\]
In light of \eqref{eq:63}, it suffices to show that
\begin{equation}\label{eq:614-2}
\left(\widecheck{B}^{(n),\dagger}_{\phi_n(t)}\right)_{t\geq 0}\Rightarrow \widecheck{B}^{\dagger}. 
\end{equation}
Indeed, by the Skorokhod representation theorem, we may construct, on a common probability space $(\Omega',\sF',\bP')$, random elements $\widecheck{B}'^{(n),\dagger}$ and $\widecheck{B}'^\dagger$ taking values in $D_{E_\Delta}$ such that
\begin{equation}\label{eq:615}
    \widecheck{B}'^{(n),\dagger}\overset{\dd}{=}\widecheck{B}^{(n),\dagger},\quad \widecheck{B}'^\dagger\overset{\dd}{=}\widecheck{B}^\dagger
\end{equation}
and
\begin{equation}\label{eq:616}
    \lim_{n\rightarrow \infty}d_{E_\Delta}(\widecheck{B}'^{(n),\dagger},\widecheck{B}'^\dagger)=0,\quad \bP'\text{-a.s.}
\end{equation}
Note that \eqref{eq:615} implies that
\begin{equation}\label{eq:617}
\widecheck{B}'^{(n),\dagger}_{\phi_n(\cdot)}\overset{\dd}{=}\widecheck{B}^{(n),\dagger}_{\phi_n(\cdot)}.
\end{equation}
In addition, by Lemma~\ref{LMA3}~(2), we can use \eqref{eq:616} to obtain
\[
    \lim_{n\rightarrow \infty}d_{E_\Delta}(\widecheck{B}'^{(n),\dagger}_{\phi_n(\cdot)},\widecheck{B}'^\dagger)=0,\quad \bP'\text{-a.s.}
\]
This, together with \eqref{eq:617}, yields \eqref{eq:614-2}. 
\end{proof}

\subsection{Proof of Proposition~\ref{PRO66}}
 
 To prove Proposition~\ref{PRO66}, we first establish some lemmas.

 \begin{lemma}\label{LM62}
Let $L^{(n)}_{\mathfrak{f}^{(n),(-1)}}$ be as in Corollary~\ref{COR55}. Then, for any $T>0$,
\begin{equation}\label{eq:64-2}
    \sup_{0\leq t\leq T}\left|L^{(n)}_{\mathfrak{f}^{(n),(-1)}(t)} - \frac{\beta_n}{2\alpha_n}\widecheck{L}^{(n)}_{n^2t}\right|\overset{\bP}{\longrightarrow} 0. 
\end{equation}
 \end{lemma}
 \begin{proof}
For any $0\leq t\leq T$, let $m$ (depending on $t$ and satisfying $m\leq n^2T$) be the integer such that
\[
    \frac{m}{n^2}\leq \mathfrak{f}^{(n),(-1)}(t)< \frac{m+1}{n^2}.
\]
This is equivalent to
\begin{equation}\label{eq:64}
    \varsigma_0+\cdots+\varsigma_{m-1}\leq n^2t<\varsigma_0+\cdots+\varsigma_m;
\end{equation}
see the argument in the proof of Proposition~\ref{PRO51}. It then follows from \eqref{eq:59-2} that
\begin{equation}\label{eq:65}
  \frac{A_m}{\alpha_n}= L^{(n)}_{\frac{m}{n^2}} \leq L^{(n)}_{\mathfrak{f}^{(n),(-1)}(t)}\leq L^{(n)}_{\frac{m+1}{n^2}}\leq L^{(n)}_{\frac{m}{n^2}}+\frac{1}{\alpha_n}= \frac{A_m}{\alpha_n}+\frac{1}{\alpha_n}. 
\end{equation}
On the other hand, the definition of $\widecheck{L}^{(n)}$ yields
\[
  \widecheck{L}^{(n)}_{\lfloor n^2t\rfloor}  \leq \widecheck{L}^{(n)}_{n^2t}<\widecheck{L}^{(n)}_{\lfloor n^2t\rfloor}+1.
\]
Using \eqref{eq:64}, we obtain
\[
    \sum_{q=1}^{V^{(n)}_m}\vartheta_q\leq \widecheck{L}^{(n)}_{\lfloor n^2t\rfloor}\leq \sum_{q=1}^{V^{(n)}_{m+1}}\vartheta_q,
\]
where $V^{(n)}$ is given by \eqref{eq:51-2}.
Together, these imply
\begin{equation}\label{eq:66}
\begin{aligned}
 \frac{n^2\beta_n}{2\alpha_n}&R_n\left(\frac{m}{n^2} \right)+\frac{V^{(n)}_m}{2\alpha_n}=\frac{\beta_n}{2\alpha_n}  \sum_{q=1}^{V^{(n)}_m}\vartheta_q  
 \leq   \frac{\beta_n}{2\alpha_n}\widecheck{L}^{(n)}_{n^2t} \\
 &<\frac{\beta_n}{2\alpha_n}\sum_{q=1}^{V^{(n)}_{m+1}}\vartheta_q+\frac{\beta_n}{2\alpha_n}=\frac{n^2\beta_n}{2\alpha_n}R_n\left(\frac{m+1}{n^2} \right)+\frac{V^{(n)}_{m+1}}{2\alpha_n}+\frac{\beta_n}{2\alpha_n},
\end{aligned}
\end{equation}
where $R_n$ is defined as \eqref{eq:58-3}. Combining \eqref{eq:65} and \eqref{eq:66} and noting that $V^{(n)}_{m+1}\leq V^{(n)}_m+1$, we have
\[
\begin{aligned}
    \sup_{0\leq t\leq T}&\left|L^{(n)}_{\mathfrak{f}^{(n),(-1)}(t)} - \frac{\beta_n}{2\alpha_n}\widecheck{L}^{(n)}_{n^2t}\right|\\
    &\leq \sup_{m\leq n^2T}\left|\frac{A_m}{\alpha_n}-\frac{V^{(n)}_m}{2\alpha_n} \right|+\frac{n^2\beta_n}{2\alpha_n}\sup_{m\leq n^2T+1}R_n\left(\frac{m}{n^2}\right)+\frac{2+\beta_n}{2\alpha_n} \\
    &\leq \sup_{m\leq n^2T}\left|\frac{A_m}{\alpha_n}-\frac{V^{(n)}_m}{2\alpha_n} \right|+\frac{n^2\beta_n}{2\alpha_n}\sup_{0\leq t\leq T+1}R_n\left(t\right)+\frac{2+\beta_n}{2\alpha_n} .
\end{aligned}\]
Note that $\lim_{n\rightarrow \infty}(2+\beta_n)/(2\alpha_n)=0$, and by \eqref{eq:57},
\[
    \sup_{m\leq n^2T}\left|\frac{A_m}{\alpha_n}-\frac{V^{(n)}_m}{2\alpha_n} \right|\overset{\bP}{\longrightarrow} 0. 
\]
Repeating the argument used to prove \eqref{eq:59}, with \eqref{eq:513-2} replaced by (now $N=\lfloor n^2(T+1)\rfloor$)
\[
\begin{aligned}
    \bE&\left[ \left(\frac{n^2\beta_n}{2\alpha_n}\right)^2\sup_{0\leq t\leq T+1}|R_n(t)|^2; V_N\leq K\alpha_n\right] \leq \left(\frac{n^2\beta_n}{2\alpha_n}\right)^2\frac{4\lfloor K\alpha_n\rfloor}{n^4}\cdot \frac{1-\beta_n}{\beta_n^2},
\end{aligned}\]
where the constant on the right-hand side converges to $0$ as $n\rightarrow \infty$ by \eqref{eq:34-2},
we conclude that
\[
    \frac{n^2\beta_n}{2\alpha_n}\sup_{0\leq t\leq T+1}R_n\left(t\right)\overset{\bP}{\longrightarrow} 0. 
\]
Therefore, \eqref{eq:64-2} readily follows. This completes the proof.
 \end{proof}

The following lemma prepares for the application of Lemma~\ref{LM64}. 

\begin{lemma}\label{LM65}
It holds that
\begin{equation}\label{eq:610}
    \#\{t>0: p_1\widecheck{L}_t=\mathfrak{e}\}=1,\quad \bP\text{-a.s.}
\end{equation}
\end{lemma}
\begin{proof}
Note that $\lim_{t\uparrow \infty}\widecheck{L}_t=\infty$, $\bP$-a.s.; see Remark~\ref{RM44}. It follows that $\#\{t>0: p_1\widecheck{L}_t=\mathfrak{e}\}\geq 1$, $\bP$-a.s. In addition,
\[
\begin{aligned}
    \bP\left[\#\{t>0: p_1\widecheck{L}_t=\mathfrak{e}\}\geq 2 \right]&\leq \bP\left[\bigcup_{\substack{r,s\in\mathbb{Q}_+\\ r<s}}\{\widecheck{L}_s=\widecheck{L}_t=\mathfrak{e}\} \right] \\
    &\leq \sum_{\substack{r,s\in\mathbb{Q}_+\\ r<s}}\bP\left[ \widecheck{L}_s=\widecheck{L}_t=\mathfrak{e}\right]. 
\end{aligned}\]
By Fubini's theorem and the fact that $\bP[\mathfrak{e}=a]=0$ for any $a>0$, we obtain $\bP\left[ \widecheck{L}_s=\widecheck{L}_t=\mathfrak{e}\right]=0$ for fixed $s,t$. Therefore, \eqref{eq:610} readily follows. 
\end{proof}
 
Now we can complete the proof of Proposition~\ref{PRO66}.

\begin{proof}[Proof of Proposition~\ref{PRO66}]
    Write $\mathring{\widecheck{L}}^{(n)}_t:=\frac{\beta_n}{2\alpha_n}\widecheck{L}^{(n)}_{n^2t}$, $t\geq 0$, for convenience. Combining Corollary~\ref{COR55}, Lemmas \ref{LM54} and \ref{LM62}, and \cite[Chapter 3, Corollary~3.3]{EK86}, we obtain
    \[
(\widecheck{B}^{(n)},\mathring{\widecheck{L}}^{(n)})\Rightarrow (\widecheck{B},\widecheck{L}),
    \]
    on $(D_E, d_E)\times (C_{\bR_+}, d_{\ru,\bR_+})$. By the Skorohod representation theorem \cite[Chapter 3, Theorem 1.8]{EK86}, we construct, on a common probability space $(\Omega',\sF',\bP')$, random elements $(\widecheck{B}'^{(n)},\mathring{\widecheck{L}}'^{(n)})$ and $(\widecheck{B}',\widecheck{L}')$ taking values in $(D_E, d_E)\times (C_{\bR_+}, d_{\ru,\bR_+})$, and an exponential random variable $\mathfrak{e}'$ with parameter $1$, independent of all $(\widecheck{B}'^{(n)},\mathring{\widecheck{L}}'^{(n)})$ and $(\widecheck{B}',\widecheck{L}')$, such that
    \[  (\widecheck{B}'^{(n)},\mathring{\widecheck{L}}'^{(n)})\overset{\dd}{=}(\widecheck{B}^{(n)},\mathring{\widecheck{L}}^{(n)}),\quad (\widecheck{B}',\widecheck{L}')\overset{\dd}{=}(\widecheck{B},\widecheck{L}),
    \]
    and
    \begin{equation}\label{eq:612}       d_E(\widecheck{B}'^{(n)},\widecheck{B}')+d_{\ru,\bR_+}(\mathring{\widecheck{L}}'^{(n)},\widecheck{L}')\rightarrow 0,\quad \bP'\text{-a.s.}
    \end{equation}
    According to Lemma~\ref{LMA1}~(3) (see also Lemma~\ref{LMA5}), it follows that 
    \[
        d_{E_\Delta}(\widecheck{B}'^{(n)},\widecheck{B}')\rightarrow 0,\quad \bP'\text{-a.s.}
    \]
    
Define
\[
   \widecheck{B}'^{(n),\dagger}_t:=\left\lbrace
    \begin{aligned}
    &\widecheck{B}'^{(n)}_t,\quad t<\zeta'^{(n)}:=\inf\left\{s\geq 0: p_1\mathring{\widecheck{L}}'^{(n)}\geq \mathfrak{e}'\right\}, \\
    &\Delta,\qquad\; t\geq \zeta'^{(n)},
    \end{aligned}
    \right.
\]
and 
\[
    \widecheck{B}'^{\dagger}_t:=\left\lbrace
    \begin{aligned}
    &\widecheck{B}'_t,\quad t<\zeta':=\inf\left\{s\geq 0: p_1\widecheck{L}'_s\geq \mathfrak{e}'\right\}, \\
    &\Delta,\quad \; t\geq \zeta'.
    \end{aligned}
    \right.
\]
It is evident that
\[
     \widecheck{B}'^{(n),\dagger}\overset{\dd}{=} \widecheck{B}^{(n),\dagger},\quad  \widecheck{B}'^{\dagger}\overset{\dd}{=} \widecheck{B}^{\dagger}.
\]
We aim to show that
\begin{equation}\label{eq:614}
    \lim_{n\rightarrow \infty}d_{E_\Delta}(\widecheck{B}'^{(n),\dagger},\widecheck{B}'^{\dagger})=0,\quad \bP'\text{-a.s.},
\end{equation}
which readily implies the weak convergence of $\widecheck{B}^{(n),\dagger}$ to $\widecheck{B}^{\dagger}$. 
    
 In addition to \eqref{eq:612}, Lemma~\ref{LM65} yields
    \[
         \#\{t>0: p_1\widecheck{L}'_t=\mathfrak{e}'\}=1,\quad \bP'\text{-a.s.}
    \]
    Thus, for $\bP'$-a.s. fixed $\omega'\in \Omega'$, we can apply Lemma~\ref{LM64} with
    \[
x_n(t)=p_1\mathring{\widecheck{L}}'^{(n)}_t(\omega'),\quad x(t)=p_1\widecheck{L}'_t(\omega'),\quad t^*=\mathfrak{e}'(\omega)
    \]
    to obtain
    \[
        \lim_{n\rightarrow \infty} \zeta'^{(n)}(\omega')=\zeta'(\omega'). 
    \]
    Since $t\mapsto \widecheck{B}'_t$ is continuous at $\zeta'$ whenever $\zeta'<\infty$, $\bP'$-a.s., by \eqref{eq:611}, we can apply Lemma~\ref{LM63} with
    \[
        t^\dagger_n=\zeta'^{(n)}(\omega'),\quad t^\dagger=\zeta'(\omega')
    \]
    and
    \[
        x_n(s)=\widecheck{B}'^{(n)}_s(\omega'),\quad x(s)=\widecheck{B}'_s(\omega')
    \]
    to conclude \eqref{eq:614}. This completes the proof.
\end{proof}

 \appendix

 \section{Skorokhod topology}\label{APPA}

The proofs in the main text rely on various concepts and tools concerning Skorokhod spaces and the Skorokhod topology (often called the $J_1$-topology in the literature). For the reader's convenience, we summarize frequently used results in this appendix.

\subsection{Skorokhod space}\label{SECA1}
 Let $\Lambda$ be the collection of all Lipschitz continuous, strictly increasing function $\phi$ mapping $[0,\infty)$ onto $[0,\infty)$ such that
 \[
\gamma(\phi):=\sup_{0\leq t<s}\left|\log \frac{\phi(s)-\phi(t)}{s-t} \right|<\infty. 
 \]
Consider a separable metric space $S$ equipped with a metric $r_S$. We write $D_S:=D_S([0,\infty))$ for the set of all c\`adl\`ag functions $x:[0,\infty)\to S$. Define
\begin{equation}\label{eq:A1}
    d_S(x,y):=\inf_{\phi\in \Lambda} \left[\gamma(\phi)\wedge \int_0^\infty \ee^{-u} \left(1\wedge \sup_{t\geq 0} r_S(x(t\wedge u),y(\phi(t)\wedge u) \right)\dd u \right]
\end{equation}
for each $x,y\in D_S$. It is well known that $d_S$ is a metric on $D_S$ that induces the Skorokhod topology on $D_S$; see, e.g., \cite[Chapter 3, \S5]{EK86}. The space $D_S$ equipped with the Skorokhod topology is referred to as a Skorokhod space. The following lemma collects some elementary facts about Skorokhod spaces.

\begin{lemma}\label{LMA1} 
    \begin{itemize}
        \item[(1)] $(D_S,d_S)$ is separable (since $S$ is separable), and if $(S,r_S)$ is complete, then $(D_S,d_S)$ is complete. 
        \item[(2)] The Skorokhod topology on $D_S$ depends only on the topology on $S$, not on the choice of metric $r_S$. More precisely, if ${r}'_S$ is another metric on $S$ inducing the same topology as $r_S$, then the metric $d'_S$ defined as \eqref{eq:A1} with $r'_S$ in place of $r_S$ induces the same Skorokhod topology on $D_S$ as $d_S$. 
    \item[(3)] Let $S_0\subset S$ be a subspace equipped with the subspace topology inherited from $S$. Then the Skorokhod topology on $D_{S_0}$ coincides with the subspace topology inherited from $D_S$.  
    \end{itemize}\end{lemma}
    \begin{proof}
        The first statement can be found in \cite[Chapter 3, Theorem 5.6]{EK86}, and the second is a consequence of \cite[Chapter 3, Problem 11.13]{EK86}. For the third statement, it suffices to note that for $x_n,x\in D_{S_0}\subset D_S$,
        \[
            d_{S_0}(x_n,x)=d_S(x_n,x),
        \]
        where the metric $d_{S_0}$ on $D_{S_0}$ is defined analogously to \eqref{eq:A1} for $S_0$ and the restricted metric $r_{S_0}:=r_S|_{S_0\times S_0}$. In particular, $d_{S_0}(x_n,x)\rightarrow 0$ if and only if $d_S(x_n,x)\rightarrow 0$. 
    \end{proof}

    Another commonly used metric on $D_S$ is the uniform metric
    \begin{equation}\label{eq:A7}
        d_{\mathrm{u},S}(x,y):=\int_0^\infty \ee^{-u}\sup_{0\leq t\leq u}\left[r_S(x(t),y(t))\wedge 1\right]\dd u,\quad x,y\in D_S. 
    \end{equation}
    Taking $\phi(t):=t$ in \eqref{eq:A1}, we observe that
    \begin{equation}\label{eq:A5}
    d_S(x,y)\leq d_{\ru,S}(x,y),\quad \forall x,y\in D_S. 
    \end{equation}
    We also consider the set $C_S:=C_S([0,\infty))$ consisting of all continuous functions $x:[0,\infty)\rightarrow S$. Clearly, $C_S\subset D_S$. The following facts about the two metrics on $D_S$ are also well known.

    \begin{lemma}\label{LMA2}
    Let $x_n,x\in D_S$.
    \begin{itemize}
        \item[(1)] $d_{\ru,S}(x_n,x)\rightarrow 0$ if and only if, for any $T>0$,
        \[
            \sup_{0\leq t\leq T} r_S(x_n(t),x(t))\rightarrow 0. 
        \]
        \item[(2)] If $d_{\ru,S}(x_n,x)\rightarrow 0$, then $d_S(x_n,x)\rightarrow 0$.
        \item[(3)] If $x\in C_S$ and $d_S(x_n,x)\rightarrow 0$, then $d_{\ru,S}(x_n,x)\rightarrow 0$.
    \end{itemize}    \end{lemma}
    \begin{proof}
        The first two statements are obvious. The last one can be found in, e.g., \cite[page 124]{B99}. 
    \end{proof} 

    There are many useful characterizations of convergence in the Skorokhod topology, $d_S(x_n,x)\rightarrow 0$; see, e.g., \cite[Chapter 3]{B99} and \cite[Chapter 3, \S5-6]{EK86}. However, these characterizations are generally rather involved, so we omit them here and refer to the relevant literature as needed.

    \subsection{Continuity of operations on a specific Skorokhod space}

  Let $\mathscr{C}_\uparrow$ denote the set of all non-decreasing continuous functions $x:\bR_+\rightarrow \bR_+$ such that $x(0)=0$ and $\lim_{t\uparrow \infty}x(t)=\infty$, where $\bR_+=[0,\infty)$. Further, let
    \[
        \mathscr C_{\uparrow\uparrow}:=\{x\in \mathscr{C}_\uparrow: t\mapsto x(t) \text{ is strictly increasing}\}.  
    \]
    Note that $\mathscr{C}_{\uparrow \uparrow}\subset \mathscr C_\uparrow \subset C_{\bR_+}\subset D_{\bR_+}$.
By equipping $\bR_+$ with the standard Euclidean metric $r_{\bR_+}(t,s):=|t-s|$, we may equip $\mathscr{C}_\uparrow$ and $\mathscr{C}_{\uparrow\uparrow}$ with either the Skorokhod metric $d_{\bR_+}$ or the uniform metric $d_{\ru,\bR_+}$. By Lemma~\ref{LMA2}~(2) and (3), these two metrics are equivalent on both $\mathscr{C}_\uparrow$ and $\mathscr{C}_{\uparrow\uparrow}$. 

    For $x\in \mathscr{C}_\uparrow$, let 
    \[
        x^{(-1)}(t):=\inf\{s\geq 0:x(s)\geq t\},\quad t\geq 0,
    \]
    denote the generalized inverse of $x$. Clearly, $x^{(-1)}$ is non-decreasing and left-continuous. (The right-continuous inverse may be preferable to the left-continuous inverse. We use the left-continuous inverse in this paper solely for consistency with \cite{P12}.) In addition, $x^{(-1)}\in \mathscr{C}_{\uparrow \uparrow}$ whenever $x\in \mathscr{C}_{\uparrow \uparrow}$. 

    \begin{lemma}\label{LMA3}
    Let $\mathscr{C}_{\uparrow\uparrow}$, equipped with the metric $d_{\ru,\bR_+}$, be as defined above, and let $D_\bR$ denote the Skorokhod space over $\bR$, where $\bR$ is equipped with the Euclidean metric.
    \begin{itemize}
        \item[(1)] The inverse operation
    \[
    (\mathscr{C}_{\uparrow \uparrow},d_{\ru,\bR_+})\rightarrow (\mathscr{C}_{\uparrow \uparrow},d_{\ru,\bR_+}), \quad x\mapsto x^{(-1)}
    \]
    is continuous. 
    \item[(2)] The composition operation
 \begin{equation}\label{eq:A3}
     (D_{\bR},d_{\bR})\times (\mathscr{C}_{\uparrow \uparrow},d_{\ru,\bR_+})\rightarrow (D_{\bR},d_{\bR}),\quad (x,y)\mapsto x\circ y,
 \end{equation}
 where $x\circ y(t):=x(y(t))$ for all $t\geq 0$, is continuous. 
    \end{itemize}    
    \end{lemma}
    \begin{proof}
        The first statement follows, for example, from \cite[Corollary~13.6.4]{W04}, and the second is a consequence of \cite[Theorem 13.2.2]{W04}. 
    \end{proof}

    The following lemma states an elementary fact about the continuity of generalized inverses of non-decreasing functions at a fixed point (cf. \cite[Theorem~13.6.4]{W04}). 

\begin{lemma}\label{LM64}
Let $x_n,x\in \mathscr{C}_\uparrow$
be such that  
$\lim_{n\rightarrow \infty} d_{\ru,\bR_+}(x_n,x)=0$. Then  
\[
    \lim_{n\rightarrow \infty} x_n^{(-1)}(t^*)=x^{(-1)}(t^*)
\]
for any $t^*>0$ such that $\#\{t>0:x(t)=t^*\}=1$.
\end{lemma}
\begin{proof}
Write $t:=x^{(-1)}(t^*)$ and $t_n:=x_n^{(-1)}(t^*)$. Fix an arbitrary $\varepsilon>0$. Let
\[
    \delta_+:=x(t+\varepsilon)-x(t),\quad \delta_-:=x(t)-x(t-\varepsilon).
\]
Note that $\delta_\pm>0$.
Take a constant $T>t+\varepsilon$. We have $x(T)>x(t)=t^*$. Since $d_{\ru, \bR_+}(x_n,x)\rightarrow 0$ implies $\sup_{0\leq s\leq T}|x_n(s)-x(s)|\rightarrow 0$, there exists an integer $N$ such that
\[
     \sup_{0\leq s\leq T}|x_n(s)-x(s)|<\delta_+\wedge \delta_-=:\delta,\quad \forall n>N. 
 \]
Thus, for each $n>N$, we have
\[
    x_n(t+\varepsilon)> x(t+\varepsilon)-\delta=t^*+\delta_+-\delta\geq t^*,
\]
and
\[
    x_n(t-\varepsilon)< x(t-\varepsilon)+\delta=t^*-\delta_-+\delta\leq t^*. 
\]
These yield $t-\varepsilon\leq t_n\leq t+\varepsilon$. Therefore, $\lim_{n\rightarrow \infty}t_n=t$. This completes the proof. 
\end{proof}

\subsection{Skorokhod space associated with the state space of FBMs}

The state space of FBM is $[0,\infty)$. To distinguish it from the time set $\bR_+$, we always write $$E:=[0,\infty)$$ when referring to it as the state space.

The cemetery point $\Delta$ is always adjoined to $E$ via the one-point compactification. That is, $E_\Delta:=E\cup\{\Delta\}$ is homeomorphic to $[0,\infty]$, with $\Delta$ corresponding to $\infty$. We equip $E_\Delta$ with the metric
\begin{equation}\label{eq:A6}
    r_{E_\Delta}(u,v):=|\arctan u-\arctan v|,\quad u,v\in E_\Delta,
\end{equation}
where $\arctan \Delta:=\pi/2$. For simplicity, write $r:=r_{E_\Delta}$ throughout this subsection. Note that the restriction of the metric $r$ to $E$ is equivalent to the Euclidean metric. In particular, the Skorokhod topology on $D_E$ induced by $r$ coincides with that induced by the Euclidean metric. Moreover, by Lemma~\ref{LMA1}~(3), it also coincides with the subspace topology on $D_E$ inherited from the Skorokhod topology on $D_{E_\Delta}$. 

On the other hand, note that $(E,r)$ may be viewed as a subspace of $\bR$. Since $(E_\Delta,r)$ is homeomorphic to $[0,\pi/2]$, it may likewise be regarded as a subspace of $\bR$. Therefore, by Lemma~\ref{LMA1}, we obtain the following consequence of Lemma~\ref{LMA3}.

\begin{corollary}\label{CORA5}
The composition operations
\[
    (D_E,d_E)\times (\mathscr{C}_{\uparrow \uparrow},d_{\ru,\bR_+})\rightarrow (D_E,d_E),\quad (x,y)\mapsto x\circ y,
\]
and 
 \begin{equation}\label{eq:A6-2}
    (D_{E_\Delta},d_{E_\Delta})\times (\mathscr{C}_{\uparrow \uparrow},d_{\ru,\bR_+})\rightarrow (D_{E_\Delta},d_{E_\Delta}),\quad (x,y)\mapsto x\circ y
\end{equation}
are continuous. In particular, the operations
\begin{equation}\label{eq:A4}
    (D_E,d_E)\times (\mathscr{C}_{\uparrow \uparrow},d_{\ru,\bR_+})\rightarrow (D_E,d_E),\quad (x,y)\mapsto x\circ y^{(-1)}
\end{equation}
and
 \begin{equation}\label{eq:A2}
    (D_{E_\Delta},d_{E_\Delta})\times (\mathscr{C}_{\uparrow \uparrow},d_{\ru,\bR_+})\rightarrow (D_{E_\Delta},d_{E_\Delta}),\quad (x,y)\mapsto x\circ y^{(-1)}
\end{equation}
are also continuous.
\end{corollary}

A similar observation involving probability measures is as follows.

\begin{lemma}\label{LMA5}
Let $X^{(n)}$ and $X$ be random elements on the probability space $(\Omega,\sF,\bP)$ taking values in $D_{E_\Delta}$. Assume that $X^{(n)}(\omega),X(\omega)\in D_E$ for $\bP$-a.s. $\omega\in \Omega$. Then $X^{(n)}$ converges weakly to $X$ on $(D_{E_\Delta},d_{E_\Delta})$ if and only if $X^{(n)}$ converges weakly to $X$ on $(D_E,d_E)$. 
\end{lemma}
\begin{proof}
    The necessity is straightforward, since the restriction of each bounded continuous function on $(D_{E_\Delta},d_{E_\Delta})$ to $(D_E,d_E)$ is continuous. The sufficiency follows from the Skorokhod representation theorem (see, e.g., \cite[Chapter 3, Theorem~1.8]{EK86}) and Lemma~\ref{LMA1}~(3). 
\end{proof}
\begin{remark}\label{RMA7}
An FBM with parameters $(p_1,p_2,p_3,p_4)$ does not enter $\Delta$ in finite time if and only if $p_1=0$. In this case, the discrete approximation processes constructed in the main text also do not enter $\Delta$ in finite time. By Lemma~\ref{LMA5}, their weak convergence on $(D_{E_\Delta},d_{E_\Delta})$ is equivalent to their weak convergence on $(D_E,d_E)$.
\end{remark}

We close this appendix by considering the killing operators $(\kappa_t)_{0\leq t\leq \infty}$ on $D_{E_\Delta}$:
\[
    \kappa_t: D_{E_\Delta}\rightarrow D_{E_\Delta},\quad w\mapsto \kappa_tw,
\]
where $\kappa_tw(s):=w(s)$ for $s<t$ and $\kappa_tw(s):=\Delta$ for $s\geq t$. Note that $\kappa_\infty w\equiv w$ for all $w\in D_{E_\Delta}$. The following lemma examines the continuity of the killing operations. 

\begin{lemma}\label{LM63}
Consider a sequence $\{t^\dagger_n: n\geq 1\}\subset [0,\infty]$ with limit 
\[
    t^\dagger:=\lim_{n\rightarrow \infty}t^\dagger_n\in (0,\infty].
\]
Let $\{x\}\cup \{x_n: n\geq 1\}\subset D_{E_\Delta}$ be such that $\lim_{n\rightarrow \infty} d_{E_\Delta}(x_n,x)=0$ and $x$ is continuous at $t^\dagger$ whenever $t^\dagger<\infty$. Then
\begin{equation}\label{eq:68}
\lim_{n\rightarrow \infty} d_{E_\Delta}(\kappa_{t^\dagger_n}x_n,\kappa_{t^\dagger}x)=0. 
\end{equation}
\end{lemma}
\begin{proof}
Write $x^\dagger_n(s):=\kappa_{t^\dagger_n}x_n(s)$ and $x^\dagger(s):=\kappa_{t^\dagger}x(s)$ for $s\geq 0$. We complete the proof using the equivalent characterization of convergence with respect to \(d_{E_\Delta}\) given in \cite[Chapter 3, Proposition 6.5]{EK86}. By this characterization, $d_{E_\Delta}(x_n,x)\rightarrow 0$ implies that, whenever $[0,\infty)\ni t_n\rightarrow t\in [0,\infty)$, the following conditions hold:
 \begin{itemize}
     \item[(i)] $\lim_{n\rightarrow \infty} r\left(x_n(t_n),x(t) \right)\wedge r\left(x_n(t_n),x(t-)\right)=0$.
     \item[(ii)] If $\lim_{n\rightarrow \infty}r\left(x_n(t_n),x(t) \right)=0$ and $ s_n\geq t_n$ with $\lim_{n\rightarrow \infty}s_n=t$, then $\lim_{n\rightarrow \infty}r\left(x_n(s_n),x(t) \right)=0$.
     \item[(iii)] If $\lim_{n\rightarrow \infty}r\left(x_n(t_n),x(t-) \right)=0$ and $0\leq s_n\leq t_n$ with $\lim_{n\rightarrow \infty}s_n=t$, then $\lim_{n\rightarrow \infty}r\left(x_n(s_n),x(t-) \right)=0$.
 \end{itemize}
 To prove \eqref{eq:68}, it suffices to verify that, for the given \(t_n\) and \(t\), the three properties above remain valid when \(x_n\) and \(x\) are replaced by \(x_n^\dagger\) and \(x^\dagger\), respectively.

 We first consider the case $t<t^\dagger$. Assume without loss of generality that
 \[
    0\leq  t\leq \sup_n t_n<\inf_n t^\dagger_n\leq t^\dagger \leq \infty,
 \]
 and that the sequence $\{s_n\}$ in the second condition satisfies $\sup_ns_n<\inf_n t^\dagger_n$.
 It then follows that
 \[
     (x^\dagger_n(s))_{0\leq s\leq s_n}=(x_n(s))_{0\leq s\leq s_n}
 \]
 for $s_n$ in the second condition, and
 \[
     x^\dagger(t)=x(t),\quad x^\dagger(t-)=x(t-). 
 \]
Thus, the three properties for \(x_n^\dagger\) and \(x^\dagger\) take exactly the same form as the corresponding properties for \(x_n\) and \(x\). In the second case, $t>t^\dagger$, we assume that
 \[
     0<t^\dagger\leq \sup_n t^\dagger_n<\inf_n t_n\leq t<\infty,
 \]
 and that the sequence $\{s_n\}$ in the third condition satisfies $\inf_n s_n>\sup_n t^\dagger_n$. These assumptions imply that $x^\dagger_n(t_n)=x^\dagger(t-)=x^\dagger(t)=\Delta$ and $x^\dagger_n(s_n)=\Delta$ for $s_n$ in either the second or the third condition. Therefore, the three properties still hold for $x^\dagger_n$ and $x^\dagger$. 

 Finally, we consider the case $t=t^\dagger$ ($<\infty$). In particular, \[
     x^\dagger(t)=\Delta, \quad x^\dagger(t-)=x(t-)=x(t).
 \]
Note that $x^\dagger_n(t_n)=\Delta$ if $t_n\geq t^\dagger_n$, and $x^\dagger_n(t_n)=x_n(t_n)$ if $t_n<t^\dagger_n$. These yield
\[
r\left(x^\dagger_n(t_n),x^\dagger(t) \right)\wedge r\left(x^\dagger_n(t_n),x^\dagger(t-)\right)  \leq r\left(x_n(t_n),x(t) \right),
 \]
which readily implies the first property for $x^\dagger_n$ and $x^\dagger$. To deduce the second property for $x^\dagger_n$ and $x^\dagger$, we note that
\[
     r(x_n^\dagger(s_n),x^\dagger(t))=r(\Delta,\Delta)=0
 \]
whenever $s_n\geq t^\dagger_n$. Thus we may and do assume that $t_n\leq s_n<t^\dagger_n$. Since $\lim_{n\rightarrow \infty}s_n=t$, it follows  that
 \[
 \begin{aligned}
\lim_{n\rightarrow \infty}r(x^\dagger_n(s_n),x^\dagger(t))&=\lim_{n\rightarrow \infty}r(x_n(s_n),\Delta)=r(x(t),\Delta) \\
&=\lim_{n\rightarrow \infty} r(x_n(t_n),\Delta)=\lim_{n\rightarrow \infty} r(x^\dagger_n(t_n),\Delta) \\
&=\lim_{n\rightarrow \infty}r(x_n^\dagger(t_n),x^\dagger(t))=0,
 \end{aligned}\]
 where the second and third equalities follow from the first property satisfied by \(x_n\) and \(x\), applied to the sequences \(\{s_n\}\) and \(\{t_n\}\), respectively, and the final equality is precisely the assumption in the second property for \(x^\dagger_n\) and \(x^\dagger\).
To examine the third property for $x^\dagger_n$ and $x^\dagger$, we first consider the case where $x^\dagger(t-)=x(t-)=x(t)=\Delta$. We may further assume that $s_n<t^\dagger_n$. It then follows that
\[
    r(x_n^\dagger(s_n),x^\dagger(t-))=r(x_n(s_n), x(t))\rightarrow 0,
\]
by applying the first property for $x_n$ and $x$ with the sequence $\{s_n\}$. In the other case, $x^\dagger(t-)=x(t-)=x(t)\neq \Delta$, we observe that if there are infinitely many \(n\) such that \((t_n \ge) s_n \geq  t_n^\dagger\), then
\[
    \limsup_{n\rightarrow \infty} r(x_n^\dagger(t_n),x^\dagger(t-))\geq r(\Delta, x(t))>0,
\]
which is incompatible with the basic setting of the third property for $x^\dagger_n$ and $x^\dagger$. Thus, we may assume that $s_n<t^\dagger_n$ for all $n$. Then
\[
    \lim_{n\rightarrow \infty}r(x_n^\dagger(s_n),x^\dagger(t-))=\lim_{n\rightarrow \infty}r(x_n(s_n),x(t))=0,
\]
by the first property for $x_n$ and $x$ with the sequence $\{s_n\}$. This establishes the final property for $x^\dagger_n$ and $x^\dagger$. 
\end{proof}

\section{Deterministic Skorokhod problems}\label{APPB}

In this appendix, we collect two results on deterministic Skorokhod problems that play a fundamental role in the main text.   

\subsection{Existence and uniqueness}

The classical Skorokhod problem was introduced by Skorokhod in \cite{S61}. It corresponds to the special case $f(t)=t$ in the following definition. 

\begin{definition}
Let $w\in C_\bR$ and $f\in D_{\bR_+}^0:=\{x\in D_{\bR_+}:x(0)=0\}$ be such that $w(0)\geq 0$ and $f$ is nondecreasing. The deterministic Skorokhod problem associated with the pair $(w,f)$ is to find $g\in D_{\bR_+}$ and $h\in C_{\bR_+}$ such that
 \begin{itemize}
     \item[(1)] $h(0)=0$, $h$ is nondecreasing, and $$\int_0^t \mathbf{1}_{Z_g}(s)\dd h(s)=h(t),\quad \forall t \geq 0,$$
     where $Z_g:=\{u\geq 0:g(u)=0\}$;
    \item[(2)] The following Skorokhod equation holds:
    \[
        g(t)=w(t)+f(h(t)),\quad \forall t\geq 0. 
    \]
 \end{itemize}
 The pair $(g,h)$ is called the solution to the deterministic Skorokhod problem associated with $(w,f)$. 
 \end{definition}
 \begin{remark}
Consider a one-dimensional Brownian motion $W=(W_t)_{t\geq 0}$ on a probability space $(\Omega,\sF,\bP)$. For each $\omega\in \Omega$, consider $w(t):=W_t(\omega)$ and $f(t)=t$. It is well known that this Skorokhod problem admits a unique solution $(g,h)$, which depends on the sample path $\omega\in \Omega$. Write $X_t(\omega):=g(t)$ and $\ell_t(\omega):=h(t)$ for all such $\omega$. Then $X=(X_t)_{t\geq 0}$ is a reflected Brownian motion on $[0,\infty)$, and $\ell=(\ell_t)_{t\geq 0}$ is the (Markov) local time of $X$ at the boundary $0$. 
 \end{remark}

 The following result, taken from \cite[Theorem~1]{P12}, establishes the existence and uniqueness of the solution to the deterministic Skorokhod problem.

 \begin{lemma}\label{lem:gen_skorokhod}
     Let $w\in C_\bR$ and $f\in D_{\bR_+}^0$ be such that $w(0)\geq 0$. Assume that $f$ is strictly increasing and $\lim_{t\rightarrow \infty}f(t)=\infty$. Then there exists a unique solution $(g,h)$ to the deterministic Skorokhod problem associated with $(w,f)$. Furthermore, $h$ is given explicitly by
     \[
         h(t)=f^{(-1)}\left( -\min_{s \in [0,t]} \left(w(s) \wedge 0\right) \right),\quad t\geq 0,
     \]
     where $f^{(-1)}(u) := \inf\{s \ge 0 : f(s) \ge u\}$, $u\geq 0$, is the generalized inverse of $f$.
 \end{lemma}
 
\subsection{Continuity of the Skorokhod map}

Another crucial fact concerns the continuity of the solution to the deterministic Skorokhod problem, established by Pilipenko and Prykhodko in \cite[Corollary 1 and Corollary 2]{P12}.

\begin{lemma}\label{lem:skorokhod_continuity}
Let $\{w_n: n\geq 0\}\subset C_\bR$ and $\{f_n: n\geq 0\}\subset D^0_{\bR_+}$ be such that $w_n(0)\geq 0$, $f_n$ is strictly increasing, and $\lim_{t\rightarrow \infty}f_n(t)=\infty$ for all $n\geq 0$. Let $(g_n,h_n)$ denote the unique solution to the Skorokhod problem associated with $(w_n,f_n)$ for $n\geq 0$. Assume that as $n\rightarrow \infty$,
\begin{itemize}
    \item[(1)] $d_{\ru, \bR}(w_n, w_0)\rightarrow 0$;
    \item[(2)] $d_{\bR_+}(f_n, f_0)\rightarrow 0$.
\end{itemize}
Then $d_{\ru, \bR_+}(h_n,h_0)\rightarrow 0$ as $n\rightarrow \infty$. If, in addition,
\begin{itemize}
    \item[(3)] for any discontinuity point $t^*>0$ of the function $f_0$, there exists at most one $t\geq 0$ such that
    \begin{equation}\label{eq:transversality}
       - \min_{s \in [0,t]} (w_0(s) \wedge 0) = f_0(t^*-),
    \end{equation}
    where $f_0(t^*-):=\lim_{s\uparrow t^*}f_0(s)$ denotes the left limit of $f_0$ at $t^*$,
\end{itemize}
then $d_{\bR_+}(g_n,g_0)\rightarrow 0$ 
as $n\rightarrow \infty$.
\end{lemma}
\begin{remark}
The first assertion concerning the convergence of $h_n$ is established in \cite[Corollary~1]{P12} under the weaker assumption that
\[
\lim_{n\to\infty} f_n(t)=f_0(t)
\]
for every continuity point $t\geq 0$ of $f_0$, rather than under the assumption that $d_{\bR_+}(f_n, f_0)\rightarrow 0$. The latter condition implies the former, as follows, for instance, from \cite[Chapter~3, Proposition~6.5(a)]{EK86}.
\end{remark}

\subsection*{Declaration on the Use of AI}
Throughout the preparation of this paper, we used AI tools mainly to discuss mathematical ideas and improve our writing, rather than to generate the manuscript. As non-native English speakers, we found these interactions particularly helpful in expressing mathematical ideas more clearly and precisely in English. We hope this also makes the paper easier to read.

Our discussions with AI also contributed to the mathematical development of the paper, sometimes in unexpected ways. Two examples are worth mentioning. In Stage 1 of Case II, AI suggested a slight modification of our original compound Poisson approximation, leading to the construction in \eqref{eq:32-3}. After verifying the details, we found this approach considerably simpler and adopted it. In Stage 2, the proof of Lemma~\ref{LM53} developed from an initial outline suggested by AI. More notably, AI independently recognized that the expression in \eqref{eq:58} defines a martingale, even though we had not asked it to identify one. Although the martingale property itself is easy to verify, this observation provided the key insight that made the subsequent argument much more straightforward.

Despite these valuable contributions from AI, we emphasize that the paper is fundamentally our own work. We independently organized the paper, developed the complete mathematical arguments, and wrote and carefully verified every proof. Particular care was taken to present the reasoning in sufficient detail for interested readers to follow and verify.

\bibliographystyle{amsalpha} 
\bibliography{scalinglimit} 

\end{document}